\documentclass[11pt]{extarticle}

\usepackage[
  a4paper,
  left=2.5cm,
  right=2.5cm,
  top=2cm,
  bottom=3cm
]{geometry}

\usepackage[T1]{fontenc}
\usepackage{mathtools,amssymb,amsthm,mathrsfs}
\usepackage{graphicx,xcolor,tikz}
\usetikzlibrary{
  arrows.meta,
  calc,
  decorations.markings,
  positioning
}
\usepackage[labelfont=bf]{caption}
\usepackage{float,enumitem,placeins}
\usepackage[colorlinks=true,allcolors=black]{hyperref}

\newtheorem{theorem}{Theorem}[section]
\newtheorem{proposition}[theorem]{Proposition}
\newtheorem{lemma}[theorem]{Lemma}
\newtheorem{corollary}[theorem]{Corollary}

\theoremstyle{definition}
\newtheorem{definition}[theorem]{Definition}
\newtheorem{example}[theorem]{Example}
\newtheorem{remark}[theorem]{Remark}

\newcommand{\R}{\mathbb R}
\newcommand{\Z}{\mathbb Z}
\newcommand{\one}{\mathbf{1}}
\newcommand{\vece}{\mathbf{e}}
\newcommand{\flower}{\mathcal F}

\DeclareMathOperator{\diag}{diag}
\DeclareMathOperator{\conv}{conv}
\DeclareMathOperator{\Vor}{Vor}
\DeclareMathOperator{\relint}{relint}
\DeclareMathOperator*{\argmin}{arg\,min}

\definecolor{ink}{HTML}{243E52}
\definecolor{closing}{HTML}{BC382A}
\definecolor{opening}{HTML}{00786D}
\definecolor{cellA}{HTML}{DFEBF4}
\definecolor{cellB}{HTML}{F4E6CE}
\definecolor{cellC}{HTML}{E0EDE5}
\definecolor{cellD}{HTML}{E7E5F2}
\definecolor{cellE}{HTML}{F6E0DC}
\definecolor{cellF}{HTML}{D9EEEE}

\colorlet{face0}{cellA}
\colorlet{face1}{cellB}
\colorlet{face2}{cellC}
\colorlet{face3}{cellD}
\colorlet{face4}{cellE}
\colorlet{face5}{cellF}

\tikzset{
  vertex/.style={
    circle,
    fill=ink,
    inner sep=1.8pt
  },
  oriented/.style={
    line width=.9pt,
    postaction={decorate},
    decoration={
      markings,
      mark=at position .54 with {
        \arrow{Stealth[length=2.2mm,width=1.6mm]}
      }
    }
  },
  fixededge/.style={oriented,draw=ink},
  contracting/.style={
    oriented,draw=closing,line width=1.2pt
  },
  expanding/.style={
    oriented,draw=opening,line width=1.2pt
  }
}

\title{\textbf{The dimensions behind a \emph{rosette}:\\ Planar cell rearrangements from metric graphs}}

\author{T\"urk\"u \"Ozl\"um \c{C}elik}

\date{}

\begin{document}

\setlength{\abovedisplayskip}{8pt plus 2pt minus 2pt}
\setlength{\belowdisplayskip}{8pt plus 2pt minus 2pt}

\maketitle

\begin{abstract}
We propose metric graphs, together with the Voronoi tessellations they
induce, as a geometric reference model for planar cell rearrangements
coupled to an underlying graph. The edge lengths of a
metric graph with $g$ independent cycles determine a Voronoi tessellation
of its $g$-dimensional cycle space, with the integral cycles as sites,
and a fixed planar section of this tessellation gives the arrangement of
cells. As the edge lengths vary, the cells rearrange, and graphs of
arbitrary genus, hence tessellations of arbitrary dimension, are observed
in the plane. As a first step, we study in this model the rearrangements
known from tissue morphogenesis as T1 transitions and as the formation
and resolution of multicellular rosettes. We consider metric graphs
degenerating through a flower: a spanning tree contracts to a vertex, and
the vertex expands into a tree, possibly with a different identification
of the cycles. In an $r$-cell path exchange, a path of
interfaces contracts to a common junction of $r$ cells and a new path
opens, changing which cells share an interface while preserving their
cyclic order. We prove that such a deformation can realize an $r$-cell path
exchange in genus $g$ if and only if $r$ is even and $4 \le r \le 2g$.
Thus, in this family, the number of cells at the junction bounds the
number of independent cycles of the graph from below: two for a T1
transition, three for a six-cell rosette. In each case, the same planar exchange can be realized in every higher genus. For every admissible pair $(g,r)$ we give explicit
constructions.
\end{abstract}

\section{Introduction}

During tissue morphogenesis, cells change their neighbors.
In a \emph{T1 transition}, the interface between two cells
shrinks until four cells meet at a point.
A new interface then forms between the other two cells.
When several linked interfaces contract, five or more
cells may meet at a common junction, forming a
\emph{multicellular rosette}.
The rosette can resolve as new interfaces form between
pairs of cells that were previously separated.
Both types of rearrangement contribute to the elongation
of the \emph{Drosophila} embryo
\cite{Bertet,Blankenship,Ajuba}, and rosettes occur in other
developing tissues~\cite{Harding2014,Lienkamp2012,Trichas2012}. During germband extension, the contraction of individual cell interfaces and that of multicellular
actomyosin cables give rise to these two types of
rearrangement, respectively
\cite[Figure~1C]{FernandezGonzalez}.
The latter configuration motivates us to consider a path
of interfaces contracting to a common junction and a
second path emerging from it.
We study the case in which the contracting interfaces disappear
simultaneously; in tissues, interfaces often disappear and
form successively during the formation and resolution
of a rosette~\cite{Stern2020}.
In this paper we propose metric graphs as a geometric reference
model for such rearrangements: the edge lengths of the graph
determine a higher-dimensional Voronoi tessellation, and a
configuration of cells is a two-dimensional section of it. The geometry and mechanics of cell rearrangements have
been studied extensively using vertex and Voronoi
models~\cite{Farhadifar2007,Fletcher2014,Bi2016,Siang2018,Haas2025}.
In vertex models, the presence of higher-order junctions
can influence the mechanical properties of a tissue
\cite{Spencer2017,YanBi2019}, and their formation and resolution can be
regulated by tension remodeling~\cite{PerezVerdugo2023}.
In Voronoi models, the positions of cell centers determine
a tessellation~\cite{Honda1978}, and changes in cell adjacency
can be described by edge flips in the associated Delaunay
triangulation~\cite{Barton2017}.
Recent work has also established geometric relations
between cell shapes, junctional tensions and cell
rearrangements during epithelial convergent extension
\cite{Brauns2024,ClaussenPNAS2024}.

More precisely, a \emph{metric graph} $(G,\ell)$ is a
connected graph $G$ with a positive length $\ell(e)$
assigned to each edge $e$.
Its genus $g$ is the number of independent cycles of $G$.
The edge lengths induce an inner product on the real
cycle space of $G$, which has dimension $g$.
A choice of integral cycle basis identifies this space
with $\R^g$ and the lattice of integral cycles with $\Z^g$.
To each integral cycle we associate its Voronoi polytope,
the set of points for which it is a nearest lattice site.
In tropical geometry, metric graphs play the role of algebraic
curves, and the quotient of the cycle space by the lattice of
integral cycles, with this inner product, is the tropical Jacobian
of the graph~\cite{MikhalkinZharkov2008,BMV}.
The Voronoi tessellation appears in the study of compactified
Jacobians and of tropical Jacobians and their
moduli~\cite{OdaSeshadri1979,BMV,CMV,Banana}.

For $g\geq2$, fix an affine two-plane $P$ in the cycle
space.
The distinct two-dimensional intersections of the
Voronoi polytopes with $P$ form the \emph{cells} of
our planar configuration.
A planar configuration of cells is thus a two-dimensional
realization of a tessellation of arbitrary dimension.
The graph and the configuration are coupled: in fixed cycle
coordinates, a deformation of the metric graph changes the inner
product used to compare distances to the lattice sites, and the
resulting changes in the Voronoi tessellation can alter which cells
share an interface in $P$.
In particular, the vertices and edges of the metric
graph need not correspond to the cells and interfaces
of the planar configuration.
We ask which local rearrangements can be realized by
deforming the metric graph and how many independent
cycles are necessary to realize them.
The following example illustrates how the deformation
of a graph with three vertices induces a rearrangement
of six cells.
We return to it throughout the paper.

\begin{example}[A six-cell rosette in genus three]
\label{ex:running}

Consider the graph on the left of Figure~\ref{fig:graphs}.
The three edges $e_1,e_2,e_3$ of length one form a
triangle on the vertices $v_0,v_1,v_2$.
Two further edges $e_4,e_5$ join $v_0$ to $v_1$ and
$v_1$ to $v_2$, respectively.
They form a spanning tree.
The graph has five edges and three vertices, hence genus
$5-3+1=3$. Let $t$ increase through zero and give both tree edges
length $s=|t|$ for $t\ne0$.
As $t$ approaches zero from below, the two edges shrink
together.
At $t=0$ the three vertices coincide and the edges
$e_1,e_2,e_3$ become loops $\lambda_1,\lambda_2,\lambda_3$
at a single vertex.
A graph with one vertex and $g$ loops is commonly called a
\emph{rose} or a \emph{bouquet of circles}~\cite{Berghoff}.
To distinguish it from a cellular rosette, we call it a
\emph{flower graph} and denote it by $\flower_g$.
If all loops have length one, we call it a \emph{unit flower}. For $t>0$ we expand the vertex of $\flower_3$ into a tree
with two edges, interchanging the attachments of $e_1$ and
$e_3$ as shown on the right of Figure~\ref{fig:graphs}.
Thus the graph on the right is the graph on the left with the
names $e_1$ and $e_3$ exchanged.
As metric graphs the two sides coincide, and they differ only in
which edge is identified with which loop of the flower.
Before contraction, the cycle formed by $e_1$ and its
return path in the tree uses both $e_4$ and $e_5$.
After expansion, its return path uses only $e_4$.
Both cycles contract to the same oriented loop $\lambda_1$.
In this way the three ordered, oriented loops give common
cycle coordinates on the two sides of the deformation.

\begin{figure}[!ht]
\centering

\begin{tikzpicture}[
 scale=.95,
 line cap=round,
 line join=round,
 % arrowheads centred on the edge (local to this figure)
 mid arrow/.style={
   postaction={decorate},
   decoration={markings,
     mark=at position #1 with {
       \arrow[xshift=1.0mm]{Stealth[length=2.0mm,width=1.5mm]}}}},
 gedge/.style={draw=ink,line width=.9pt,mid arrow=.5},
 tedge/.style={line width=1.2pt,mid arrow=.5},
 loopedge/.style={draw=ink,line width=.9pt,mid arrow=.3}
]

\begin{scope}

\coordinate (a) at (-1.55,0);
\coordinate (b) at (0,1.9);
\coordinate (c) at (1.55,0);

\draw[gedge] (c)--node[below=3pt] {$e_1$} (a);

\draw[gedge] (c) to[bend right=22]
 node[above right=1pt] {$e_2$} (b);

\draw[gedge] (b) to[bend right=22]
 node[above left=1pt] {$e_3$} (a);

\draw[tedge,draw=closing] (a)--node[below right=1pt] {$e_4$} (b);
\draw[tedge,draw=closing] (b)--node[below left=1pt] {$e_5$} (c);

\node[vertex,label=below left:$v_0$] at (a) {};
\node[vertex,label=above:$v_1$] at (b) {};
\node[vertex,label=below right:$v_2$] at (c) {};

\node at (0,-1.05) {$t<0$};

\end{scope}

\begin{scope}[xshift=5.1cm,yshift=.75cm]

\coordinate (o) at (0,0);

\draw[loopedge] (o)
 .. controls (178:2.3) and (242:2.3) .. (o);

\draw[loopedge] (o)
 .. controls (122:2.3) and (58:2.3) .. (o);

\draw[loopedge] (o)
 .. controls (298:2.3) and (2:2.3) .. (o);

\node at (210:1.8) {$\lambda_1$};
\node at (90:1.8) {$\lambda_2$};
\node at (330:1.8) {$\lambda_3$};

\node[vertex] at (o) {};
\node at (270:.38) {$*$};

\node at (0,-1.8) {$t=0$};

\end{scope}

\begin{scope}[xshift=10.2cm]

\coordinate (a) at (-1.55,0);
\coordinate (b) at (0,1.9);
\coordinate (c) at (1.55,0);

\draw[gedge] (c)--node[below=3pt] {$e_3$} (a);

\draw[gedge] (c) to[bend right=22]
 node[above right=1pt] {$e_2$} (b);

\draw[gedge] (b) to[bend right=22]
 node[above left=1pt] {$e_1$} (a);

\draw[tedge,draw=opening] (a)--node[below right=1pt] {$e_4$} (b);
\draw[tedge,draw=opening] (b)--node[below left=1pt] {$e_5$} (c);

\node[vertex,label=below left:$v_0$] at (a) {};
\node[vertex,label=above:$v_1$] at (b) {};
\node[vertex,label=below right:$v_2$] at (c) {};

\node at (0,-1.05) {$t>0$};

\end{scope}

\end{tikzpicture}

\caption{A metric graph of genus three deforming through a flower.
For $t<0$ the two red edges $e_4,e_5$ have length $|t|$ and shrink.
At $t=0$ they have contracted to a point, and the edges $e_1,e_2,e_3$,
of length one, have become the loops
$\lambda_1,\lambda_2,\lambda_3$ of the unit flower $\flower_3$.
For $t>0$ the two green edges grow again.
The graphs on the left and on the right are the same, except that the
names $e_1$ and $e_3$ are exchanged; this exchange produces the
rearrangement of cells in Figure~\ref{fig:six}.}\label{fig:graphs}

\end{figure}
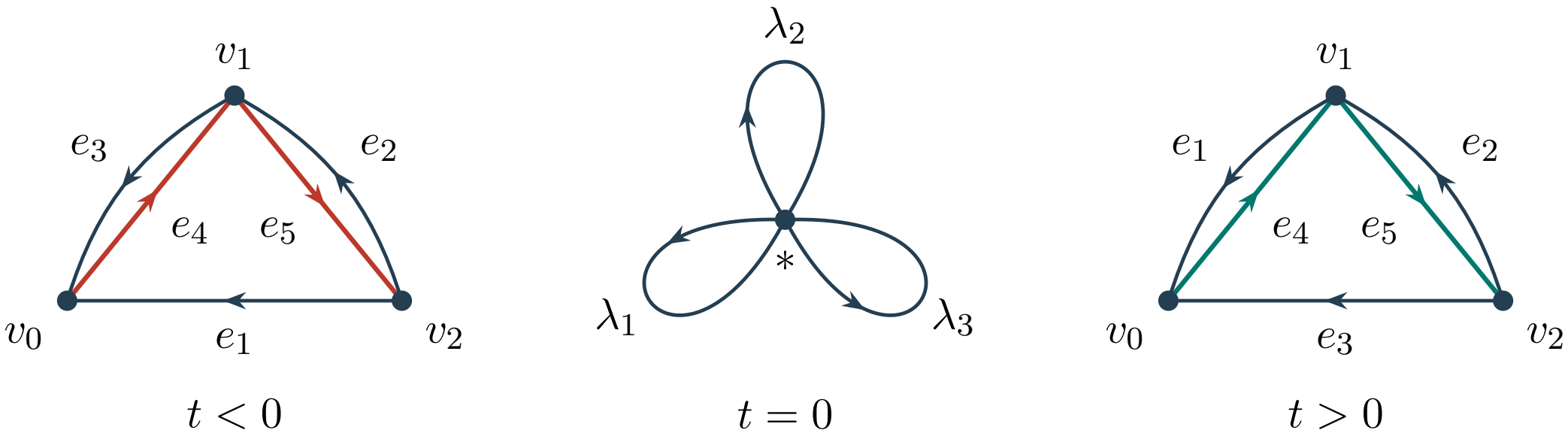

In these coordinates we fix the plane $P$ given by
$y_1+2y_2+y_3=2$ and the point
$a=(1/2,1/2,1/2)^{\mathsf T}$ of $P$.
At $t=0$ the three unit loops form an orthonormal basis
of the cycle space.
The Voronoi polytopes are unit cubes, eight of which
contain $a$.
Two of these cubes meet $P$ only at $a$.
The remaining six cut out the six sectors in the middle
panel of Figure~\ref{fig:six}.
Denote the corresponding cells by $F_0,\ldots,F_5$ in
cyclic order.
For small $t<0$, the three red interfaces join four
trivalent junctions in a path.
At each of these junctions three cells meet.
As $t$ increases to zero, these interfaces shrink and the
four junctions coalesce at $a$.
For small $t>0$, the six-cell junction resolves into four
trivalent junctions joined by the three green interfaces.

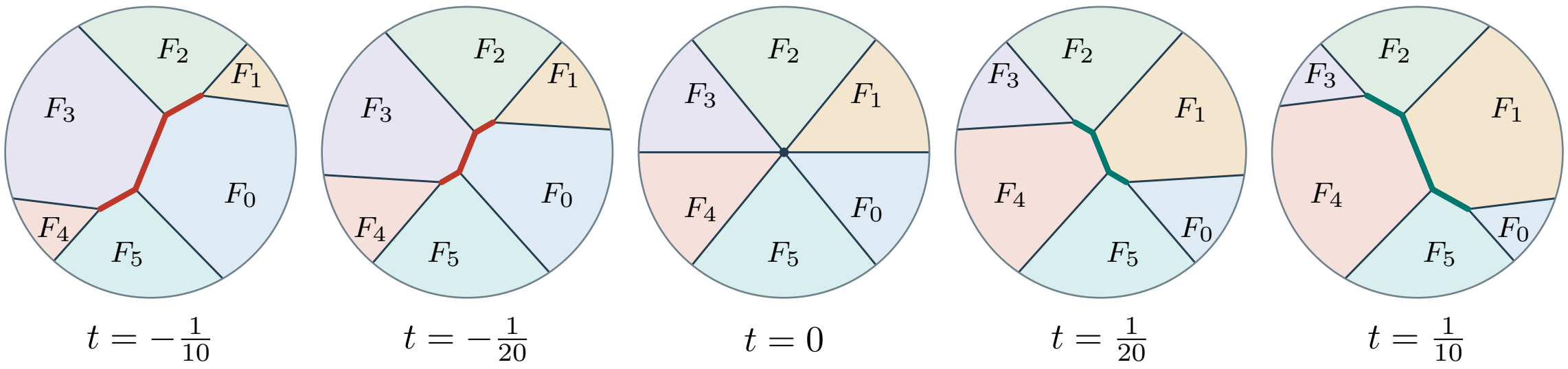
\begin{figure}[!ht]
\centering
\begin{tikzpicture}[
    font=\small,
    line cap=round,
    line join=round,
    every node/.style={inner sep=1.5pt},
    outeredge/.style={
        draw=ink,
        line width=.55pt
    }
]

%================================================
% One frame of the deformation on the contracting side.
%
% #1: s
% #2: 7s (drawing scale: the disk of radius 1/5 has radius 1.4cm)
% #3-#8: colours of the six regions
% #9: colour of the internal interfaces
%
% The expanding side is the mirror image x_1 -> -x_1.
%================================================

\newcommand{\filmpanel}[9]{%
\begin{scope}

    \pgfmathsetmacro{\svalue}{#1}
    \pgfmathsetmacro{\heightfactor}{#2}

    \pgfmathsetmacro{\denomvalue}{
        2+4*\svalue+4*\svalue*\svalue
    }
    \pgfmathsetmacro{\innercoord}{
        \heightfactor/(3+4*\svalue)
    }
    \pgfmathsetmacro{\outerx}{
        \heightfactor*(2+4*\svalue)/\denomvalue
    }
    \pgfmathsetmacro{\outery}{
        \heightfactor*(1+\svalue)/\denomvalue
    }
    \pgfmathsetmacro{\rayone}{
        (\heightfactor-3*\svalue)/2
    }
    \pgfmathsetmacro{\raytwo}{
        3*(1+\svalue)/(2+4*\svalue)
    }
    \pgfmathsetmacro{\raythree}{
        (\heightfactor+3)/(2+4*\svalue)
    }

    \begin{scope}

        \clip (0,0) circle (1.4);

        % Euclidean metric on the section
        \begin{scope}[
            xscale={1/sqrt(2)},
            yscale={sqrt(3)}
        ]

            \coordinate (P) at (\innercoord,\innercoord);
            \coordinate (Q) at (\outerx,\outery);
            \coordinate (M) at (-\innercoord,-\innercoord);
            \coordinate (N) at (-\outerx,-\outery);

            \coordinate (r01) at (3,\rayone);
            \coordinate (r12) at (3,\raytwo);
            \coordinate (r23) at (-3,\raythree);
            \coordinate (r34) at (-3,-\rayone);
            \coordinate (r45) at (-3,-\raytwo);
            \coordinate (r50) at (3,-\raythree);

            \fill[face#3]
                (P)--(Q)--(r01)--(r50)--(M)--cycle;
            \fill[face#4]
                (Q)--(r01)--(r12)--cycle;
            \fill[face#5]
                (P)--(Q)--(r12)--(3,2.2)--(-3,2.2)--(r23)--cycle;
            \fill[face#6]
                (M)--(N)--(r34)--(r23)--(P)--cycle;
            \fill[face#7]
                (N)--(r34)--(r45)--cycle;
            \fill[face#8]
                (M)--(N)--(r45)--(-3,-2.2)--(3,-2.2)--(r50)--cycle;

            \draw[outeredge] (r01)--(Q)--(r12);
            \draw[outeredge] (r23)--(P);
            \draw[outeredge] (r34)--(N)--(r45);
            \draw[outeredge] (r50)--(M);

        \end{scope}

        \ifdim\heightfactor pt>0pt\relax
            \draw[#9,line width=1.6pt]
                (Q)--(P)--(M)--(N);
        \else
            \fill[ink] (0,0) circle (1.3pt);
        \fi

    \end{scope}

    \draw[ink!65,line width=.5pt]
        (0,0) circle (1.4);

\end{scope}
}

% Names of the cells in a frame with t<0, or in its mirror image
\newcommand{\filmlabels}[6]{%
    \node[font=\scriptsize] at (.87,-.41)  {$F_{#1}$};
    \node[font=\scriptsize] at (.93,.74)   {$F_{#2}$};
    \node[font=\scriptsize] at (.22,.98)   {$F_{#3}$};
    \node[font=\scriptsize] at (-.87,.41)  {$F_{#4}$};
    \node[font=\scriptsize] at (-.93,-.74) {$F_{#5}$};
    \node[font=\scriptsize] at (-.22,-.98) {$F_{#6}$};
}

% Formation: t<0
\foreach \panelshift/\parameter/\timelabel in {
    0/0.1/{-\tfrac{1}{10}},
    3.05/0.05/{-\tfrac{1}{20}}
}{
    \begin{scope}[xshift=\panelshift cm]
        \filmpanel{\parameter}{7*\parameter}
            {0}{1}{2}{3}{4}{5}{closing}
        \filmlabels{0}{1}{2}{3}{4}{5}
        \node at (0,-1.8) {$t=\timelabel$};
    \end{scope}
}

% The junction: t=0
\begin{scope}[xshift=6.1cm]
    \filmpanel{0}{0}{0}{1}{2}{3}{4}{5}{closing}
    \node[font=\scriptsize] at (.80,-.55)  {$F_0$};
    \node[font=\scriptsize] at (.80,.55)   {$F_1$};
    \node[font=\scriptsize] at (0,.98)     {$F_2$};
    \node[font=\scriptsize] at (-.80,.55)  {$F_3$};
    \node[font=\scriptsize] at (-.80,-.55) {$F_4$};
    \node[font=\scriptsize] at (0,-.98)    {$F_5$};
    \node at (0,-1.8) {$t=0$};
\end{scope}

% Resolution: t>0, the mirror image with the cells relabelled
\foreach \panelshift/\parameter/\timelabel in {
    9.15/0.05/{\tfrac{1}{20}},
    12.2/0.1/{\tfrac{1}{10}}
}{
    \begin{scope}[xshift=\panelshift cm]
        \begin{scope}[xscale=-1]
            \filmpanel{\parameter}{7*\parameter}
                {4}{3}{2}{1}{0}{5}{opening}
            \filmlabels{4}{3}{2}{1}{0}{5}
        \end{scope}
        \node at (0,-1.8) {$t=\timelabel$};
    \end{scope}
}

\end{tikzpicture}

\caption{The arrangement of cells induced by the graphs of
Figure~\ref{fig:graphs}, in a fixed plane and a fixed disk of radius
$1/5$, for five values of $t$.
Each cell keeps its name and color.
As $t$ increases to zero, the three red interfaces shrink and the six
cells meet at one point, forming a six-cell rosette.
For $t>0$ three green interfaces open between other pairs of cells.
Example~\ref{ex:three} gives the computation.}
\label{fig:six}

\end{figure}

For instance, the middle red interface separates $F_0$
and $F_3$.
At $t=0$ these cells meet only at $a$, and for small $t>0$
they are disjoint in a fixed neighborhood of $a$.
The middle green interface separates $F_1$ and $F_4$.
All three internal contacts change, while the six cells
retain their cyclic order on the boundary of the disk.
{%
Thus the contraction of two edges of the metric graph, followed by
their expansion with a different identification of the loops,
induces the simultaneous exchange of three interfaces
in the planar section.}
\end{example}

A deformation of the metric graph deforms the entire planar
tessellation.
The rearrangements we study are local: we follow the cells in a
fixed neighborhood of a junction, while other parts of the
tessellation change simultaneously.
A single deformation can also produce rearrangements at several
junctions, as in Example~\ref{ex:shared}.
Let $a$ be a vertex of the induced planar tessellation
at $t=0$.
We call $a$ an \emph{$r$-cell junction} if precisely
$r$ distinct two-dimensional cells are incident to it.
Fix a sufficiently small disk $D\subset P$ centered
at $a$.
An \emph{internal contact} is a pair of cells sharing
an edge whose two endpoints lie in the interior of $D$.
We consider rearrangements in which a path of trivalent
vertices and internal edges contracts to a single
junction and a second path grows out of it, while
the same cell labels occur in the same cyclic order
on the boundary of $D$.
If the set of internal contacts changes, we call the
rearrangement an \emph{$r$-cell path exchange}.
Definition~\ref{def:path} gives the precise conditions.
A T1 transition is the case $r=4$, with a single
internal edge on each side.

Example~\ref{ex:running} shows that three independent
cycles suffice to produce a six-cell rosette of this kind.
Can the same rearrangement occur in genus two?
As in the example, we contract a spanning
tree of a metric graph and expand the resulting vertex
into a tree.
The ordered, oriented loops of the common flower
identify the cycle lattices on the two sides, so that we can
follow the same lattice labels in a fixed plane throughout
the deformation.
Our main question is the following.
For which genera $g$ and which numbers of cells $r$ can a metric
graph of genus $g$ realize an $r$-cell path exchange in a fixed
planar section by a deformation through a flower?
In particular, what is the minimum genus for a given $r$, and does
every larger genus occur?
The following theorem determines all possible pairs
$(g,r)$.
The plane may be chosen for each pair and is then
kept fixed.

\begin{theorem}[Formation and resolution]
\label{thm:main}

Let $g\ge2$ and $r\ge4$ be integers.
An $r$-cell path exchange can be realized on some fixed
affine two-plane by a deformation of genus-$g$ metric
graphs through a flower as in Definition~\ref{def:family}
if and only if $r$ is even and $4\le r\le 2g$.
In particular, the minimum genus for a $2m$-cell path
exchange of this kind is $m$. For every $2\le m\le g$, the deformation can be chosen
so that the following hold in a common disk centered
at a point $a$ of the plane.

\begin{enumerate}[label=\textup{(\roman*)},leftmargin=*]
\item
As $t$ increases to zero, a spanning tree with $m-1$
edges contracts. In the plane, a path of $2m-2$ trivalent vertices and
$2m-3$ internal edges contracts to $a$.
\item
At $t=0$ the graph is the unit flower $\flower_g$ and
$a$ is a $2m$-cell junction.
\item
For small $t>0$ a spanning tree with $m-1$ edges expands.
The junction resolves into a path with the same numbers
of vertices and edges, and the cells keep their cyclic order around $a$. No pair of cells sharing a contracting internal edge
shares an expanding internal edge.
\end{enumerate}
\end{theorem}

In particular, a T1 transition requires at least two
independent cycles, and the six-cell exchange in
Example~\ref{ex:running} requires at least three.
The constructions in Section~\ref{sec:examples} attain both
bounds.
Conversely, the same rearrangements occur in every higher genus.
This can be achieved by adding unit loops to the graph, which
preserves the entire planar section.
Within this framework the number of cells participating
in an exchange therefore gives a lower bound on the genus
without determining it.
A planar rearrangement of a given size can thus be the
two-dimensional trace of a graph of arbitrarily large genus.

The two restrictions in Theorem~\ref{thm:main} come from the
geometry of the flower and are elementary.
At the instant of contraction the Voronoi polytopes are cubes in
the common cycle coordinates, and near the junction the coordinate
walls that cut the plane divide it into sectors bounded by lines
through the junction.
Each distinct line contributes two sectors, and there are at most
$g$ such lines, so that only even numbers $r\le 2g$ occur.
The parity restriction is a feature of deformations through a
flower; we expect rosettes with an odd number of cells to arise from
degenerations through other graphs.
The content of the theorem lies in the converse: for each admissible pair we construct one metric graph with tree
edges of equal length, a plane and two identifications of its loops
with those of the flower, for which both sides resolve into paths with disjoint
internal contacts.
Theorem~\ref{thm:main} is an existence statement.
The rearrangement produced by a given graph depends on the
identifications of the loops, on the tree lengths and on the
plane, as Remarks~\ref{ex:branching} and~\ref{rem:ratio} illustrate,
and we do not attempt a classification.

Sections of higher-dimensional Voronoi tessellations
also arise in stochastic geometry and in the study of
cellular microstructures.
For instance, Gusakova, Kabluchko and Th\"ale
\cite{GKT} characterize affine sections of
Poisson--Voronoi tessellations in terms of
$\beta$-Voronoi tessellations, and planar sections of
three-dimensional Voronoi tessellations have been used to
reconstruct cellular microstructures from image
data~\cite{Fuchs2026}.
A planar section of a Voronoi tessellation need not be a Voronoi
tessellation of the plane~\cite{ChiuWeygaertStoyan1996}; it is a power
diagram in the sense of~\cite{Aurenhammer1987}, and this is the
structure we use in Section~\ref{sec:proof}.
On the lattice side, the dependence of the Voronoi tessellation of
$\Z^g$ on the quadratic form is the subject of Voronoi's reduction
theory~\cite{Voronoi1908}.
At the flower the form is diagonal, and the planar section is the
arrangement of lines cut out by the coordinate walls of the cubic
tessellation.
Such sections of the cubic tessellation by a plane are familiar from de Bruijn's
multigrid construction of quasiperiodic
tilings~\cite{deBruijn1981}.
Our interest is in how this arrangement resolves when the form
leaves the diagonal locus along the directions given by a metric
graph.

The paper is organized as follows.
Section~\ref{sec:setup} recalls the quadratic form of a metric graph
and defines planar sections and path exchanges.
Section~\ref{sec:flower} counts the cells incident to a junction at a
flower, which gives the lower bound on the genus, and constructs a
family of graph expansions.
Section~\ref{sec:proof} relates the tree lengths to regular
triangulations of a polygon associated with the junction and proves
Theorem~\ref{thm:main}.
Section~\ref{sec:examples} computes a T1 transition in genus two and
the six-cell rosette of Example~\ref{ex:running}, varies the plane,
and gives a deformation in genus four in which a T1 transition and a
six-cell rosette occur together.
Section~\ref{sec:discussion} discusses the interpretation of the
graph as a network of interactions underlying the arrangement of
cells, and directions in which the model can be developed.

\section{Metric graphs and planar sections}
\label{sec:setup}

We recall the quadratic form associated with a metric graph and
explain how the contraction of a spanning tree gives common cycle
coordinates for different graphs of the same genus.
We then define planar sections of Voronoi tessellations and the
local rearrangements studied in this paper.
The material of Sections~\ref{sec:matrix} and~\ref{sec:contract} is
standard.
For the lattice of integral cycles of a graph, tropical Jacobians
and the associated Voronoi decompositions, we refer to
\cite{OdaSeshadri1979,BHN1997,MikhalkinZharkov2008,BMV,CMV,Banana}.

\subsection{Cycle matrices and quadratic forms}
\label{sec:matrix}

We describe how a choice of integral cycle basis and
edge lengths determines a positive definite quadratic
form on the cycle space. Let $G=(V,E)$ be a finite connected graph, allowing loops
and parallel edges.
Write $V=\{v_0,\ldots,v_{n-1}\}$ and
$E=\{e_1,\ldots,e_N\}$.
A \emph{metric graph} is a pair $(G,\ell)$, where
$\ell\colon E\to\R_{>0}$ assigns a positive length
$\ell_i=\ell(e_i)$ to each edge.
The genus of $G$ is $g=N-n+1$. Choose an orientation of every edge.
We identify the oriented edges with the standard basis
vectors of $\R^E$ and denote by $\delta_j$ the standard
basis vector of $\R^V$ corresponding to $v_j$.
The boundary map $\partial\colon\R^E\to\R^V$ is defined
on an edge $e_i$ oriented from $v_j$ to $v_k$ by
$\partial e_i=\delta_k-\delta_j$.
In particular, a loop has zero boundary. The \emph{real cycle space} and the \emph{integral cycle
lattice} of $G$ are $
 H_1(G,\R)=\ker\partial$ and  $H_1(G,\Z)=\ker\partial\cap\Z^E$.
Thus an edge vector $c=\sum_{i=1}^N c_i e_i$ is a cycle
if and only if, at every vertex, the sum of the coefficients
of the incoming edges equals the sum of the coefficients
of the outgoing edges. The cycle space $H_1(G,\R)$ has dimension $N-n+1=g$. Choose an integral basis $\gamma_1,\ldots,\gamma_g$ of
$H_1(G,\Z)$.
Writing each basis cycle in the oriented edge basis as
$\gamma_j=\sum_{i=1}^N b_{ij}e_i$, we obtain the \emph{cycle basis matrix} $ B=(b_{ij}) \in\Z^{N\times g}.$ The rows of $B$ correspond to the edges of $G$ and its
columns to the basis cycles.
Our convention is the transpose of the cycle matrix
convention in~\cite[Section~2]{Banana}. A cycle $c=\sum_{j=1}^g z_j\gamma_j$ has cycle coordinates
$z=(z_1,\ldots,z_g)^{\mathsf T}$ and edge coordinates $Bz$.
Thus the map $z\mapsto Bz$ identifies $\R^g$ with
$H_1(G,\R)$ and $\Z^g$ with $H_1(G,\Z)$. The edge lengths determine the diagonal matrix
$D_\ell=\diag(\ell_1,\ldots,\ell_N)$.
They define an inner product on $\R^E$ for which the
oriented edges are pairwise orthogonal and
$\langle e_i,e_i\rangle_\ell=\ell_i$.
Restricting this inner product to the cycle space gives
the period matrix and the squared norm of a cycle with coordinates $z$ 
\begin{equation}\label{eq:gram}
     Q=B^{\mathsf T}D_\ell B, \quad \quad \quad    \|z\|_Q^2
 =z^{\mathsf T}Qz
 =(Bz)^{\mathsf T}D_\ell(Bz)
 =\sum_{i=1}^N\ell_i(Bz)_i^2.
\end{equation}
Since the columns of $B$ are linearly independent and
the edge lengths are positive, $Q$ is positive definite.

\begin{example}[A metric graph of genus two]
\label{ex:banana}

Consider the graph with two vertices $v_0,v_1$ joined
by three parallel edges $e_1,e_2,e_3$ of lengths $1,1,s$,
respectively, where $s>0$.
Its genus is $3-2+1=2$. Orient $e_1,e_3$ from $v_0$ to $v_1$ and $e_2$ from
$v_1$ to $v_0$, as in Figure~\ref{fig:banana}.

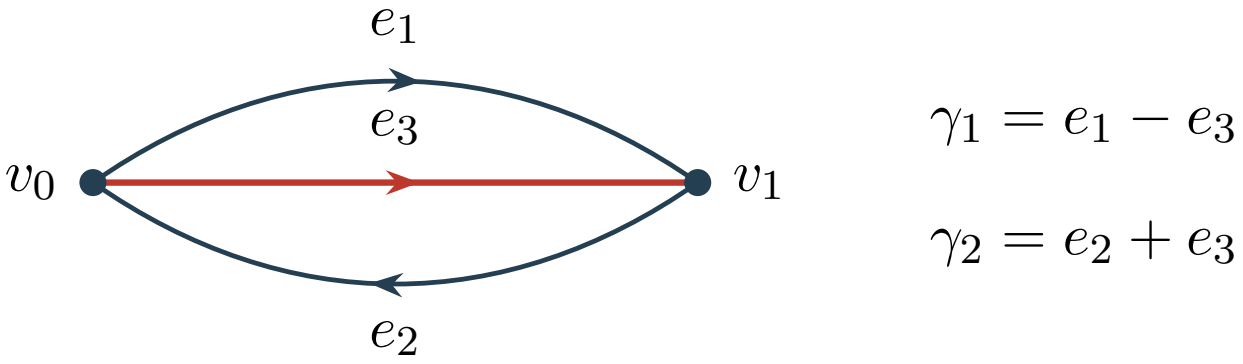
\begin{figure}[!ht]
\centering
\begin{tikzpicture}[line cap=round,line join=round]

\coordinate (a) at (0,0);
\coordinate (b) at (4,0);

\draw[fixededge] (a) to[bend left=35]
 node[above=3pt] {$e_1$} (b);

\draw[fixededge] (b) to[bend left=35]
 node[below=3pt] {$e_2$} (a);

\draw[contracting] (a)--node[above=3pt] {$e_3$} (b);

\node[vertex,label=left:$v_0$] at (a) {};
\node[vertex,label=right:$v_1$] at (b) {};

\node[anchor=west] at (5.4,.4)
 {$\gamma_1=e_1-e_3$};

\node[anchor=west] at (5.4,-.4)
 {$\gamma_2=e_2+e_3$};

\end{tikzpicture}
\caption{An oriented graph of genus two.
The edges $e_1,e_2$ have length one and the red edge $e_3$
has length $s>0$.
The indicated cycles give the columns of the cycle
matrix in~\eqref{eq:bananaB}.}
\label{fig:banana}
\end{figure}{The cycles $\gamma_1=e_1-e_3$ and $\gamma_2=e_2+e_3$
form an integral cycle basis.} In the edge order $(e_1,e_2,e_3)$, the cycle basis
matrix and the length matrix are
\begin{equation}\label{eq:bananaB}
 B=
 \begin{pmatrix}
 1&0\\
 0&1\\
 -1&1
 \end{pmatrix},
 \qquad
 D_\ell(s)=
 \begin{pmatrix}
 1&0&0\\
 0&1&0\\
 0&0&s
 \end{pmatrix}.
\end{equation}
By~\eqref{eq:gram},
\[
 Q_s=
 \begin{pmatrix}
 1+s&-s\\
 -s&1+s
 \end{pmatrix},
 \qquad
 \|z\|_{Q_s}^2=z_1^2+z_2^2+s(z_2-z_1)^2.
\]
As $s$ decreases to zero, the edge $e_3$ contracts and
the two vertices coincide.
The remaining edges become loops at a single vertex.
The resulting graph is the unit flower $\flower_2$ and
$Q_s$ converges to $I_2$.

The same computation applies to the banana graph of genus $g$,
which has two vertices joined by $g+1$ parallel
edges~\cite[Figure~3.1]{Banana}.
If $e_{g+1}$ has length $s$ and the remaining edges have length
one, the fundamental cycles are $\gamma_i=e_i+\varepsilon_ie_{g+1}$,
where $\varepsilon_i=-1$ if $e_i$ has the orientation of $e_{g+1}$
and $\varepsilon_i=1$ otherwise, and $Q_s=I_g+s\,\varepsilon\varepsilon^{\mathsf T}$, $
 \|z\|_{Q_s}^2=\sum_{i=1}^g z_i^2+s\,(\varepsilon\cdot z)^2$. We return to this graph in Example~\ref{ex:two} to
construct a T1 transition.
\end{example}

\begin{remark}[The tropical Jacobian]

The real torus $H_1(G,\R)/H_1(G,\Z)$, equipped with
the quadratic form induced by the edge lengths, is the
tropical Jacobian of $G$~\cite{BMV,CMV}.
In the chosen cycle coordinates it is represented by
$\R^g/\Z^g$ together with $Q$. We work in the covering space $\R^g$, where the integral
cycles give distinct sites of the Voronoi tessellation.
\end{remark}

\subsection{Cycle coordinates under contraction}
\label{sec:contract}

We identify the cycle lattice of a graph with that of the flower
obtained by contracting a spanning tree, and use this to compare the
quadratic forms of two expansions of a common flower.

A \emph{spanning tree} $T$ of $G$ is a connected acyclic
subgraph containing all vertices of $G$.
It has $n-1$ edges. The contraction map $q_T\colon G\to G/T$ identifies the
whole tree $T$ to a single vertex.
Every edge outside $T$ becomes a loop, since both of its
endpoints belong to $T$.
There are $N-(n-1)=g$ such edges.
Thus $G/T$ is a flower graph $\flower_g$. Conversely, an \emph{expansion} of $\flower_g$ consists of
a connected graph $G$, a spanning tree $T$ of $G$ and an
identification $G/T\simeq\flower_g$.
One may construct an expansion by starting with a tree
and choosing, for each loop of the flower, two vertices
of the tree as the endpoints of the corresponding edge.
These vertices are allowed to coincide. Order the edges so that $e_1,\ldots,e_g$ lie outside $T$
and $e_{g+1},\ldots,e_N$ belong to $T$. For each $1\le i\le g$, let $\tau_i$ be the unique path
in $T$ from the terminal vertex of $e_i$ back to its
initial vertex.
We regard $\tau_i$ as a signed sum of oriented edges,
with a negative coefficient for every edge traversed
against its orientation.
If $e_i$ is a loop, we take $\tau_i=0$.
The \emph{fundamental cycle} associated with $e_i$ is
$\gamma_i=e_i+\tau_i$.

\begin{proposition}[Cycle coordinates under contraction]
\label{prop:cycle-coordinates}

Let $T$ be a spanning tree of a connected graph $G$ of
genus $g$.
The fundamental cycles $\gamma_1,\ldots,\gamma_g$ form
an integral basis of $H_1(G,\Z)$.
In the edge order specified above, the corresponding
cycle basis matrix has the block form
\begin{equation}\label{eq:blockB}
 B=
 \begin{pmatrix}
 I_g\\ A
 \end{pmatrix},
 \qquad
 A\in\{-1,0,1\}^{(n-1)\times g}.
\end{equation}
The contraction $q_T$ induces the isomorphism
\begin{equation}\label{eq:ident}
 \begin{aligned}
 (q_T)_*\colon H_1(G,\Z)&\longrightarrow
 H_1(G/T,\Z)\simeq\Z^g,\\
 \sum_{j=1}^N c_j e_j&\longmapsto
 (c_1,\ldots,c_g)^{\mathsf T},
 \end{aligned}
\end{equation}
where the loops of $G/T$ inherit the order and
orientations of $e_1,\ldots,e_g$.
\end{proposition}
\begin{proof}
For $1\le j\le g$, the edge $e_j$ occurs in $\gamma_j$ with
coefficient one and in no other fundamental cycle.
Hence the fundamental cycles are linearly independent, and for
every integral cycle $c=\sum_{j=1}^N c_je_j$ the cycle
$c-\sum_{i=1}^g c_i\gamma_i$ is supported on $T$.
A cycle supported on a tree vanishes, so
$c=\sum_{i=1}^g c_i\gamma_i$.
This proves the first assertion and gives~\eqref{eq:blockB}, where
the columns of $A$ record the signed tree paths $\tau_1,\ldots,\tau_g$.
Finally, the contraction sends every tree edge to the contracted
vertex and therefore each $\gamma_i$ to the loop corresponding to
$e_i$, which gives~\eqref{eq:ident}.
\end{proof}

We now compare two expansions of a common flower graph.
Fix a flower $\flower_g$ with ordered, oriented loops
$\lambda_1,\ldots,\lambda_g$.
Their homology classes form an integral basis and determine
the identification $H_1(\flower_g,\Z)\longrightarrow\Z^g$, $[\lambda_i]\longmapsto\vece_i$,
where $\vece_1,\ldots,\vece_g$ are the standard basis
vectors of $\Z^g$. For each $\sigma\in\{-,+\}$, let $G_\sigma$ be a connected
graph of genus $g$ and choose a spanning tree $T_\sigma$
of $G_\sigma$.
The two graphs may have different numbers of vertices
and edges. Choose graph isomorphisms
$\iota_\sigma\colon G_\sigma/T_\sigma\to\flower_g$
specifying the correspondence between the surviving
edges and the oriented loops of the common flower.
Composing with the contraction maps gives $q_\sigma=\iota_\sigma\circ q_{T_\sigma}
 \colon G_\sigma\longrightarrow\flower_g$.

\begin{definition}[Deformation through a flower]
\label{def:family}

With the above data, fix $s_0>0$.
For each $\sigma\in\{-,+\}$, let $\ell_\sigma\colon(0,s_0)\longrightarrow
 \R_{>0}^{E(G_\sigma)}$, $s\longmapsto\ell_\sigma(s)$
be continuous.
Thus $\ell_\sigma(s)$ is a length function on the edges
of $G_\sigma$ for each fixed $0<s<s_0$.

Let $\ell_0\colon E(\flower_g)\to\R_{>0}$ be a fixed
length function on the flower and write
$\ell_{0,i}=\ell_0(\lambda_i)$. A \emph{deformation through a flower} is a one-parameter
family of metric graphs $(G(t),\ell(t))$, for
$-s_0<t<s_0$, given by
\begin{equation}\label{eq:deformation}
 G(t)=
 \begin{cases}
 G_-,&t<0,\\
 \flower_g,&t=0,\\
 G_+,&t>0,
 \end{cases}
 \qquad
 \ell(t)=
 \begin{cases}
 \ell_-(-t),&t<0,\\
 \ell_0,&t=0,\\
 \ell_+(t),&t>0,
 \end{cases}
\end{equation}
subject to the following conditions for each
$\sigma\in\{-,+\}$.

\begin{enumerate}[label=\textup{(\roman*)},leftmargin=*]
\item
For every edge $e\in E(T_\sigma)$, the length
$\ell_\sigma(s)(e)$ tends to zero as $s\to0^+$.

\item
For every edge $e$ outside $T_\sigma$ corresponding to
the loop $\lambda_i$ under $q_\sigma$, the length
$\ell_\sigma(s)(e)$ tends to $\ell_{0,i}$ as $s\to0^+$.
\end{enumerate}
\end{definition}

Throughout the paper we write $s=|t|$.
In the constructions of Sections~\ref{sec:flower}
and~\ref{sec:proof}, every edge outside the tree has
length one and the tree lengths depend linearly on $s$.
More precisely, we take
\begin{equation}\label{eq:linear-lengths}
 \ell_\sigma(s)(e)=
 \begin{cases}
 1,&e\notin E(T_\sigma),\\
 sw_e^\sigma,&e\in E(T_\sigma),
 \end{cases}
\end{equation}
where the $w_e^\sigma$ are fixed positive real numbers.
For the realization in Theorem~\ref{thm:main}, all these
numbers can be chosen equal to one.

By Proposition~\ref{prop:cycle-coordinates}, the maps
$q_-$ and $q_+$ induce isomorphisms
\[
 H_1(G_-,\Z)
 \xrightarrow{\ (q_-)_*\ }
 H_1(\flower_g,\Z)
 \xleftarrow{\ (q_+)_*\ }
 H_1(G_+,\Z).
\]
In particular, for each $i=1,\ldots,g$ there are unique
integral cycles $\gamma_i^\sigma$ satisfying
$(q_\sigma)_*(\gamma_i^\sigma)=[\lambda_i]$. An isomorphism $H_1(G,\Z)\simeq\Z^g$ is called a
\emph{marking}.
The above construction provides markings of $G_-$ and
$G_+$ through the common flower.

For $\sigma\in\{-,+\}$, fix orientations and an edge
order $e_1^\sigma,\ldots,e_{N_\sigma}^\sigma$ on
$G_\sigma$.
Let $B_\sigma\in\Z^{N_\sigma\times g}$ be the cycle
basis matrix whose columns represent
$\gamma_1^\sigma,\ldots,\gamma_g^\sigma$. Writing $\ell_{\sigma,i}(s)=\ell_\sigma(s)(e_i^\sigma)$,
we obtain
\begin{equation}\label{eq:branch-matrices}
 D_\sigma(s)=
 \diag\bigl(\ell_{\sigma,1}(s),\ldots,
            \ell_{\sigma,N_\sigma}(s)\bigr),
 \qquad
 Q_\sigma(s)=B_\sigma^{\mathsf T}D_\sigma(s)B_\sigma.
\end{equation}
The matrices $B_\sigma$ are fixed on their respective sides
of the contraction.
The dependence on $s$ enters through the length matrices
$D_\sigma(s)$.
Although $N_-$ and $N_+$ may differ, both period matrices
have size $g\times g$.

\begin{proposition}[Quadratic forms under contraction]
\label{prop:contraction}

A deformation through a flower as in
Definition~\ref{def:family} determines a continuous family
of positive definite quadratic forms
\begin{equation}\label{eq:signed}
 Q(t)=
 \begin{cases}
 Q_-(-t),&t<0,\\
 Q_0,&t=0,\\
 Q_+(t),&t>0,
 \end{cases}
 \qquad
 Q_0=\diag(\ell_{0,1},\ldots,\ell_{0,g}).
\end{equation}
For the length functions in~\eqref{eq:linear-lengths},
the matrices have the form $Q_\sigma(s)=I_g+sM_\sigma$, $\sigma\in\{-,+\}$, where $M_\sigma$ is a fixed positive semidefinite matrix.
\end{proposition}

\begin{proof}
Order the edges outside $T_\sigma$ first.
By Proposition~\ref{prop:cycle-coordinates}, the matrix $B_\sigma$
consists of a signed permutation matrix $R_\sigma$, recording the
order and orientations of the surviving edges relative to the loops
of the flower, above a block $A_\sigma$ whose rows correspond to the
tree edges.
Hence
\[
 Q_\sigma(s)=
 R_\sigma^{\mathsf T}D_{\sigma,\mathrm{out}}(s)R_\sigma
 +A_\sigma^{\mathsf T}D_{\sigma,T}(s)A_\sigma,
\]
where the two diagonal matrices contain the lengths of the edges
outside and inside the tree. By conditions~\textup{(i)} and~\textup{(ii)} of
Definition~\ref{def:family}, the second term converges to zero and
the first to $Q_0$ as $s\to0^+$. Positive definiteness follows from~\eqref{eq:gram}.
Under~\eqref{eq:linear-lengths} the two terms are $I_g$ and
$sA_\sigma^{\mathsf T}W_\sigma A_\sigma$, where $W_\sigma$ is the diagonal matrix of relative tree lengths.
Thus $M_\sigma=A_\sigma^{\mathsf T}W_\sigma A_\sigma$, which is
positive semidefinite.
\end{proof}

\begin{example}[Two expansions of the same flower]
\label{ex:twoexpansions}

Return to the genus-three deformation in
Figure~\ref{fig:graphs}.
Both graphs have five edges and the common length matrix
$D_\sigma(s)=\diag(1,1,1,s,s)$.

The spanning tree consists of the edges $e_4,e_5$.
On the contracting side the fundamental cycles are
$\gamma_1=e_1+e_4+e_5$, $\gamma_2=e_2+e_5$ and $\gamma_3=e_3+e_4$.
On the expanding side, the attachments of $e_1$ and $e_3$
are interchanged.

The two cycle matrices in the common loop coordinates are
\begin{equation}\label{eq:threeB}
 B_-=
 \begin{pmatrix}
 1&0&0\\
 0&1&0\\
 0&0&1\\
 1&0&1\\
 1&1&0
 \end{pmatrix},
 \qquad
 B_+=
 \begin{pmatrix}
 1&0&0\\
 0&1&0\\
 0&0&1\\
 1&0&1\\
 0&1&1
 \end{pmatrix}.
\end{equation}
Here the rows of each matrix are indexed by the edge names
$e_1,\ldots,e_5$ on its own side. The first three rows agree. The last two rows determine the contributions of the
tree edges to the squared norms,
\begin{equation}\label{eq:threenorm}
 \begin{aligned}
 \|z\|_{Q_-(s)}^2
 &=\|z\|^2+s(z_1+z_3)^2+s(z_1+z_2)^2,\\
 \|z\|_{Q_+(s)}^2
 &=\|z\|^2+s(z_1+z_3)^2+s(z_2+z_3)^2.
 \end{aligned}
\end{equation}
Both converge to the standard Euclidean squared norm as
$s\to0^+$.
\end{example}

\begin{remark}[Orientations and markings]
\label{rem:orientations}

Reversing the orientation of a graph edge while keeping
the basis cycles fixed changes the sign of the corresponding
row of $B$.
This leaves $B^{\mathsf T}D_\ell B$ unchanged. A change of integral cycle basis acts on the columns of $B$.
If $B'=BM$ with $M\in\mathrm{GL}_g(\Z)$, then
$Q'=M^{\mathsf T}QM$ and  $\|M^{-1}y-M^{-1}\nu\|_{Q'}^2
                 =\|y-\nu\|_Q^2$.
A common change of cycle coordinates therefore transports
the plane and all lattice labels together. The identification of the surviving loops on each side
of a contraction is part of the deformation.
In particular, $G_-$ and $G_+$ may be the same metric graph, with
the same spanning tree and the same length functions, the two sides
differing only in the identifications $\iota_-$ and $\iota_+$.
This is the case in all constructions of this paper.
Then, when the rows of $B_-$ and $B_+$ are indexed by the same oriented
edges of the graph, $B_+=B_-R$ for a signed permutation matrix $R$, and $Q_+(s)=R^{\mathsf T}Q_-(s)R$.
Since $\|y-\nu\|_{R^{\mathsf T}QR}=\|Ry-R\nu\|_Q$ and
$R\Z^g=\Z^g$, the section of the Voronoi tessellation of $Q_+(s)$
by a plane $P$ corresponds under $R$ to the section of the Voronoi
tessellation of $Q_-(s)$ by the plane $RP$.
Thus the underlying metric graphs retrace the same path on the two
sides of $t=0$, and the rearrangement observed in the fixed plane
$P$ is produced by the change of marking.
Equivalently, it compares the sections of the single family
$Q_-(s)$ by the two planes $P$ and $RP$.

Changing one of these identifications while keeping the
common plane and lattice labels fixed can therefore change the
pairs of cells that become neighbors.
We will see this already in Example~\ref{ex:two}.
\end{remark}

\subsection{The planar section}
\label{sec:section}

We introduce the Voronoi tessellation associated with a
positive definite quadratic form and describe the
two-dimensional cells obtained by intersecting it with
an affine plane.

Let $Q$ be a positive definite symmetric $g\times g$
matrix.
The \emph{Voronoi polytope} of a lattice site
$\nu\in\Z^g$ is
\[
 V_\nu(Q)=
 \left\{
 y\in\R^g:
 \|y-\nu\|_Q^2\le\|y-\mu\|_Q^2
 \text{ for all }\mu\in\Z^g
 \right\}.
\]
Translation by a lattice vector gives
$V_\nu(Q)=\nu+V_0(Q)$. For a point $y\in\R^g$, we denote the set of its nearest
lattice sites by
\[
 \mathcal N_Q(y)=
 \argmin_{\nu\in\Z^g}\|y-\nu\|_Q^2.
\]
Equivalently, $\nu\in\mathcal N_Q(y)$ if and only if
$y\in V_\nu(Q)$.
The set $\mathcal N_Q(y)$ is finite and nonempty, since
the closed $Q$-ball about $y$ of radius $\|y\|_Q$ contains
the origin and only finitely many lattice sites. To describe the defining inequalities of $V_\nu(Q)$,
expand the squared distance as
\[
 \|y-\nu\|_Q^2
 =y^{\mathsf T}Qy-2\nu^{\mathsf T}Qy+\nu^{\mathsf T}Q\nu.
\]
The first term is independent of the site.
Consequently, for two sites $\nu,\mu\in\Z^g$,
\begin{equation}\label{eq:halfspace}
 \|y-\nu\|_Q^2\le\|y-\mu\|_Q^2
 \quad\Longleftrightarrow\quad
 2(\mu-\nu)^{\mathsf T}Qy
 \le\|\mu\|_Q^2-\|\nu\|_Q^2.
\end{equation}
For distinct sites this is a closed half-space.
Its bounding hyperplane consists of the points equidistant
from $\nu$ and $\mu$. The Voronoi polytopes $V_\nu(Q)=\nu+V_0(Q)$
form a face-to-face tessellation of $\R^g$
by bounded convex polytopes
\cite[Remark~4.3.3]{BMV}.
The tessellation is locally finite, meaning that
every compact subset of $\R^g$ intersects only
finitely many of its polytopes.
This follows from the boundedness of $V_0(Q)$
and the discreteness of $\Z^g$. We denote by $\Vor(Q)$ the polyhedral complex consisting
of the Voronoi polytopes and all their nonempty faces.

Assume $g\ge2$.
Choose a point $a\in\R^g$ and a matrix
$U\in\R^{g\times2}$ of rank two.
They determine the affine two-plane
\begin{equation}\label{eq:affineplane}
 P=a+U\R^2
  =\{a+Ux:x\in\R^2\}.
\end{equation}
We write $x=(x_1,x_2)^{\mathsf T}$ for the parameters
of a point $y=a+Ux$ in $P$.
Denoting the rows of $U$ by $u_i^{\mathsf T}$,
with $u_i\in\R^2$, we have
$y_i=a_i+u_i\cdot x$ for $1\le i\le g$.

Since the Voronoi polytopes cover $\R^g$, their
intersections with $P$ cover the plane,
\[
 P=P\cap\left(\bigcup_{\nu\in\Z^g}V_\nu(Q)\right)
  =\bigcup_{\nu\in\Z^g}\bigl(P\cap V_\nu(Q)\bigr).
\]
Each nonempty intersection is a convex polytope of
dimension at most two.
The distinct two-dimensional intersections give a
polygonal subdivision of $P$.

More precisely, the \emph{planar section} of the
Voronoi tessellation by $P$ is the polyhedral complex
\[
 \mathcal S_P(Q)=
 \bigl\{P\cap C:C\in\Vor(Q),\ P\cap C\ne\varnothing\bigr\}.
\]
Here $C$ ranges over the Voronoi polytopes and all their
nonempty faces.
Coincident intersections are counted once.

This is a polyhedral complex, being the section of a polyhedral
complex by an affine subspace.
By local finiteness its two-dimensional elements cover $P$, and each
of them has the form $P\cap V_\nu(Q)$ for some $\nu\in\Z^g$.

\begin{definition}[Cells, labels and junctions]
\label{def:cell}

A \emph{cell} of $\mathcal S_P(Q)$ is a two-dimensional
element of the section.
Equivalently, it is a two-dimensional polygon of the form
$F=P\cap V_\nu(Q)$ for some $\nu\in\Z^g$. The set of \emph{labels} of $F$ is $L(F)=\{\nu\in\Z^g:F\subseteq V_\nu(Q)\}$. If $L(F)=\{\nu\}$, we call $\nu$ the label of $F$. Two cells are \emph{neighbors} if they share an edge of
positive length.
A vertex $a$ of the section is called an
\emph{$r$-cell junction} if precisely $r$ distinct
cells are incident to $a$.
\end{definition}

\begin{proposition}[Labels of a cell]
\label{prop:labels}
Let $F$ be a cell of $\mathcal S_P(Q)$.
For every $y\in\relint F$ we have
$L(F)=\mathcal N_Q(y)$.
Moreover, $F=P\cap V_\nu(Q)$ for every $\nu\in L(F)$.
In particular, two distinct cells cannot have a common
label.
\end{proposition}

\begin{proof}
Choose $\nu$ with $F=P\cap V_\nu(Q)$.
Then $L(F)\subseteq\mathcal N_Q(y)$ for every $y\in F$.
Conversely, let $y\in\relint F$ and $\mu\in\mathcal N_Q(y)$.
By~\eqref{eq:halfspace}, the function
$f(z)=\|z-\mu\|_Q^2-\|z-\nu\|_Q^2$ is affine on $P$.
It is nonnegative on $F$ and vanishes at the interior point $y$,
hence it vanishes on $P$.
Thus $P\cap V_\mu(Q)=P\cap V_\nu(Q)=F$, which proves both assertions.
\end{proof}

\begin{remark}[Multiple labels]
\label{rem:multiple-labels}
For a fixed quadratic form $Q$, a generic affine
two-plane gives cells with single labels.
Indeed, a cell can carry two distinct labels $\nu$ and
$\mu$ only if $P$ is contained in their bisector
hyperplane, as follows from Proposition~\ref{prop:labels}. For instance, when $Q=I_3$ and $P=\{y_3=1/2\}$,
the two Voronoi cubes centered at $(0,0,0)$ and
$(0,0,1)$ intersect $P$ in the same square.
\end{remark}

The planar section can be computed directly from the
quadratic form and the parametrization~\eqref{eq:affineplane}.
For each lattice site $\nu\in\Z^g$, put
$\beta_\nu=\|a-\nu\|_Q^2$ and
$p_\nu=2U^{\mathsf T}Q(\nu-a)\in\R^2$.
Expanding the squared distance gives
\begin{equation}\label{eq:plane-score}
 \begin{aligned}
 \|a+Ux-\nu\|_Q^2
 &=x^{\mathsf T}U^{\mathsf T}QUx
   +2(a-\nu)^{\mathsf T}QUx+\|a-\nu\|_Q^2\\
 &=x^{\mathsf T}U^{\mathsf T}QUx+\beta_\nu-p_\nu\cdot x.
 \end{aligned}
\end{equation}
The quadratic term is independent of $\nu$.
Finding the nearest lattice sites to $a+Ux$ is therefore
equivalent to minimizing the affine functions
$f_\nu(x)=\beta_\nu-p_\nu\cdot x$. {In particular, the planar section is a power diagram in the
parameter plane~\cite{Aurenhammer1987,EN}.} The polygon corresponding to a site $\nu$
is described in the parameter plane by the inequalities $(p_\mu-p_\nu)\cdot x \le\beta_\mu-\beta_\nu$ for all $\mu\in\Z^g$. We will use this description in Section~\ref{sec:proof}
to determine which cells share an edge.

\begin{figure}[!ht]
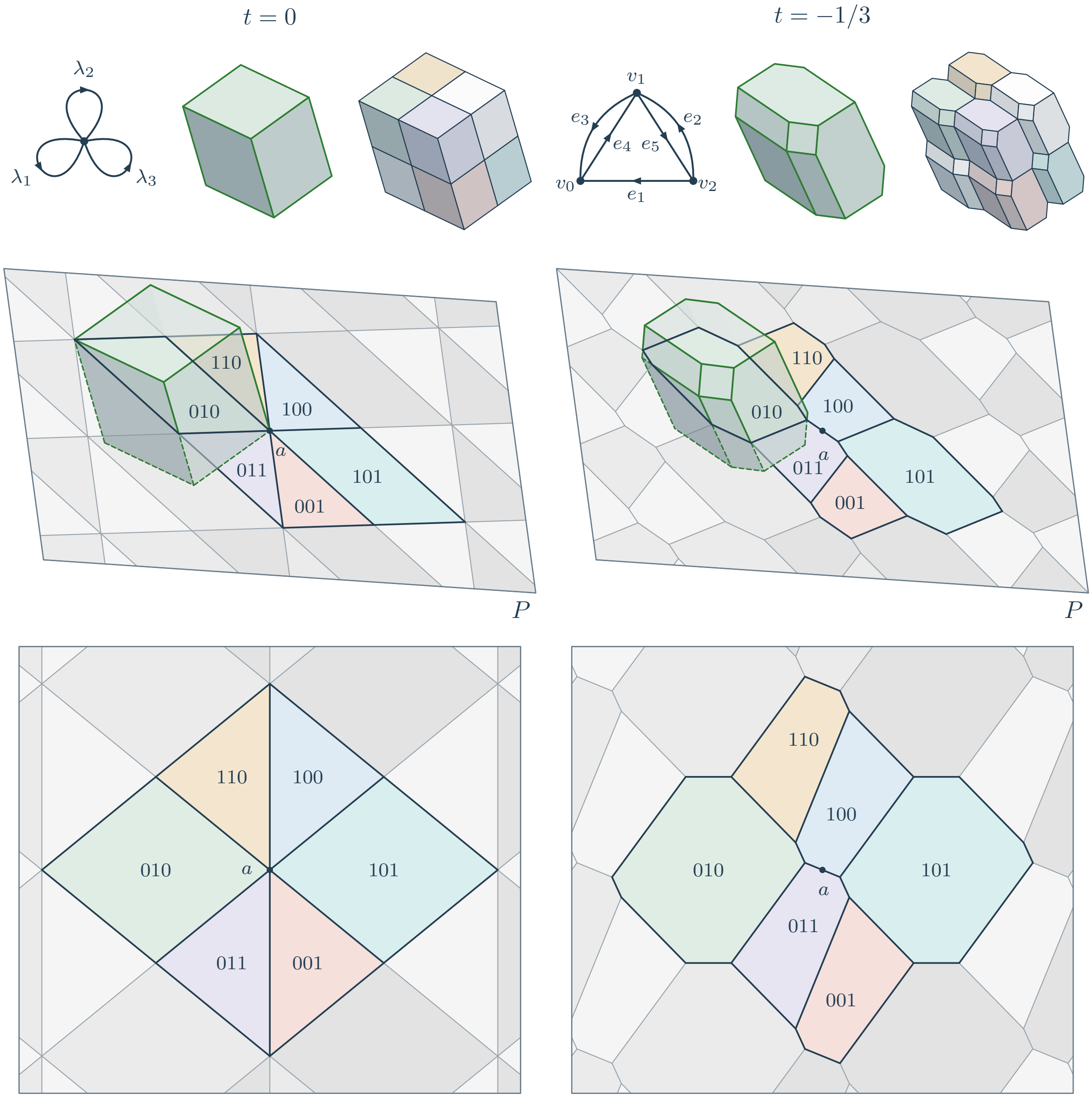

\centering
\definecolor{polyedge}{HTML}{2E7D32}

\caption{From a metric graph to an arrangement of cells in a plane,
for the deformation of Figure~\ref{fig:graphs} at $t=0$ (left) and at
$t=-1/3$ (right).
Top: the graph, the Voronoi polytope $V_{010}$, and the eight Voronoi
polytopes with sites in $\{0,1\}^3$.
Middle: the fixed plane $P$ cuts $V_{010}$, whose edges are green, and
dashed below $P$.
Bottom: the section in $P$, with the six cells around $a$ colored and
labeled by their sites; here $x_1$ increases upward and $x_2$ to the
left.
At $t=0$ the polytopes are cubes, and six of the eight cubes containing
$a$ cut $P$ in a cell.
At $t=-1/3$ each polytope has four hexagonal and eight quadrilateral
faces.
Six of the twelve are visible in the drawing, and the other six are
opposite to them.
The cell of $010$ has changed from a quadrilateral to an octagon.}
\label{fig:planarcomparison}
\end{figure}

\begin{example}[A plane in genus three]
\label{ex:plane}

Consider the plane $P$ in Example~\ref{ex:running}. The vectors $(1/2,0,-1/2)^{\mathsf T}$ and
$(-1,1,-1)^{\mathsf T}$ are linearly independent and
orthogonal to its normal vector $(1,2,1)^{\mathsf T}$.
Thus the parametrization~\eqref{eq:affineplane} takes
the form
\begin{equation}\label{eq:sixcoords}
 y=a+
 \underbrace{
 \begin{pmatrix}
 1/2&-1\\
 0&1\\
 -1/2&-1
 \end{pmatrix}
 }_{U}
 \begin{pmatrix}
 x_1\\x_2
 \end{pmatrix}.
\end{equation}
{Let $Q=I_3$ and write $ijk$ for the lattice site
$(i,j,k)^{\mathsf T}$.} The three coordinate walls through $a$ restrict to
the lines $x_2=0$, $x_2=x_1/2$ and $x_2=-x_1/2$.
They divide a neighborhood of the origin in the
parameter plane into six sectors. At $a$ there are eight nearest lattice sites,
$\mathcal N_{I_3}(a)=\{0,1\}^3$.
Only six of them give two-dimensional cells incident
to $a$, as illustrated in Figure~\ref{fig:planarcomparison}.
The Voronoi cubes of $000$ and $111$ meet $P$ only at $a$.

\end{example}

\subsection{Local changes of incidence}
\label{sec:incidence}

We define the formation and resolution of a junction
in a fixed planar section and describe how the cells
change neighbors during the rearrangement.

Let $Q(t)$ be a continuous family of positive definite
quadratic forms in fixed cycle coordinates, as in
Proposition~\ref{prop:contraction}.
For a fixed affine two-plane $P$, write
$\mathcal S(t)=\mathcal S_P(Q(t))$. The quadratic form $Q(t)$ determines which lattice sites
are nearest at time $t$.
To compare configurations at different times, we measure
distances and lengths in $P$ using the same Euclidean
metric throughout the deformation. In particular, the closed disk $D_\rho(a)$ of radius
$\rho$ centered at $a\in P$ is represented in the
parametrization $y=a+Ux$ by $\|Ux\|^2=x^{\mathsf T}U^{\mathsf T}Ux \le\rho^2$.

\begin{example}[The Euclidean metric on the section]
\label{ex:planemetric}

For the parametrization in Example~\ref{ex:plane},
we have $U^{\mathsf T}U=\diag(1/2,3)$.
Consequently, $\|y-a\|^2=x_1^2/2+3x_2^2$. The coordinates $(x_1/\sqrt2,\sqrt3\,x_2)$ identify
$P$ isometrically with the Euclidean plane.
\end{example}
Suppose that at $t=0$ the section has an $r$-cell junction
at $a$, with $r\ge4$, and that each incident cell has a
single label.
By Proposition~\ref{prop:labels}, these labels are distinct.

Motivated by T1 transitions and multicellular rosettes,
we study local rearrangements in which cells change
neighbors while retaining their cyclic order around
a junction.

The vertices and edges of $\mathcal S(t)$ form a
plane graph, called its \emph{$1$-skeleton}.
Its edges correspond to cell interfaces in the
terminology of vertex models.

We consider resolutions into trivalent vertices.
Combinatorially, these correspond to maximal
expansions of a vertex in a ribbon
graph~\cite[Section~3]{MulasePenkava1998}.

Choose a closed disk $D\subset P$ centered at $a$ and
sufficiently small that the subdivision of $D$ at $t=0$
consists of the $r$ sectors incident to $a$.
The edges of the section meet $\partial D$ in $r$ points.
The intervening open arcs determine the cyclic order of
the incident cells, which we denote by
$F_0,\ldots,F_{r-1}$.
Write $\nu^{(i)}$ for the label of $F_i$.

\begin{definition}[Resolutions and path exchanges]
\label{def:path}
Let $a$ be an $r$-cell junction of $\mathcal S(0)$ with $r\ge4$,
each of whose incident cells has a single label, and let $D$,
$F_i$ and $\nu^{(i)}$ be as above.
Fix one side of $t=0$.
We say that the $r$-cell junction at $a$ admits a \emph{resolution} in $D$ on that side if, for every sufficiently
small nonzero $t$ on the chosen side, the following
two conditions hold.

\begin{enumerate}[label=\textup{(\roman*)},leftmargin=*]

\item
The $1$-skeleton of $\mathcal S(t)$ intersects
$\partial D$ transversely at exactly $r$ points,
each lying in the relative interior of an edge
of $\mathcal S(t)$.
The open arcs between consecutive intersection
points carry the same cyclic sequence of single
labels $\nu^{(0)},\ldots,\nu^{(r-1)}$ as at $t=0$.

\item
Subdivide the edges of the $1$-skeleton at these
$r$ intersection points and retain the vertices
and edges contained in $D$.
The resulting graph is a tree, and every vertex
in the interior of $D$ has degree three.

\end{enumerate}

We call the vertices of this tree lying in the
interior of $D$ its \emph{interior vertices}.
The edges joining two interior vertices are
called \emph{internal edges}. A resolution is a \emph{path resolution} if the
subgraph induced by the interior vertices is a path. Denote by $F_i(t)$ the cell carrying the label
$\nu^{(i)}$.
The set of \emph{internal contacts} is
\[
 \mathcal C(t)=
 \bigl\{\{i,j\}:F_i(t)\text{ and }F_j(t)
 \text{ share an internal edge in }D\bigr\}.
\]
An \emph{$r$-cell path exchange} occurs at $t=0$
if both sides give path resolutions in a common
disk $D$ and there exist distinct sets
$\mathcal C_-$ and $\mathcal C_+$ such that
\[
 \mathcal C(t)=
 \begin{cases}
 \mathcal C_-,&t<0,\\
 \mathcal C_+,&t>0
 \end{cases}
\]
for all sufficiently small $|t|>0$. As time increases, the negative side describes the
\emph{formation} of the junction and the positive side
describes its \emph{resolution}.

\end{definition}

\begin{figure}[!ht]
\centering
\begin{tikzpicture}[
    font=\footnotesize,
    text=ink,
    line cap=round,
    line join=round,
    spoke/.style={
        draw=ink!75,
        line width=.65pt
    },
    core/.style={
        draw=blue!25!ink,
        line width=1.55pt
    }
]

\foreach \panelid/\dx/\heading in {
    0/0/{(a) Path resolution},
    1/3.48/{(b) Branching resolution},
    2/6.96/{(c) Four-valent vertices},
    3/10.44/{(d) Enclosed cell}
}{

    \begin{scope}[xshift=\dx cm]

    %--------------------------------------------
    % Common boundary configuration
    %--------------------------------------------

    \draw[spoke] (0,0) circle (1.45);

    \foreach \j in {0,...,5}{
        \coordinate (b\j) at ({60*\j}:1.45);
        \node at ({60*\j-30}:1.13) {$F_{\j}$};
    }

    \ifcase\panelid\relax

        %----------------------------------------
        % (a) Path resolution
        %----------------------------------------

        \coordinate (A) at (.65,.41);
        \coordinate (B) at (.17,.30);
        \coordinate (C) at (-.17,-.30);
        \coordinate (E) at (-.65,-.41);

        \draw[spoke]
            (b0)--(A)--(b1)
            (b2)--(B)
            (b3)--(E)--(b4)
            (b5)--(C);

        \draw[core]
            (A)--(B)--(C)--(E);

        \foreach \vtx in {A,B,C,E}{
            \fill[ink] (\vtx) circle (1.65pt);
        }

    \or

        %----------------------------------------
        % (b) Branching resolution
        %----------------------------------------

        \foreach \angleval/\uval/\vval in {
            30/0/1,
            150/2/3,
            270/4/5%
        }{

            \coordinate (A) at (\angleval:.66);

            \draw[spoke]
                (b\uval)--(A)--(b\vval);

            \draw[core]
                (0,0)--(A);

            \fill[ink] (A) circle (1.65pt);
        }

        \fill[ink] (0,0) circle (1.65pt);

    \or

        %----------------------------------------
        % (c) Two four-valent vertices
        %----------------------------------------

        \coordinate (A) at (60:.44);
        \coordinate (B) at (240:.44);

        \draw[spoke]
            (b0)--(A)--(b2)
            (b1)--(A)
            (b3)--(B)--(b5)
            (b4)--(B);

        \draw[core] (A)--(B);

        \foreach \vtx in {A,B}{
            \fill[ink] (\vtx) circle (1.65pt);
        }

    \or

        %----------------------------------------
        % (d) An additional enclosed cell
        %----------------------------------------

        \foreach \j in {0,...,5}{
            \coordinate (p\j) at ({60*\j}:.60);
            \draw[spoke] (b\j)--(p\j);
        }

        \draw[core,fill=ink!12]
            (p0)--(p1)--(p2)--(p3)
            --(p4)--(p5)--cycle;

        \foreach \j in {0,...,5}{
            \fill[ink] (p\j) circle (1.65pt);
        }

    \fi

    %--------------------------------------------
    % Boundary intersections and panel headings
    %--------------------------------------------

    \foreach \j in {0,...,5}{
        \draw[ink,fill=white,line width=.6pt]
            (b\j) circle (1.45pt);
    }

    \node[font=\scriptsize]
        at (0,-1.88) {\heading};

    \end{scope}
}

\end{tikzpicture}

\caption{Four ways in which six cells can meet inside a disk $D$, with
the same cyclic order on $\partial D$.
Open circles mark the points where interfaces cross $\partial D$,
filled dots the interior vertices and thick segments the internal
edges.
Only (a) and (b) are resolutions in the sense of
Definition~\ref{def:path}, and only (a) is a path resolution.}
\label{fig:resolution-types}

\end{figure}
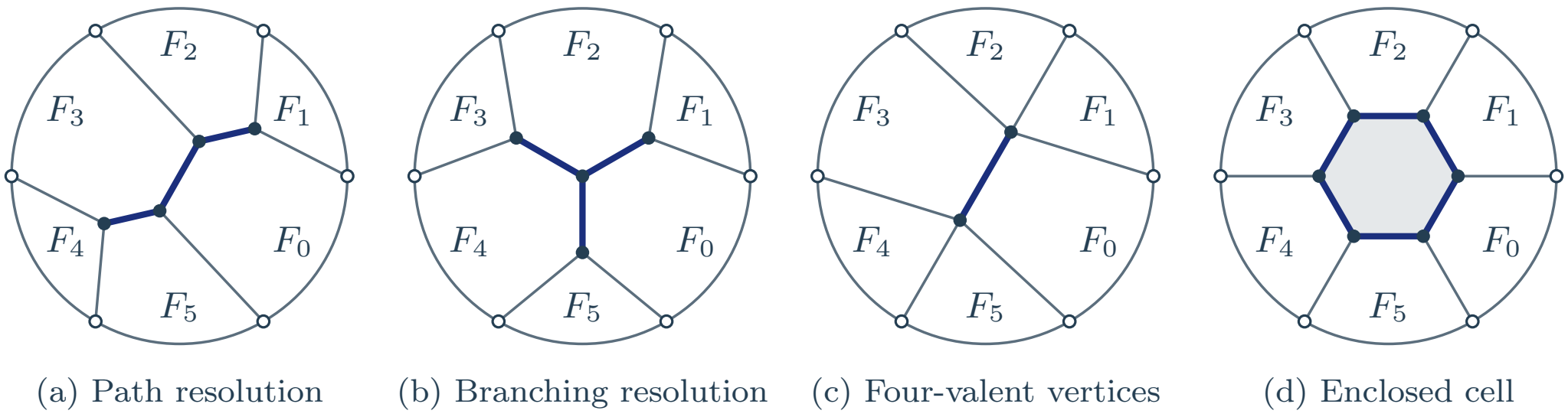

Figure~\ref{fig:resolution-types} illustrates the conditions in
Definition~\ref{def:path}.
All four configurations have the same cyclic order
of cells on the boundary of the disk.
The first two illustrate resolutions, only the first
of which is a path resolution.
The remaining two illustrate separately the roles
of trivalence and the tree condition.

\begin{remark}[Locality of the rearrangement]

A deformation of a metric graph induces a family of
tessellations of the entire plane $P$.
An $r$-cell path exchange describes the restriction
of this family to a fixed neighborhood of a junction.
No conditions are imposed on the changes of incidence
outside this neighborhood. In particular, a local rearrangement may occur
simultaneously at several points of the plane. Indeed, let
$\Lambda_P=\{\tau\in\Z^g:P+\tau=P\}$.
Since $V_{\nu+\tau}(Q(t))
 =\tau+V_\nu(Q(t))$,
every $\tau\in\Lambda_P$ induces a translation
symmetry of the planar tessellation for all $t$. Consequently, a path exchange at $a$ is repeated
at every point of $a+\Lambda_P$, with the
corresponding translated cell labels.
The group $\Lambda_P$ consists of the lattice vectors parallel
to $P$ and has rank at most two.

\end{remark}

\begin{proposition}[Combinatorics and contraction of a resolution]
\label{prop:resolution}

A resolution of an $r$-cell junction has $r$ cells
in the disk, $r-2$ interior vertices and $r-3$
internal edges.
Each cell in the disk is adjacent to exactly one
open boundary arc. Moreover, the internal edges contract to $a$ as
$t\to0$ on the chosen side.
More precisely, if $J(t)$ denotes their union, then $\max_{y\in J(t)}\|y-a\|\longrightarrow0$.

\end{proposition}

\begin{proof}
By Definition~\ref{def:path}, the tree has $r$ leaves on
$\partial D$ and $k$ trivalent interior vertices, hence $k+r-1$
edges, of which $k-1$ are internal.
Counting incidences at the interior vertices gives $3k=2(k-1)+r$,
so $k=r-2$.
Since the graph in $D$ is a tree, every region of $D$ is adjacent
to a boundary arc, and by Euler's formula there are $r$ regions.
Hence each region is adjacent to exactly one of the $r$ arcs, and
the regions belong to distinct cells, since the arcs have distinct
labels. For the contraction, let $t_n\to0$ on the chosen side and let $v_n$
be an interior vertex at time $t_n$.
After passing to a subsequence, $v_n\to v\in D$ and the three cells
incident to $v_n$ have fixed labels.
By continuity of $Q(t)$, these three sites are nearest at $v$ for
$Q(0)$.
Thus $v$ belongs to three distinct cells of the subdivision of $D$
at $t=0$, and hence $v=a$.
The internal edges are segments joining interior vertices, which
gives the claim.
\end{proof}

\begin{remark}[Independence of the disk]
\label{rem:disk}

Suppose that the junction admits a resolution in a disk $D$ on one
side of $t=0$.
Then it admits a resolution in every smaller concentric disk $D'$,
with the same internal contacts.
Indeed, by Proposition~\ref{prop:resolution} the interior vertices
converge to $a$, so they lie in the interior of $D'$ for all
sufficiently small $|t|$.
Each of the $r$ remaining edges of the tree is a straight segment
joining an interior vertex to a point of $\partial D$.
It therefore crosses $\partial D'$ exactly once and transversely,
and the arcs of $\partial D'$ between consecutive crossings lie in
the same cells as the corresponding arcs of $\partial D$. Consequently, if both sides admit resolutions, they do so in a
common disk, and the internal contacts on each side do not depend on the choice of this disk.
\end{remark}

\begin{example}[A six-cell rosette and T1 transition]
\label{ex:sixcontacts}
For $r=4$, a resolution has two trivalent vertices joined by a
single internal edge, and a path exchange is a T1 transition:
with a suitable cyclic numbering of the cells,
$\mathcal C_-=\{\{0,2\}\}$ and $\mathcal C_+=\{\{1,3\}\}$. For $r=6$, a path resolution consists of four trivalent
vertices joined by three internal edges.
In the rearrangement of Figure~\ref{fig:six}, the internal
contacts before and after the junction are $\mathcal C_-=\{\{0,2\},\{0,3\},\{3,5\}\}$ and $\mathcal C_+=\{\{2,4\},\{1,4\},\{1,5\}\}$. In particular, $\mathcal C_-\cap\mathcal C_+=\varnothing$.
All three internal contacts are replaced while the
six cells retain their cyclic order on the boundary
of the disk. This is stronger than the condition $\mathcal C_-\ne\mathcal C_+$ in Definition~\ref{def:path}.
\end{example}

\begin{remark}[The two trees]
\label{rem:twotrees}

The spanning trees of Definition~\ref{def:family} belong
to the metric graphs and determine the contraction and
expansion of the flower.
The trees in Definition~\ref{def:path} belong to the
planar Voronoi sections and describe the interfaces
between cells. Their numbers of edges are generally different.
For instance, in the genus-three deformation of
Figure~\ref{fig:graphs}, two graph edges contract,
whereas three internal interfaces disappear in
Figure~\ref{fig:six}.
\end{remark}

\FloatBarrier

\section{Expanding a flower graph}
\label{sec:flower}

In this section we establish the necessary condition
on the genus in Theorem~\ref{thm:main}.
We first count the cells incident to an arbitrary vertex
of a planar section at a flower graph.
We then construct a family of expansions and determine
which lattice sites can contribute cells near the
junction.

\subsection{Counting the cells at a junction}
\label{sec:limiting}

We determine how the dimension of the cycle space
restricts the number of cells meeting at a junction.

Consider the flower graph $(\flower_g,\ell_0)$ of
Definition~\ref{def:family}.
The oriented loops themselves give an integral cycle
basis, so $B_0=I_g$.
By Proposition~\ref{prop:contraction}, the corresponding
period matrix is
$Q_0=\diag(\ell_{0,1},\ldots,\ell_{0,g})$. Minimizing the squared distance $\|y-\nu\|_{Q_0}^2
                 =\sum_{i=1}^g\ell_{0,i}(y_i-\nu_i)^2$
amounts to rounding each coordinate independently.
Thus the Voronoi polytopes are
\begin{equation}\label{eq:cubes}
                         V_\nu(Q_0)
                         =\nu+[-1/2,1/2]^g.
\end{equation}
In particular, the Voronoi tessellation in these
coordinates is independent of the positive loop lengths.

\begin{proposition}[Number of incident cells]
\label{prop:count}

Let $P$ be an affine two-plane in $\R^g$ and let $a$
be a vertex of $\mathcal S_P(Q_0)$.
Suppose that $m$ distinct lines in $P$ are obtained by
intersecting $P$ with the coordinate walls through $a$
that do not contain $P$. Then the number $r$ of distinct cells incident to $a$
satisfies $r=2m$ with $2\le m\le g$.
\end{proposition}

\begin{proof}

By~\eqref{eq:cubes}, the walls of the tessellation lie
in the hyperplanes $y_i=k+1/2$, with $k\in\Z$.
Let $I(a)=\{i:a_i\in\Z+1/2\}$.
Choose a ball about $a$ sufficiently small that it meets
only the coordinate walls through $a$.
Inside this ball the subdivision of $P$ is determined
by the intersections $P\cap\{y_i=a_i\}$ for $i\in I(a)$. Discard the intersections equal to $P$ and count each
remaining line once.
Since $a$ is a vertex, at least two distinct lines
remain.
Consequently, $2\le m\le |I(a)|\le g$. These $m$ concurrent lines divide a sufficiently small
disk in $P$ into $2m$ sectors. To identify the cells, record for each coordinate wall
cutting $P$ which side contains a given open sector.
These signs determine all the rounding choices that
vary on the disk.
A coordinate wall containing $P$ gives the same two
rounding choices throughout the disk. The set of nearest lattice sites is therefore constant
on each open sector.
Two distinct sectors differ in at least one sign, since
the set specified by any fixed collection of strict
linear inequalities is convex.
Their nearest label sets differ in that coordinate. By Proposition~\ref{prop:labels}, the sectors belong
to distinct cells.
Hence there are exactly $2m$ incident cells.
\end{proof}

\begin{corollary}\label{cor:necessity}

If a deformation of genus-$g$ metric graphs through a
flower induces a $2m$-cell path exchange, then $g\ge m$.
No odd number of cells can participate in such an
exchange.
\end{corollary}

\begin{proof}
At $t=0$ the graph is a flower by
Definition~\ref{def:family}.
The assertion follows from Proposition~\ref{prop:count}.
\end{proof}

The argument uses only the geometry of the section at
$t=0$.
In particular, the same restriction applies to resolutions
whose interior trees are allowed to branch.
It also applies when several coordinate walls have
coincident traces or when cells have several labels,
as in Remark~\ref{rem:multiple-labels}.
For instance, for the unit flower $\flower_3$ and
$a=\frac12\one$, the plane $y_1=y_2$ gives a junction of four
cells and not six, since two of the three coordinate walls
through $a$ have the same trace.
Thus the parity of $r$ and the bound $r\le 2g$ hold for every
plane.
Our main interest is in planes in general position at $a$,
for which the walls through $a$ have distinct traces and
every cell has a single label.

\subsection{Visible cells and their cyclic order}
\label{sec:maximal}

We characterize the planes giving a junction of $2g$
cells and determine the cyclic order of their lattice
labels.

By Proposition~\ref{prop:count}, a junction of $2g$ cells
requires all $g$ coordinates of the junction to be
half-integers.
Translation by a lattice vector takes any such point
to $a=\frac12\one$, where
$\one=(1,\ldots,1)^{\mathsf T}$.
The same translation acts on the plane and on all
lattice labels. We therefore take the unit flower and consider the plane
\begin{equation}\label{eq:plane}
 a=\frac12\one,\qquad P=a+U\R^2,
\end{equation}
where $U\in\R^{g\times2}$ has rank two.
As in~\eqref{eq:affineplane}, we write $y=a+Ux$
and denote the rows of $U$ by $u_i^{\mathsf T}$.
The coordinate wall $y_i=1/2$ restricts to the
equation $u_i\cdot x=0$ in the parameter plane.

\begin{proposition}[A junction of maximal valency]
\label{prop:maximal}

The point $a$ in~\eqref{eq:plane} is a $2g$-cell junction
if and only if the rows of $U$ are nonzero and pairwise
nonparallel. In this case every incident cell has a single label.
For $x$ sufficiently small and off the lines
$u_i\cdot x=0$, the label of the cell containing
$a+Ux$ is the binary vector $\nu(x)$ with coordinates
\begin{equation}\label{eq:sector-sign}
 \nu_i(x)=
 \begin{cases}
 1,&u_i\cdot x>0,\\
 0,&u_i\cdot x<0.
 \end{cases}
\end{equation}
Opposite sectors have complementary labels.
\end{proposition}

\begin{proof}

A zero row corresponds to a coordinate wall containing
the entire plane.
Two nonzero parallel rows give the same line in the
parameter plane.
Thus the $g$ coordinate walls give $g$ distinct lines
exactly under the stated conditions.
The first assertion follows from
Proposition~\ref{prop:count}. For $x$ sufficiently small, every coordinate of $a+Ux$
lies strictly between zero and one.
Off the coordinate walls the nearest integer in each
coordinate is uniquely determined by the sign of
$u_i\cdot x$.
This gives~\eqref{eq:sector-sign}. Replacing $x$ by $-x$ reverses every sign.
Hence $\nu(-x)=\one-\nu(x)$.
\end{proof}

At the center of the cube, all $2^g$ vertices are nearest,
so $\mathcal N_{I_g}(a)=\{0,1\}^g$.
Proposition~\ref{prop:maximal} determines which of these
sites give two-dimensional cells. For instance, in Example~\ref{ex:plane}, the relation
$u_1+2u_2+u_3=0$ prevents the three scalar products
$u_i\cdot x$ from having the same strict sign.
This excludes the labels $000$ and $111$ from the six
open sectors of Figure~\ref{fig:planarcomparison}. We next choose coordinates adapted to the cyclic order
of the sectors.
By Remark~\ref{rem:orientations}, a change in the order
and orientations of the loops is represented by a
signed permutation matrix $R$. The corresponding linear change of cycle coordinates
acts on displacement vectors by $z\mapsto Rz$.
To keep the center of the unit cube fixed, we use the
affine map
\begin{equation}\label{eq:affine-marking}
\Phi_R(y)=a+R(y-a).
\end{equation}
Since $a-Ra\in\Z^g$, the map $\Phi_R$ preserves the
lattice.
For every lattice site $\nu$ and every positive definite
form $Q$,
\begin{equation}\label{eq:marking}
 \|\Phi_R(y)-\Phi_R(\nu)\|_Q^2
 =\|y-\nu\|_{R^{\mathsf T}QR}^2.
\end{equation} Moreover, since $R$ is a signed permutation matrix, $\Phi_R$ is a
Euclidean isometry of $\R^g$ fixing $a$.
It preserves the cube $(1/4,3/4)^g$ and satisfies $\Phi_R(a+Ux)=a+RUx$, so that the planes $P$ and $\Phi_R(P)$ are parametrized by the
same $x\in\R^2$.
Consequently, for every Euclidean disk $D\subset P$ centered at $a$,
the map $\Phi_R$ carries the section of the Voronoi tessellation of
$R^{\mathsf T}QR$ in $D$ onto the section of the Voronoi tessellation
of $Q$ in the disk $\Phi_R(D)\subset\Phi_R(P)$ of the same radius.
A cell with label $\nu$ is sent to the cell with label $\Phi_R(\nu)$.
Incidences between cells, transversality along the boundary circle
and the cyclic order of the boundary arcs are preserved. We may therefore perform the calculation in the plane
$\Phi_R(P)=a+RU\R^2$ and pull the labels back by
$\Phi_R^{-1}$ when comparing two expansions in the
original plane.

\begin{proposition}[Cyclic order of the labels]
\label{prop:words}

Suppose the rows of $U$ are nonzero and pairwise
nonparallel.
After a signed permutation of the coordinates as
in~\eqref{eq:affine-marking}, the rows lie in a common
open half-plane in strictly increasing angular order,
measured counterclockwise.
Equivalently, $\det(u_i,u_j)>0$ for all $i<j$. In these coordinates the cyclic list of labels of the
$2g$ cells incident to $a$ is
\begin{equation}\label{eq:words}
 b_k=\sum_{j=1}^k\vece_j\quad(0\le k\le g),
 \qquad
 b_{g+k}=\one-b_k\quad(0\le k<g),
\end{equation}
where $b_0=0$ and indices are read modulo $2g$.
\end{proposition}

\begin{proof}

Choose one open sector and a direction $x_*$ in it.
Reverse the orientations of the loops for which the
corresponding scalar product $u_i\cdot x_*$ is positive.
All transformed rows now have negative scalar product
with $x_*$ and therefore lie in a common open half-plane. Order the transformed rows by increasing angle within
this half-plane. The chosen starting sector has label zero. As a direction rotates counterclockwise from $x_*$ to
$-x_*$, it crosses each of the $g$ lines exactly once,
in the chosen order.
At each crossing one coordinate of the label changes
from zero to one.
The first half-turn therefore gives the labels
$b_0,\ldots,b_g$ in~\eqref{eq:words}. By Proposition~\ref{prop:maximal}, the second half-turn
gives the complementary labels.
\end{proof}

We call the coordinates of Proposition~\ref{prop:words}
\emph{adapted coordinates}. For calculations involving a single expansion, we denote
the adapted plane and its matrix again by $P$ and $U$.

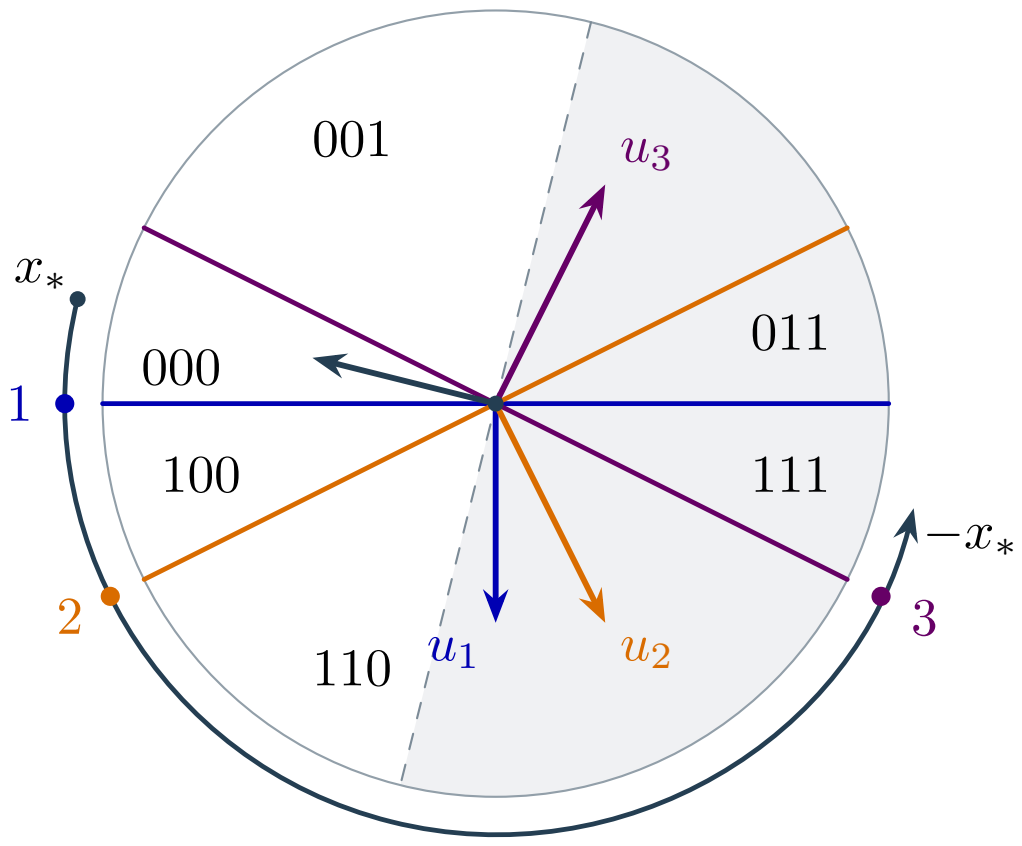
\begin{figure}[!ht]
\centering
\begin{tikzpicture}[
    font=\small,
    line cap=round,
    line join=round,
    every node/.style={inner sep=1.5pt},
    vec/.style={
        line width=1.1pt,
        -{Stealth[length=2.2mm]}
    },
    wall/.style={
        line width=.9pt
    }
]

\colorlet{rowA}{blue!70!black}
\colorlet{rowB}{orange!85!black}
\colorlet{rowC}{violet!80!black}

\pgfmathsetmacro{\sectorstart}{180-atan(1/4)}
\pgfmathsetmacro{\walltilt}{atan(1/2)}

% Half-plane u . x_* < 0
\fill[ink!7]
    ({\sectorstart+90}:2.6)
    arc[
        start angle={\sectorstart+90},
        delta angle=180,
        radius=2.6cm
    ] -- cycle;

\draw[ink!50]
    (0,0) circle (2.6);

\draw[ink!60,dashed]
    ({\sectorstart-90}:2.6)
    --
    ({\sectorstart+90}:2.6);

% The three lines u_i . x = 0
\draw[wall,rowA]
    (-2.6,0) -- (2.6,0);

\draw[wall,rowB,rotate=\walltilt]
    (-2.6,0) -- (2.6,0);

\draw[wall,rowC,rotate=-\walltilt]
    (-2.6,0) -- (2.6,0);

% The row vectors, each perpendicular to its line
\draw[vec,rowA]
    (0,0) -- (0,-1.45)
    node[below left=1pt] {$u_1$};

\draw[vec,rowB]
    (0,0) -- (.725,-1.45)
    node[below right=1pt] {$u_2$};

\draw[vec,rowC]
    (0,0) -- (.725,1.45)
    node[above right=1pt] {$u_3$};

% Starting direction
\draw[vec,ink]
    (0,0) -- (\sectorstart:1.25);

\fill[ink]
    (0,0) circle (1.5pt);

% Binary labels of the six sectors
\node at (-2.08, .24) {$000$};
\node at (-1.95,-.47) {$100$};
\node at (-.95,-1.75) {$110$};
\node at (1.95,-.47)  {$111$};
\node at (1.95, .47)  {$011$};
\node at (-.95,1.75)  {$001$};

% Counterclockwise half-turn from x_* to -x_*
\draw[vec,ink,line width=.9pt]
    (\sectorstart:2.85)
    arc[
        start angle=\sectorstart,
        delta angle=180,
        radius=2.85cm
    ];

\fill[ink]
    (\sectorstart:2.85) circle (1.5pt);

\node[above left]
    at (\sectorstart:2.85) {$x_*$};

\node[below right]
    at ({\sectorstart+180}:2.85) {$-x_*$};

% Successive crossings
\fill[rowA] (180:2.85) circle (1.8pt);
\fill[rowB] ({180+\walltilt}:2.85) circle (1.8pt);
\fill[rowC] ({360-\walltilt}:2.85) circle (1.8pt);

\node[rowA] at (180:3.15) {$1$};
\node[rowB] at ({180+\walltilt}:3.15) {$2$};
\node[rowC] at ({360-\walltilt}:3.17) {$3$};

\end{tikzpicture}

\caption{How the cyclic order of the labels arises in adapted
coordinates, in genus three.
Each line $u_i\cdot x=0$ has the color of the vector $u_i$, which
points to the side where the $i$th digit of the label is one.
The three vectors lie in the shaded half-plane $u\cdot x_*<0$ in
counterclockwise order.
During a counterclockwise half-turn from $x_*$ to $-x_*$, the lines
are crossed at the points marked $1,2,3$, and the corresponding digits
change from zero to one.}
\label{fig:adapted-order}
\end{figure}

For the plane of Example~\ref{ex:plane}, take
$x_*=(-4,1)^{\mathsf T}/\sqrt{17}$.
The signed permutation
$R(z_1,z_2,z_3)=(-z_2,z_1,-z_3)$
gives the adapted row vectors $u_1=(0,-1)^{\mathsf T}$, $u_2=(1/2,-1)^{\mathsf T}$, $u_3=(1/2,1)^{\mathsf T}$. The sector containing $x_*$, labeled $011$ in the
original coordinates of Figure~\ref{fig:planarcomparison},
is now labeled $000$.
Figure~\ref{fig:adapted-order} illustrates how the cyclic
list $000,100,110,111,011,001$ arises.

\subsection{A family of graph expansions}
\label{sec:family}

We construct a family of genus-$g$ metric graphs whose
tree lengths determine the squared distances to the
labels in~\eqref{eq:words}.

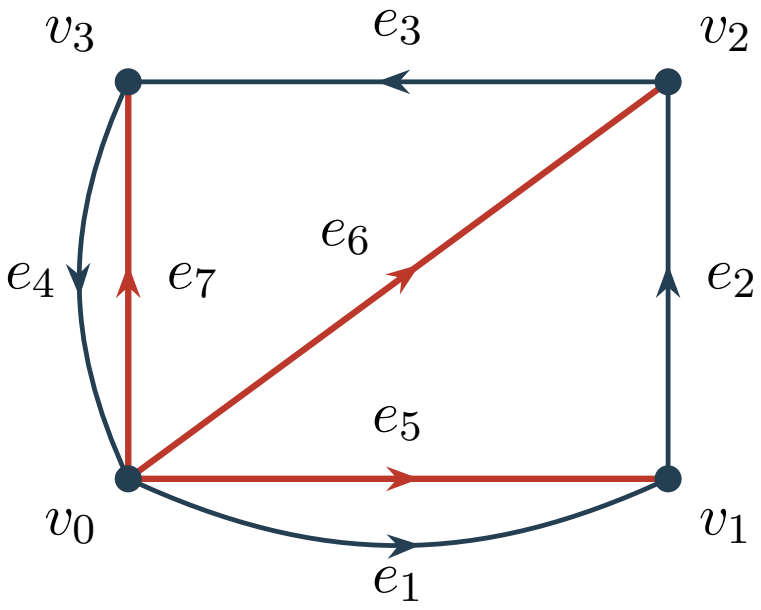
\begin{figure}[!ht]
\centering
\begin{tikzpicture}[scale=1.05,line cap=round,line join=round]

\coordinate (v0) at (0,0);
\coordinate (v1) at (3.4,0);
\coordinate (v2) at (3.4,2.5);
\coordinate (v3) at (0,2.5);

\draw[fixededge] (v0) to[bend right=25]
 node[below] {$e_1$} (v1);

\draw[fixededge] (v1)--node[right=3pt] {$e_2$} (v2);

\draw[fixededge] (v2)--node[above=3pt] {$e_3$} (v3);

\draw[fixededge] (v3) to[bend right=25]
 node[left] {$e_4$} (v0);

\draw[contracting] (v0)--node[above=3pt] {$e_5$} (v1);
\draw[contracting] (v0)--node[above left=1pt] {$e_6$} (v2);
\draw[contracting] (v0)--node[right=3pt] {$e_7$} (v3);

\node[vertex,label=below left:$v_0$] at (v0) {};
\node[vertex,label=below right:$v_1$] at (v1) {};
\node[vertex,label=above right:$v_2$] at (v2) {};
\node[vertex,label=above left:$v_3$] at (v3) {};

\node[anchor=west] at (5.0,1.25)
 {$\displaystyle
 B_4=
 \left(
 \begin{array}{rrrr}
 1&0&0&0\\
 0&1&0&0\\
 0&0&1&0\\
 0&0&0&1\\ \hline
 -1&1&0&0\\
 0&-1&1&0\\
 0&0&-1&1
 \end{array}
 \right)$};

\end{tikzpicture}
\caption{The graph $G_4$ and its cycle basis matrix $B_4$, with rows
ordered by $e_1,\ldots,e_7$.
The red edges $e_5,e_6,e_7$ form the spanning tree; their rows are
below the line.
For example, the second column represents the cycle $e_2+e_5-e_6$.}
\label{fig:generalgraph}
\end{figure}

For $g\ge2$, take the cycle on vertices
$v_0,v_1,\ldots,v_{g-1}$, writing $v_g=v_0$.
Orient its edges cyclically, so that
$e_i\colon v_{i-1}\to v_i$ for $1\le i\le g$.
For $g=2$ these are two parallel edges. Add the $g-1$ edges
$e_{g+i}\colon v_0\to v_i$ for $1\le i<g$.
These additional edges form a spanning tree $T$.
The resulting graph $G_g$ has $g$ vertices and $2g-1$
edges, hence genus $g$.
Figure~\ref{fig:generalgraph} shows $G_4$ together with its
cycle basis matrix. Following~\eqref{eq:linear-lengths}, give every edge
outside $T$ length one and give the tree edge $e_{g+i}$
length $sw_i$, where $s>0$ and $w_i>0$.
The constants $w_1,\ldots,w_{g-1}$ are fixed relative
tree lengths.
Contracting $T$ gives the unit flower $\flower_g$.

\begin{proposition}[The quadratic form of an expansion]
\label{prop:expansion}

Let $A_g\in\Z^{(g-1)\times g}$ be the matrix defined by
$(A_gz)_i=z_{i+1}-z_i$ and put
$W=\diag(w_1,\ldots,w_{g-1})$. In the fundamental cycle coordinates of
Proposition~\ref{prop:cycle-coordinates}, the cycle basis
matrix and the length matrix of $G_g$ are
\begin{equation}\label{eq:generalB}
 B_g=
 \begin{pmatrix}
 I_g\\ A_g
 \end{pmatrix},
 \qquad
 D_\ell(s)=
 \begin{pmatrix}
 I_g&0\\
 0&sW
 \end{pmatrix}.
\end{equation}
The associated \emph{period} matrix is $Q_s=I_g+sA_g^{\mathsf T}WA_g$.
In particular, $\|z\|_{Q_s}^2
 =\sum_{i=1}^g z_i^2
 +s\sum_{i=1}^{g-1}w_i(z_i-z_{i+1})^2$.
\end{proposition}

\begin{proof}
For an edge vector
$c=\sum_{i=1}^g z_i e_i+\sum_{i=1}^{g-1}\alpha_i e_{g+i}$, the
boundary coefficient at $v_i$, for $1\le i<g$, is
$z_i-z_{i+1}+\alpha_i$, and the coefficient at $v_0$ is minus the
sum of these.
Thus $c$ is a cycle exactly when $\alpha_i=z_{i+1}-z_i$ for
$1\le i<g$.
By Proposition~\ref{prop:cycle-coordinates}, the numbers
$z_1,\ldots,z_g$ are its cycle coordinates, so the tree block of
the cycle basis matrix is $A_g$.
The length matrix is given by the choice of edge lengths.
\end{proof}

For $g=2$, the graph $G_2$ agrees with the graph of
Example~\ref{ex:banana}.
For $g=3$, the graph in Figure~\ref{fig:graphs} is
isomorphic to $G_3$ after a relabeling of vertices and
edges and a suitable choice of orientations.
We make the corresponding changes of cycle coordinates
explicit in Example~\ref{ex:three}. At $s=0$, the form in Proposition~\ref{prop:expansion} becomes $Q_0=I_g$,
in agreement with Proposition~\ref{prop:contraction}. 

For a binary vector $\nu\in\{0,1\}^g$, define
\begin{equation}\label{eq:binary-height}
 h(\nu)=\sum_{i=1}^{g-1}w_i(\nu_i-\nu_{i+1})^2
       =\sum_{\{i:\nu_i\ne\nu_{i+1}\}}w_i.
\end{equation}
We refer to $h(\nu)$ as the \emph{height} of $\nu$.
By Proposition~\ref{prop:expansion}, the squared distance from
$a=\frac12\one$ to $\nu$ is
\begin{equation}\label{eq:center-distance}
                         \|a-\nu\|_{Q_s}^2
                         =\frac g4+sh(\nu).
\end{equation}

\begin{corollary}[Heights of the incident labels]
\label{cor:heights}

For the labels $b_0,\ldots,b_{2g-1}$ of
Proposition~\ref{prop:words}, the heights satisfy
\begin{equation}\label{eq:height}
 h(b_0)=h(b_g)=0,
 \qquad
 h(b_i)=h(b_{g+i})=w_i
 \quad(1\le i<g).
\end{equation}
\end{corollary}

\begin{proof}
The vectors $b_0$ and $b_g$ are constant.
For $1\le i<g$, the entries of $b_i$ change from one
to zero only between positions $i$ and $i+1$.
Its complement changes at the same position.
The assertion follows from~\eqref{eq:binary-height}.
\end{proof}

Each relative tree length $w_i$ therefore determines
the heights of one opposite pair of incident labels.
The corresponding change in squared distance from the
center is $sw_i$.

\subsection{Excluding additional lattice sites}
\label{sec:exclusion}

At the flower all $2^g$ vertices of the unit cube are
nearest to its center, whereas only $2g$ of them give
two-dimensional cells at a junction of maximal valency.
We now prove that the expansion of
Section~\ref{sec:family} introduces no additional
nearest sites in a fixed neighborhood of the junction.

This step allows us to reduce the local Voronoi problem
to a comparison of the $2g$ labels in~\eqref{eq:words}.
The reduction holds for every $s>0$ and on the whole open cube
$(1/4,3/4)^g$. Smallness of $s$ will be needed only in Section~\ref{sec:proof}.

\begin{lemma}[{Nearest sites near the junction}]
\label{lem:cube}

Let $P=a+U\R^2$ be as in~\eqref{eq:plane}, in adapted
coordinates.
Assume that all rows of $U$ are nonzero and lie in
strictly increasing angular order in a common open
half-plane.
Let $Q_s$ be the quadratic form in Proposition~\ref{prop:expansion}
with $w_i>0$. For every $s>0$ and every $y\in P\cap(1/4,3/4)^g$, $\mathcal N_{Q_s}(y) \subseteq\{b_0,\ldots,b_{2g-1}\}$.
\end{lemma}

\begin{proof}

We first reduce the minimization to the vertices of the
unit cube.
For $\mu\in\Z^g$, define
$\widetilde\mu_i=\min\{1,\max\{0,\mu_i\}\}$.
If $\mu\notin\{0,1\}^g$, this operation strictly decreases
the Euclidean distance to every $y\in(1/4,3/4)^g$.

It also weakly decreases each tree contribution
in Proposition~\ref{prop:expansion}.
Indeed, put $d=y_i-y_{i+1}$, $k=\mu_i-\mu_{i+1}$, $\widetilde k=\widetilde\mu_i-\widetilde\mu_{i+1}$. The map $u\mapsto\min\{1,\max\{0,u\}\}$ is nondecreasing
and $1$-Lipschitz.
Thus $\widetilde k$ lies between $0$ and $k$. Since $|d|<1/2$, the values of $(d-n)^2$ increase along
each of the two integer rays starting at zero.
It follows that $(d-\widetilde k)^2\le(d-k)^2$.
Consequently, every nearest lattice site belongs to
$\{0,1\}^g$. We now determine which binary vectors can minimize the
squared distance.
Write $z=y-a=Ux$ and put
$\Delta_i=\nu_i-\nu_{i+1}$ for $\nu\in\{0,1\}^g$.
By Proposition~\ref{prop:expansion},
\begin{equation}\label{eq:energy}
 \begin{aligned}
 \|y-\nu\|_{Q_s}^2-\|y\|_{Q_s}^2=-2\sum_{i=1}^g z_i\nu_i+s\sum_{i=1}^{g-1}w_i
 \bigl(\Delta_i^2
       -2(z_i-z_{i+1})\Delta_i\bigr).
 \end{aligned}
\end{equation}
Every nonzero jump $\Delta_i$ contributes a strictly
positive term to the second sum, since
$|z_i-z_{i+1}|<1/2$. By Proposition~\ref{prop:words}, the row directions lie
in an angular interval of length less than $\pi$.
For $x\ne0$, at most one direction perpendicular to $x$
belongs to this interval.
Hence the entries $z_i=u_i\cdot x$ change sign at
most once when zeros are ignored. The transformation
$(\nu,z)\mapsto(\one-\nu,-z)$ preserves the
distance comparison.
We may therefore assume that, for some $0\le j\le g$, $z_i\ge0$ when $i\le j$ and $z_i\le0$ when $i>j$.
This also includes the case $x=0$. Suppose that a minimizing binary vector has
$(\nu_k,\nu_{k+1})=(0,1)$ for some $k$.
If $k\le j$, replace the first $k$ entries by ones.
If $k>j$, replace all entries after $k$ by zeros. In either case the linear term in~\eqref{eq:energy}
cannot increase.
The jump at $k$ disappears and every other jump is
either unchanged or removed.
Since $s>0$ and all $w_i$ are positive, the total cost
strictly decreases, a contradiction. Thus every minimizing vector consists of ones followed
by zeros.
Undoing the possible complementation gives precisely
the candidates in~\eqref{eq:words}.
\end{proof}

The proof replaces an entire block of entries and not a single
one.
Changing a single entry could move a jump to a
position with a larger weight, whereas replacing the entire
block prevents the creation of new jumps.

\section{Prescribing contacts in the Voronoi section}
\label{sec:proof}

In Section~\ref{sec:flower}, we determined the number
and cyclic order of the cells incident to a junction
and constructed a family of graph expansions for which
no additional lattice sites intervene locally.
It remains to determine which pairs of these cells
share internal edges after expansion.

We address this question using regular triangulations
of a centrally symmetric polygon associated with the
junction.
We then construct two expansions of the same flower
whose planar sections give path resolutions with
disjoint sets of internal contacts, establishing
the sufficiency in Theorem~\ref{thm:main}.

\subsection{The polygon associated with a junction}
\label{sec:polygon}

We associate a polygon with the junction and describe
how its vertices and diagonals encode the cells and
their internal contacts.

Let $P=a+U\R^2$ be in adapted coordinates as in
Proposition~\ref{prop:words}, and let $Q_s$ be the
quadratic form in Proposition~\ref{prop:expansion}.
By Lemma~\ref{lem:cube}, it suffices to compare the
$2g$ labels $b_0,\ldots,b_{2g-1}$ in a neighborhood
of $a$ for $s>0$. Put $h_i=h(b_i)$.
Applying~\eqref{eq:plane-score} and
\eqref{eq:center-distance} to these labels gives
\[
 \|a+Ux-b_i\|_{Q_s}^2
 =\|Ux\|_{Q_s}^2+\frac g4
  +sh_i-2(b_i-a)^{\mathsf T}Q_sUx.
\]
Define
\begin{equation}\label{eq:polygon}
 p_i(s)=2U^{\mathsf T}Q_s(b_i-a),
 \qquad
 K_s=\conv\{p_i(s):0\le i<2g\}.
\end{equation}
The nearest labels are determined by minimizing the
affine functions
\begin{equation}\label{eq:envelope}
                         sh_i-p_i(s)\cdot x.
\end{equation}
At $s=0$, a label $b_i$ minimizes the distance among
these candidates exactly when $p_i(0)\cdot x$ is maximal.
The directions exposing a vertex of $K_0$ correspond
to the open sector carrying its label. There is also a direct description of $K_0$ in terms
of the ambient tessellation.
The \emph{Delaunay polytope} at a Voronoi vertex is
the convex hull of its nearest sites
\cite[Section~2]{Banana}.
For the vertex $a$ of the unit flower it is
$\mathcal D_{I_g}(a)=\conv\mathcal N_{I_g}(a)=[0,1]^g$.

\begin{proposition}[The polygon of a junction]
\label{prop:polygon}
The polygon $K_0$ has $2g$ vertices in the cyclic order
$p_0(0),\ldots,p_{2g-1}(0)$ and satisfies
\begin{equation}\label{eq:cubeimage}
 K_0
 =2U^{\mathsf T}\bigl(\mathcal D_{I_g}(a)-a\bigr)
 =\sum_{j=1}^g[-u_j,u_j],
\end{equation}
where the last sum is the Minkowski sum of segments. For all sufficiently small $s>0$, the points $p_i(s)$
remain in strictly convex position in the same cyclic
order, and $p_{i+g}(s)=-p_i(s)$.
\end{proposition}

\begin{proof}

To maximize $2(\nu-a)^{\mathsf T}Ux$ on the unit cube,
one chooses $\nu_j=1$ when $u_j\cdot x>0$ and
$\nu_j=0$ when $u_j\cdot x<0$.
Off the $g$ lines $u_j\cdot x=0$, the maximizer is
unique.
By Proposition~\ref{prop:maximal}, it is exactly the
label of the sector containing $x$. Conversely, every vertex of the image of the cube is
exposed by an open set of directions.
We may choose such a direction off the $g$ lines.
Thus the vertices of the image are precisely the points
$p_i(0)$, in the cyclic order of
Proposition~\ref{prop:words}. Since $[0,1]^g-a=[-1/2,1/2]^g$, its image under
$2U^{\mathsf T}$ is the Minkowski sum
in~\eqref{eq:cubeimage}. The points $p_i(0)$ are in strictly convex position.
All signed areas of triples of distinct vertices therefore
remain nonzero with the same signs for sufficiently small
$s>0$.
Finally, $b_{i+g}=\one-b_i$ and $a=\frac12\one$ imply
$p_{i+g}(s)=-p_i(s)$.
\end{proof}

\begin{figure}[!ht]
\centering
\begin{tikzpicture}[
    font=\small,
    line cap=round,
    line join=round,
    every node/.style={inner sep=1.5pt},
    cubeedge/.style={
        draw=ink!75,
        line width=.75pt
    },
    hiddenedge/.style={
        draw=ink!45,
        dashed,
        line width=.65pt
    },
    polygonedge/.style={
        draw=ink,
        line width=.9pt
    },
    highlight/.style={
        draw=closing,
        line width=1.65pt
    },
    wall/.style={
        draw=ink,
        line width=.8pt
    }
]

%================================================
% (a) The Delaunay cube
%================================================

\begin{scope}

    % Projected cube vertices
    \coordinate (c000) at (-1.70, .70);
    \coordinate (c100) at (-1.70,-1.90);
    \coordinate (c110) at ( .65,-1.90);
    \coordinate (c010) at ( .65, .70);

    \coordinate (c001) at (-.65,1.90);
    \coordinate (c101) at (-.65,-.70);
    \coordinate (c111) at (1.70,-.70);
    \coordinate (c011) at (1.70,1.90);

    % Hidden edges
    \draw[hiddenedge]
        (c001)--(c101)--(c111);

    \draw[hiddenedge]
        (c100)--(c101);

    % Visible edges
    \draw[cubeedge]
        (c000)--(c100)--(c110)
        --(c010)--cycle;

    \draw[cubeedge]
        (c000)--(c001)--(c011)
        --(c010);

    \draw[cubeedge]
        (c110)--(c111);

    % Distinguished cube edge
    \draw[highlight]
        (c111)--(c011);

    % Vertices mapping to polygon vertices
    \foreach \lab in {000,100,110,111,011,001}{
        \fill[ink] (c\lab) circle (1.8pt);
    }

    % Vertices mapping to interior points
    \foreach \lab in {010,101}{
        \draw[ink,fill=white,line width=.8pt]
            (c\lab) circle (2.2pt);
    }

    % Labels
    \node[left=3pt]  at (c000) {$000$};
    \node[below=3pt] at (c100) {$100$};
    \node[below=3pt] at (c110) {$110$};
    \node[right=3pt] at (c111) {$111$};
    \node[above=3pt] at (c011) {$011$};
    \node[above=3pt] at (c001) {$001$};

    \node[below right=2pt] at (c010) {$010$};
    \node[above left=2pt]  at (c101) {$101$};

    \node at (0,-3.00)
        {(a) $[0,1]^3$};

\end{scope}

%================================================
% (b) The polygon K_0
%================================================

\begin{scope}[xshift=5.5cm]

    % Images under 2U^T(nu-a)
    % Uniform drawing scale .75
    \coordinate (p000) at (-.75, .75);
    \coordinate (p100) at (-.75,-.75);
    \coordinate (p110) at (0,-2.25);
    \coordinate (p111) at (.75,-.75);
    \coordinate (p011) at (.75, .75);
    \coordinate (p001) at (0,2.25);

    \coordinate (p010) at (0,-.75);
    \coordinate (p101) at (0, .75);

    % Polygon
    \fill[cellA!65]
        (p000)--(p100)--(p110)
        --(p111)--(p011)--(p001)--cycle;

    \draw[polygonedge]
        (p000)--(p100)--(p110)
        --(p111)--(p011)--(p001)--cycle;

    % Distinguished polygon side
    \draw[highlight]
        (p111)--(p011);

    % Polygon vertices
    \foreach \lab in {000,100,110,111,011,001}{
        \fill[ink] (p\lab) circle (1.8pt);
    }

    % Interior points
    \foreach \lab in {010,101}{
        \draw[ink,fill=white,line width=.8pt]
            (p\lab) circle (2.2pt);
    }

    % Labels
    \node[left=3pt]  at (p000) {$000$};
    \node[left=3pt]  at (p100) {$100$};
    \node[below=3pt] at (p110) {$110$};
    \node[right=3pt] at (p111) {$111$};
    \node[right=3pt] at (p011) {$011$};
    \node[above=3pt] at (p001) {$001$};

    \node[above=2pt] at (p101) {$101$};
    \node[below=2pt] at (p010) {$010$};

    \node at (0,-3.00)
        {(b) $K_0$};

\end{scope}

%================================================
% (c) The sectors in the parameter plane
%================================================

\begin{scope}[xshift=10.4cm]

    \pgfmathsetmacro{\walltilt}{atan(1/2)}

    % Parameter disk
    \fill[cellA!35]
        (0,0) circle (2.1);

    \draw[ink!55]
        (0,0) circle (2.1);

    % Restricted coordinate walls
    \draw[wall,rotate=\walltilt]
        (-2.1,0)--(2.1,0);

    \draw[wall,rotate=-\walltilt]
        (-2.1,0)--(2.1,0);

    \draw[wall]
        (-2.1,0)--(0,0);

    % Ray corresponding to the distinguished side
    \draw[highlight]
        (0,0)--(2.1,0);

    % Sector labels
    \node at (-1.43, .35) {$000$};
    \node at (-1.43,-.35) {$100$};
    \node at (0,-1.20)    {$110$};
    \node at (1.43,-.35)  {$111$};
    \node at (1.43, .35)  {$011$};
    \node at (0,1.20)     {$001$};

    \fill[ink]
        (0,0) circle (1.8pt);

    \node at (0,-3.00)
        {(c) $(x_1,x_2)$-plane};

\end{scope}

\end{tikzpicture}

\caption{From the Delaunay cube to the polygon of a six-cell junction,
in adapted coordinates.
(a) The eight lattice sites nearest to $a$.
(b) Their images under $\nu\mapsto 2U^{\mathsf T}(\nu-a)$: six are the
vertices of $K_0$, and two, marked by open circles, lie inside it.
(c) The six sectors at $a$; each carries the label of the vertex of
$K_0$ that its directions expose.
The red edge of the cube maps to the red side of $K_0$, whose outward
normal is the red ray between the sectors $111$ and $011$.}
\label{fig:cube-polygon}

\end{figure}
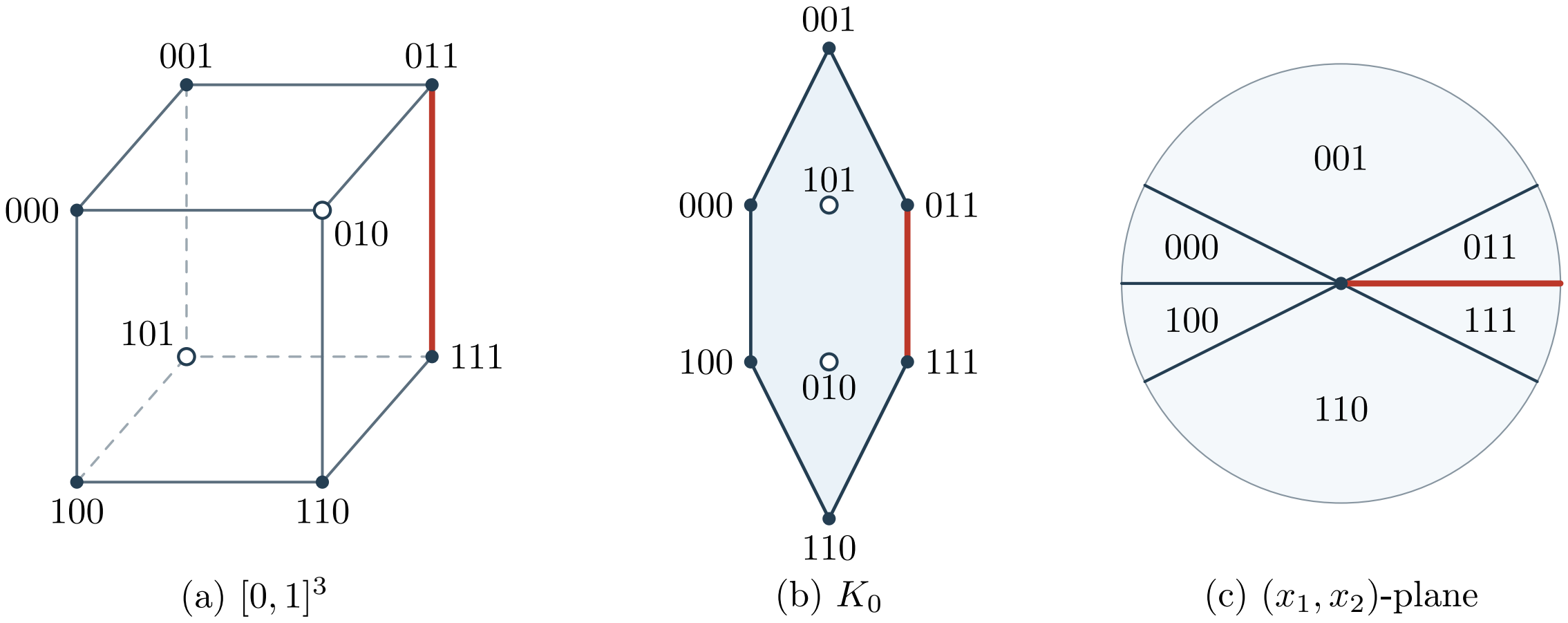

The cells lie in the affine plane $P$.
The polygon $K_0$ lies in the dual of the parameter plane.
Its vertices index the cells, and its diagonals will
encode their internal contacts. Figure~\ref{fig:cube-polygon} illustrates this
correspondence in the adapted coordinates of
Figure~\ref{fig:adapted-order}.
The sites $000$ and $111$ in the original
coordinates of Example~\ref{ex:plane}
now carry the labels $101$ and $010$, respectively.
Their images lie in the interior of $K_0$.

\subsection{Regular triangulations and internal contacts}
\label{sec:triangulations}

To see how the heights determine these contacts,
consider a convex polygon with vertices $p_i\in\R^2$
and assigned heights $h_i$.
Lift each vertex to $(p_i,h_i)\in\R^3$.
A plane of slope $\widetilde x\in\R^2$ has equation
$h=p\cdot\widetilde x+c$.
The largest intercept for which this plane lies below
all lifted points is $c=\min_i\bigl(h_i-p_i\cdot\widetilde x\bigr)$.
The plane touches exactly the lifted points attaining
this minimum.

The heights induce a \emph{regular triangulation} if
the lower facets of the convex hull of the lifted points
project to the triangles of a triangulation.
Equivalently, for each proposed triangle the affine
function taking the prescribed heights at its three
vertices must lie strictly below the height of every
other vertex~\cite{DRS}. The dual graph of a triangulation has one vertex per
triangle, with two vertices joined when their triangles
share a diagonal. 

\begin{lemma}[Contacts and regular triangulations]
\label{lem:dual}

Under the hypotheses of Lemma~\ref{lem:cube}, suppose
the heights $h_i=h(b_i)$ induce a regular triangulation
$\mathcal T$ of $K_0$. Then for every closed Euclidean disk $D\subset P$ centered at $a$
of radius $0<\rho<1/4$ there exists $s_\rho>0$, depending on $\rho$,
$U$ and the relative tree lengths, such that for all $0<s<s_\rho$
the section satisfies conditions~\textup{(i)} and~\textup{(ii)} of
Definition~\ref{def:path} in the disk $D$.
The resulting resolution has interior graph dual to $\mathcal T$:
an internal edge separates the cells with labels $b_i,b_j$ if and
only if $[p_i(0),p_j(0)]$ is a diagonal of $\mathcal T$.
\end{lemma}

\begin{proof}

Let $D$ be a disk as in the statement.
Since $\rho<1/4$, we have $D\subset P\cap(1/4,3/4)^g$.
At $s=0$, the $2g$ sectors divide $D$ as in
Definition~\ref{def:path}. By Lemma~\ref{lem:cube}, for $s>0$ the nearest labels
at $a+Ux\in D$ are exactly the minimizers of
\eqref{eq:envelope}. {To see how the junction resolves, we examine the section at
distances of order $s$ from $a$.} We introduce the rescaled coordinates
$\widetilde x=x/s$.
Substituting $x=s\widetilde x$ into
\eqref{eq:envelope} and dividing by $s>0$ preserves
the minimizers and gives the affine functions $
 h_i-p_i(s)\cdot\widetilde x$.
As $s\to0^+$, these functions converge to
$h_i-p_i(0)\cdot\widetilde x$,
retaining the prescribed heights. A point $\widetilde x$ in the rescaled diagram
represents the point $a+sU\widetilde x$ in $P$.
In particular, the fixed disk $D$ corresponds to
$\|U\widetilde x\|\le\rho/s$. By Proposition~\ref{prop:polygon}, the vertices of
$K_s$ retain their cyclic order and strict convexity.
Hence the same diagonals triangulate $K_s$. The affine interpolant on each triangle depends
continuously on $s$ down to $s=0$, since its three
vertices remain noncollinear.
The finitely many strict interpolation inequalities
persist.
Thus the same triangulation is regular on $K_s$ with
the prescribed heights. The affine functions $h_i-p_i(s)\cdot\widetilde x$ have the same
minimizers as
$\|\widetilde x-p_i(s)\|^2-\bigl(\|p_i(s)\|^2-2h_i\bigr)$,
which equals
$\|\widetilde x\|^2+2\bigl(h_i-p_i(s)\cdot\widetilde x\bigr)$.
Thus the rescaled diagram is a power diagram with
sites $p_i(s)$ and weights $\|p_i(s)\|^2-2h_i$.
The corresponding lifting heights are $2h_i$,
which induce the same regular triangulation. By the duality between power diagrams and
{lower convex hulls}~\cite[Theorem~5]{Aurenhammer1987},
{together with the description of regular triangulations as
projections of lower hulls~\cite{DRS},}
each triangle of $\mathcal T$ corresponds to a
trivalent vertex, each diagonal to a bounded edge,
and each boundary side to an unbounded ray.
{Concretely, by the supporting plane description above,
$\widetilde x$ is a vertex of the diagram exactly when the plane
of slope $\widetilde x$ touches a lower facet, and two regions share
an edge exactly when the corresponding lifted points span a lower
edge.
Since the points $p_i(s)$ are in strictly convex position, each of
them is a vertex of $\mathcal T$, so each of the $2g$ labels has a
nonempty region.}
In particular, the diagonal $[p_i(s),p_j(s)]$
corresponds to the edge separating the regions
with labels $b_i$ and $b_j$. By the supporting plane description above, the vertex
dual to a triangle is the slope $A$ of the affine
interpolant of the original heights $h_i$ on that
triangle.
These slopes depend continuously on $s$ down to
$s=0$.
Since there are finitely many triangles, there is
a constant $C$ such that $\|UA\|\leq C$ for every
triangle and all sufficiently small $s>0$. Returning to the original coordinates, all interior
vertices therefore lie within distance $Cs$ of $a$.
By convexity, the same holds for all internal edges. Choose $s$ sufficiently small that $Cs<\rho$.
Each unbounded ray then starts inside $D$ and crosses
$\partial D$ exactly once and transversely.
These crossings are distinct, giving $2g$ boundary
intersection points. To recover the cyclic order, mark one point in each
original open arc of $\partial D$.
At every mark the strict comparisons among the finitely
many candidates in~\eqref{eq:envelope} persist for
sufficiently small $s$.
Between consecutive marks the minimizing label must
change.
Since there are exactly $2g$ crossings, each interval
between consecutive marks contains exactly one.
Hence the original cyclic order is preserved. Finally, the dual graph of a triangulation of a convex
polygon is a tree.
The truncated rays attach one leaf per boundary side.
Thus both conditions of Definition~\ref{def:path}
hold, and the internal edges contract to $a$ at
rate $O(s)$.
\end{proof}

\begin{figure}[!ht]
\centering
\begin{tikzpicture}[
    font=\small,
    line cap=round,
    line join=round,
    every node/.style={inner sep=1.5pt},
    facetedge/.style={
        draw=ink,
        line width=.8pt
    },
    guide/.style={
        draw=ink!45,
        densely dotted,
        line width=.6pt
    },
    highlight/.style={
        draw=closing,
        line width=1.6pt
    },
    interface/.style={
        draw=ink,
        line width=.85pt
    },
    outerray/.style={
        draw=ink,
        line width=.75pt,
        -{Stealth[length=1.5mm]}
    },
    junction/.style={
        draw=ink,
        line width=.7pt
    }
]

% One colour for each triangle and its junction
\colorlet{triA}{cellC!70!opening!45}
\colorlet{triB}{cellB!85!orange!35}
\colorlet{triC}{cellA!70!blue!30}
\colorlet{triD}{cellD!70!violet!35}

%================================================
% (a) The lifted polygon above its shadow
%================================================

\begin{scope}[
    yshift=-1.75cm,
    x={(.95cm,0cm)},
    y={(-.28cm,.36cm)},
    z={(0cm,1cm)}
]

    % Coordinates: first axis across the crease [p_0,p_3],
    % second axis along it, third axis the height.

    % Shadow: the polygon at height zero
    \coordinate (g0) at (0,1.414,0);
    \coordinate (g1) at (-1.414,0,0);
    \coordinate (g2) at (-2.121,-2.121,0);
    \coordinate (g3) at (0,-1.414,0);
    \coordinate (g4) at (1.414,0,0);
    \coordinate (g5) at (2.121,2.121,0);

    % Lifted points; the whole surface is raised by 1.75
    \coordinate (v0) at (0,1.414,1.75);
    \coordinate (v1) at (-1.414,0,2.95);
    \coordinate (v2) at (-2.121,-2.121,2.95);
    \coordinate (v3) at (0,-1.414,1.75);
    \coordinate (v4) at (1.414,0,2.95);
    \coordinate (v5) at (2.121,2.121,2.95);

    % Triangulated shadow
    \fill[triC!55] (g0)--(g3)--(g5)--cycle;
    \fill[triD!55] (g3)--(g4)--(g5)--cycle;
    \fill[triA!55] (g0)--(g1)--(g2)--cycle;
    \fill[triB!55] (g0)--(g2)--(g3)--cycle;

    \draw[ink!60,line width=.6pt]
        (g0)--(g1)--(g2)--(g3)--(g4)--(g5)--cycle
        (g0)--(g2) (g3)--(g5);
    \draw[closing!70,line width=1.1pt] (g0)--(g3);

    % Vertical lifting directions
    \foreach \i in {0,...,5}{
        \draw[guide] (g\i)--(v\i);
    }

    % Folded surface through the lifted points
    \fill[triC] (v0)--(v3)--(v5)--cycle;
    \fill[triD] (v3)--(v4)--(v5)--cycle;
    \fill[triA] (v0)--(v1)--(v2)--cycle;
    \fill[triB] (v0)--(v2)--(v3)--cycle;

    \draw[facetedge]
        (v0)--(v1)--(v2)--(v3)--(v4)--(v5)--cycle;
    \draw[facetedge]
        (v0)--(v2) (v3)--(v5);
    \draw[highlight] (v0)--(v3);

    \foreach \i in {0,...,5}{
        \fill[ink] (v\i) circle (1.6pt);
        \fill[ink!55] (g\i) circle (1.1pt);
    }

    % Heights of the lifted points
    \node[font=\scriptsize,above=3pt]  at (v0) {$0$};
    \node[font=\scriptsize,above=2pt]       at (v1) {$1$};
    \node[font=\scriptsize,left=2pt]        at (v2) {$1$};
    \node[font=\scriptsize,below=3pt] at (v3) {$0$};
    \node[font=\scriptsize,right=3pt] at (v4) {$1$};
    \node[font=\scriptsize,above=2pt]       at (v5) {$1$};

    % Vertex indices on the shadow
    \node[font=\scriptsize,above right=1pt] at (g0) {$p_0$};
    \node[font=\scriptsize,left=2pt]        at (g1) {$p_1$};
    \node[font=\scriptsize,below left=1pt]  at (g2) {$p_2$};
    \node[font=\scriptsize,below=2pt] at (g3) {$p_3$};
    \node[font=\scriptsize,right=2pt]       at (g4) {$p_4$};
    \node[font=\scriptsize,right=2pt]       at (g5) {$p_5$};

\end{scope}

\node at (0,-3.35)
    {(a) Heights and shadow};

%================================================
% (b) The triangulation seen from above
%================================================

\begin{scope}[xshift=5.3cm]

    \coordinate (v0) at (-.70, .70);
    \coordinate (v1) at (-.70,-.70);
    \coordinate (v2) at (0,-2.10);
    \coordinate (v3) at (.70,-.70);
    \coordinate (v4) at (.70, .70);
    \coordinate (v5) at (0,2.10);

    \fill[triA] (v0)--(v1)--(v2)--cycle;
    \fill[triB] (v0)--(v2)--(v3)--cycle;
    \fill[triC] (v0)--(v3)--(v5)--cycle;
    \fill[triD] (v3)--(v4)--(v5)--cycle;

    \draw[facetedge]
        (v0)--(v1)--(v2)--(v3)--(v4)--(v5)--cycle;
    \draw[facetedge]
        (v0)--(v2) (v3)--(v5);
    \draw[highlight] (v0)--(v3);

    \foreach \i in {0,...,5}{
        \fill[ink] (v\i) circle (1.7pt);
    }

    \node[left=3pt]  at (v0) {$p_0$};
    \node[left=3pt]  at (v1) {$p_1$};
    \node[below=3pt] at (v2) {$p_2$};
    \node[right=3pt] at (v3) {$p_3$};
    \node[right=3pt] at (v4) {$p_4$};
    \node[above=3pt] at (v5) {$p_5$};

    \node at (0,-3.35)
        {(b) Triangulation};

\end{scope}

%================================================
% (c) The resolved junction in rescaled coordinates
%================================================

\begin{scope}[xshift=10.1cm]

    \coordinate (T012) at (-1,-.5);
    \coordinate (A) at ({-1/3},{-1/3});
    \coordinate (B) at ({1/3},{1/3});
    \coordinate (T345) at (1,.5);

    % Rays dual to the six sides of the polygon
    \draw[outerray] (T012)--(-2.4,-.5);
    \draw[outerray] (T012)--(-2.4,-1.2);
    \draw[outerray] (A)--(2.4,-1.7);
    \draw[outerray] (T345)--(2.4,.5);
    \draw[outerray] (T345)--(2.4,1.2);
    \draw[outerray] (B)--(-2.4,1.7);

    % Internal edges dual to the three diagonals
    \draw[interface]
        (T012)--(A)
        (B)--(T345);
    \draw[highlight]
        (A)--(B);

    % Junctions, coloured as their triangles
    \path[junction,fill=triA] (T012) circle (3pt);
    \path[junction,fill=triB] (A) circle (3pt);
    \path[junction,fill=triC] (B) circle (3pt);
    \path[junction,fill=triD] (T345) circle (3pt);

    \node[below=4pt] at (A) {$A$};
    \node[above=4pt] at (B) {$B$};

    % Cells, named by the vertices of the polygon
    \node at (-1.25, .33) {$b_0$};
    \node at (-2.02,-.78) {$b_1$};
    \node at (0,-1.52)    {$b_2$};
    \node at (1.25,-.33)  {$b_3$};
    \node at (2.02,.78)   {$b_4$};
    \node at (0,1.52)     {$b_5$};

    \node at (0,-3.35)
        {(c) Resolved junction};

\end{scope}

\end{tikzpicture}

\caption{From the heights to the resolved junction in genus three.
(a) Each vertex $p_i$ of $K_0$ is raised to its height $h_i$.
The surface stretched from below over the raised points, drawn above
the polygon for visibility, is flat on four pieces and folded along
three creases.
(b) The pieces project to the triangles of the induced regular
triangulation of $K_0$, and the creases to its diagonals.
(c) The section near the junction, in the rescaled coordinates
$\widetilde x=x/s$ as $s\to0^+$.
Each cell $b_i$ corresponds to the vertex $p_i$, each junction to the
triangle of the same color, each internal edge to a diagonal and each
outward ray to a side of the polygon.
The red edge $[A,B]$ between the cells $b_0$ and $b_3$ corresponds to
the red diagonal $[p_0,p_3]$.}
\label{fig:lifted-duality}

\end{figure}
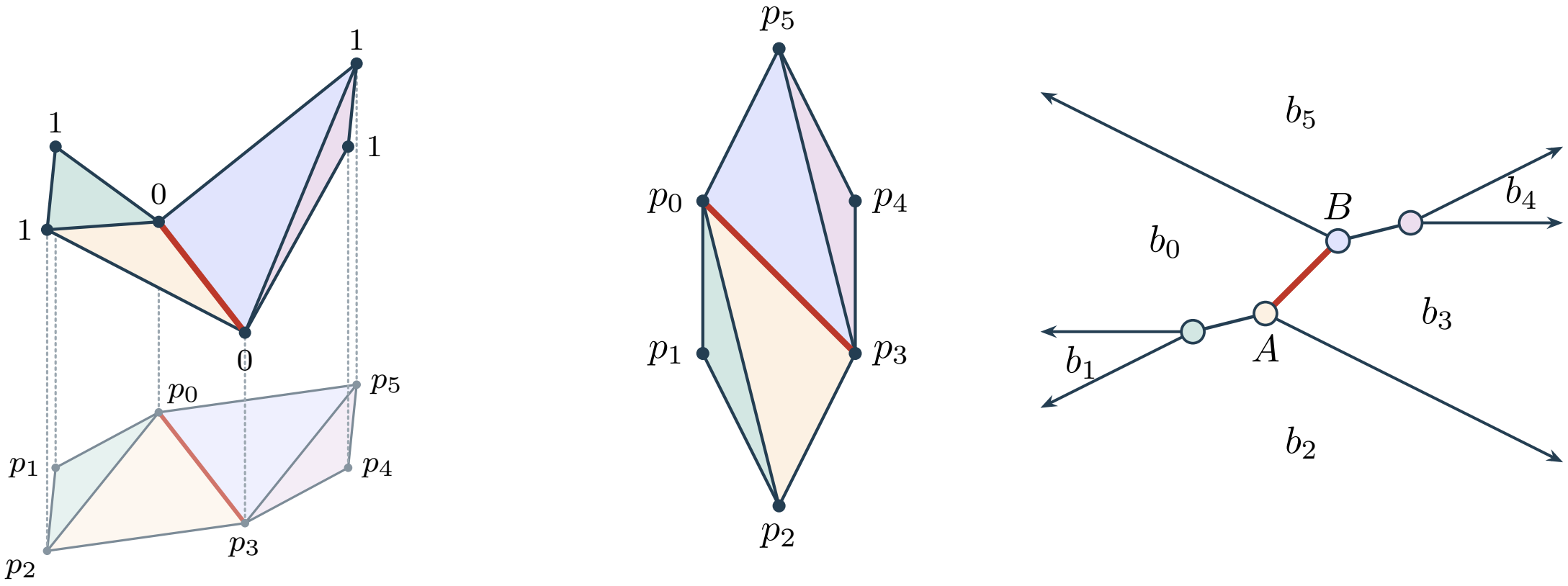

We illustrate Lemma~\ref{lem:dual} using the adapted
coordinates of Figure~\ref{fig:adapted-order} with
$w_1=w_2=1$.
By Corollary~\ref{cor:heights}, the heights are
$(h_0,\ldots,h_5)=(0,1,1,0,1,1)$. In Figure~\ref{fig:lifted-duality}, the two lower
facets above the triangles with indices $023$ and $035$
have slopes $A=(-1/3,-1/3)^{\mathsf T}$ and $B=(1/3,1/3)^{\mathsf T}$.
Their common diagonal $[p_0(0),p_3(0)]$ corresponds
to the segment $[A,B]$ separating the regions with
labels $b_0$ and $b_3$ in the limiting rescaled diagram.

In the original plane, the endpoints of the
corresponding internal edge have the form
$a+sUA_s$ and $a+sUB_s$, where $A_s\to A$ and
$B_s\to B$ as $s\to0^+$.
Thus the edge contracts to $a$, while in the
rescaled coordinates it converges to the
nondegenerate segment $[A,B]$.

\subsection{Path resolutions from opposite fans}
\label{sec:fans}

We now give a sufficient condition on the section
plane under which equal tree lengths induce a regular
triangulation consisting of two opposite fans.
The dual graph of this triangulation is a path.

We work in the ambient cycle space $\R^m$ and
consider a plane $P=a+U\R^2$ in adapted coordinates.
As before, the rows $u_1,\ldots,u_m$ of $U$, viewed
as vectors in $\R^2$, lie in strictly increasing
angular order in a common open half-plane. Put $S=\sum_{j=1}^m u_j$ and write $p_i=p_i(0)$.
By~\eqref{eq:polygon}, the first half of the boundary
of $K_0$ has vertices
\begin{equation}\label{eq:fanvertices}
 p_i=-S+2\sum_{j=1}^i u_j,\qquad 0\le i\le m,
\end{equation}
and $p_{m+i}=-p_i$.
In particular, $p_0=-S$ and $p_m=S$.
\begin{proposition}[Two opposite fans]
\label{prop:fans}
Suppose that all relative tree lengths are one and that
\begin{equation}\label{eq:fan-test}
 \det(u_j,S)>0,\qquad 1\le j<m.
\end{equation}
Then the heights in Corollary~\ref{cor:heights} induce
the regular triangulation of $K_0$ consisting of the
triangles $[p_0,p_i,p_{i+1}]$ with $1\le i<m$,
and their opposites.
The dual graph of this triangulation is a path.
\end{proposition}

\begin{proof}

By Corollary~\ref{cor:heights}, the heights are zero at
$p_0,p_m$ and one at all remaining vertices. For $1\le i\le m-2$, consider the affine function
$d_i(p)=\det(u_{i+1},p-p_i)$.
It vanishes on the side $[p_i,p_{i+1}]$ and is strictly
positive at every other vertex, since the polygon is
strictly convex and oriented counterclockwise.

The affine interpolant on $[p_0,p_i,p_{i+1}]$ is $1-{d_i(p)}/{d_i(p_0)}$.
It is strictly below one at every other height-one
vertex.
It is also strictly below zero at $p_m$, since $d_i(p_m)-d_i(p_0)
 =2\det(u_{i+1},S)>0$. For the last triangle put $f(p)=\det(p,S)$.
We have $f(p_0)=f(p_m)=0$, and~\eqref{eq:fan-test}
gives $0=f(p_0)<f(p_1)<\cdots<f(p_{m-1})$.
On the opposite chain the values are their negatives.
Thus $f(p)/f(p_{m-1})$ is the strict lower interpolant
on $[p_0,p_{m-1},p_m]$.

The opposite triangles follow by central symmetry.
These triangles fill the polygon and hence give the
claimed regular triangulation.
The argument also covers $m=2$, when there is one
triangle on each side of the diameter. Write $T_i=[p_0,p_i,p_{i+1}]$ and let $T_i'$
be its opposite triangle.
Within each fan, two triangles share a diagonal precisely
when their indices are consecutive.
The two fans share the diameter $[p_0,p_m]$.
Consequently, the complete dual path is  $T_1,\ldots,T_{m-1},
 T_{m-1}',\ldots,T_1'$.
\end{proof}

\subsection{Joining formation and resolution}
\label{sec:join}

We now construct two expansions of the same flower
whose induced triangulations consist of opposite fans
and have disjoint sets of diagonals.
By Lemma~\ref{lem:dual}, they give path resolutions
with disjoint sets of internal contacts.

\begin{proof}[Proof of Theorem~\ref{thm:main}]

Necessity follows from Corollary~\ref{cor:necessity}. For sufficiency, write $r=2m$ with $2\le m\le g$.
We first construct the exchange in genus $m$. Take the graph $G_m$ of Section~\ref{sec:family} with
all relative tree lengths equal to one.
By Corollary~\ref{cor:heights}, the heights of the
$2m$ sector labels satisfy
$h_0=h_m=0$ and $h_i=1$ for $i\ne0,m$. We choose a single plane for the two expansions.
Take $a=\frac12\one\in\R^m$ and $P=a+U\R^2$, with
rows given by
\begin{equation}\label{eq:explicit-plane}
 u_1=(1,0),\qquad
 u_j=\left(\frac1m,\frac{j-1}{2m^2}\right)
 \quad(2\le j<m),\qquad
 u_m=(0,1).
\end{equation}
For $m=2$ the middle list is empty.
These rows are nonzero and in strictly increasing
angular order in a common open half-plane.
By Proposition~\ref{prop:maximal}, the section at
the flower has a $2m$-cell junction at $a$. For the first marking, put $S=\sum_{j=1}^m u_j$.
The first coordinate of $S$ is $1+(m-2)/m<2$, and
its second coordinate is at least one.
All rows except the last have slope less than $1/2$,
whereas the slope of $S$ is greater than $1/2$.
Thus $\det(u_j,S)>0$ for $1\le j<m$. By Proposition~\ref{prop:fans}, the induced triangulation
consists of two opposite fans and its dual graph is a path. For the second marking, consider the signed permutation $R(z_1,\ldots,z_m)=(z_2,\ldots,z_m,-z_1)$. The rows of $RU$ are $u_2,\ldots,u_m,-u_1$.
They are again in increasing angular order in a common
open half-plane.
Their sum $S-2u_1$ has negative first coordinate and
positive second coordinate.
Each of $u_2,\ldots,u_m$ has nonnegative coordinates and
is nonzero. Consequently, $\det(u_j,S-2u_1)>0$ for $2\le j\le m$. The hypotheses of Proposition~\ref{prop:fans} hold for
this marking as well. By~\eqref{eq:marking}, this computation pulls back to
the same plane $P$.
The centered affine map is $\Phi_R(\nu)=(\nu_2,\ldots,\nu_m,1-\nu_1)$.

Using the labels in~\eqref{eq:words}, we obtain
$\Phi_R(b_{i+1})=b_i$, with indices read modulo $2m$.
Thus the second triangulation in the original labels is
obtained by increasing every index of the first by one:
the first consists of the fans based at $p_0$ and $p_m$, the
second of the fans based at $p_1$ and $p_{m+1}$. More explicitly, the two cycle basis matrices and the
common length matrix are $B_-=B_m$, $B_+=B_mR$, and $D_\sigma(s)=\diag(I_m,sI_{m-1})$.
The signed permutation $R$ is realized by changing the
identification of the surviving edges with the ordered,
oriented loops of the common flower, as in
Remark~\ref{rem:orientations}.
Explicitly, if $\gamma_1,\ldots,\gamma_m$ denote the columns of
$B_m$, then the columns of $B_+$ are
$-\gamma_m,\gamma_1,\ldots,\gamma_{m-1}$.
The graph, its spanning tree and its edge lengths are the same
on both sides.
It remains to show that the two triangulations have
disjoint sets of diagonals.
For every diagonal $[i,j]$ of a convex $2m$-gon, the
four distinct indices $i,i+1,j,j+1$ occur in this
cyclic order.
Hence the diagonal $[i,j]$ crosses its shift
$[i+1,j+1]$ in the interior of the polygon.
Since the diagonals of a triangulation are noncrossing,
none of the shifted diagonals belongs to the original
triangulation. Applying Lemma~\ref{lem:dual} on both sides in a common
disk gives the desired path exchange.
The two sets of internal contacts are disjoint.
By Proposition~\ref{prop:resolution}, there are $2m-2$
trivalent interior vertices and $2m-3$ internal edges
on each side. Finally, suppose $g>m$.
Attach $g-m$ unit loops at $v_0$ on both sides.
No vertex is added, so the same tree with $m-1$ edges
still spans the graph.
Contracting it gives $\flower_g$. After a suitable ordering of the additional loops, the
extended cycle and length matrices are $\widehat B_\sigma=B_\sigma\oplus I_{g-m}$ and $\widehat D_\sigma(s)=D_\sigma(s)\oplus I_{g-m}$.
Consequently, the extended form is
$\widehat Q(t)=Q_m(t)\oplus I_{g-m}$, where $Q_m(t)$
denotes the genus-$m$ family constructed above. On the fixed plane $P\times\{0\}\subset\R^g$, we have $\|(y,0)-(\nu,\eta)\|_{\widehat Q(t)}^2
 =\|y-\nu\|_{Q_m(t)}^2+\|\eta\|^2$. Every nearest label therefore has $\eta=0$.
This holds at every point of the plane, including ties.
The entire planar section is preserved under the
inclusion $y\mapsto(y,0)$. This proves the assertion in every genus $g\ge m$.
\end{proof}

\begin{remark}[An alternative realization in higher genus]
The realization in higher genus is not unique. In the proof above,
we add $g-m$ unit loops and keep the corresponding cycle coordinates
constant on the plane. To illustrate the nonuniqueness of the realization,
we briefly indicate an alternative construction. The same $2m$-cell path exchange
can be realized on $G_g$ itself, with all $g-1$ tree edges of length
$|t|$ and no cycle coordinate constant on the plane. To this end,
one replaces the first row of~\eqref{eq:explicit-plane} by $g-m+1$ equal copies whose
sum is the original row, shifting and negating the entire block
for the second marking. The sign-change argument of Lemma~\ref{lem:cube} still applies, and the additional candidate labels project to
the interiors of sides of the limiting polygon, with heights
strictly above the linear interpolation of the endpoint heights.
They can therefore be excluded in a sufficiently small neighborhood
of the junction.
\end{remark}

\begin{remark}[Other tree lengths]
\label{ex:branching}

The path resolutions in the proof of Theorem~\ref{thm:main} use
equal tree lengths.
For other relative tree lengths, the same graph, marking and plane
can give a resolution whose interior tree branches, as in
Figure~\ref{fig:resolution-types}(b).
This happens, for instance, for $m=4$ and $(w_1,w_2,w_3)=(1,1/2,1)$, where the induced triangulation of the
octagon $K_0$ has the triangles with vertex indices
$012$, $024$, $046$, $067$, $234$ and $456$.
\end{remark}

\section{Examples in low genus}
\label{sec:examples}

We compute the two rearrangements motivating this work: a T1
transition in genus two and the formation and resolution of a
six-cell rosette in genus three.
We then vary the plane in the second example, and give a
deformation in genus four in which both rearrangements occur
together. In all examples every edge outside the spanning tree
has length one and every tree edge has length $s=|t|$.
We use the common cycle coordinates of
Section~\ref{sec:contract} and determine the internal
contacts in a fixed Euclidean disk.

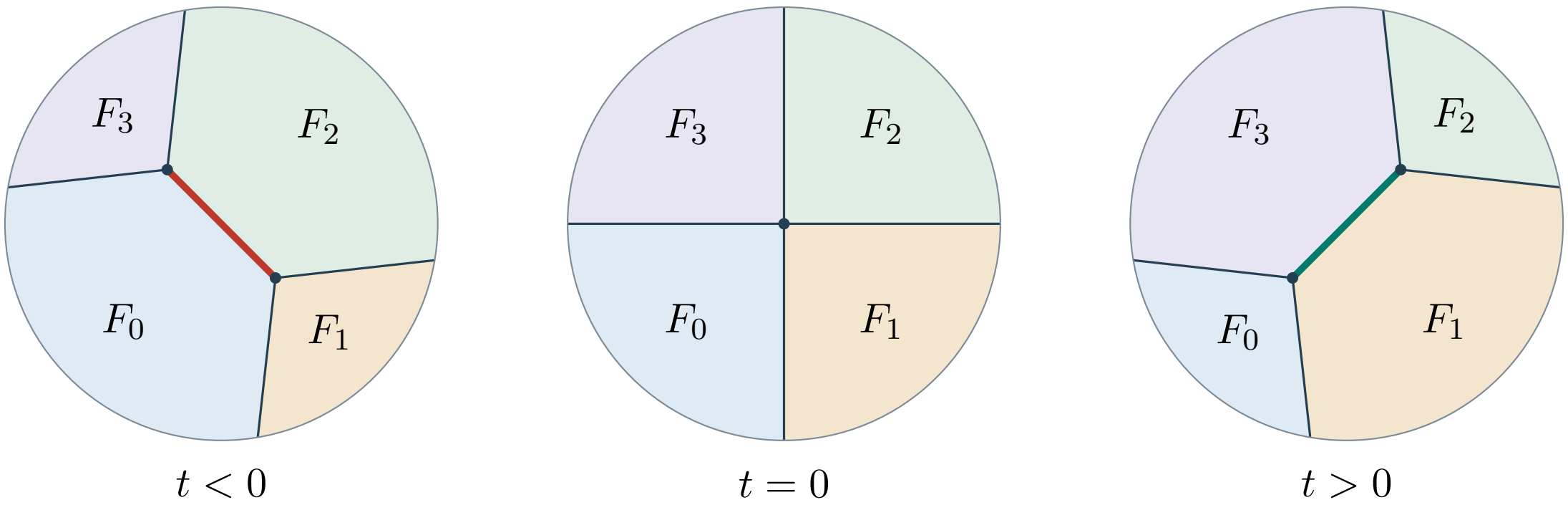
\begin{figure}[!ht]
\centering
\begin{tikzpicture}[line cap=round,line join=round]

\begin{scope}
\begin{scope}
\clip (0,0) circle (2);

\fill[cellA] (-2.5,-2.5)--(.27778,-2.5)
 --(.5,-.5)--(-.5,.5)--(-2.5,.27778)--cycle;
\fill[cellB] (.27778,-2.5)--(2.5,-2.5)
 --(2.5,-.27778)--(.5,-.5)--cycle;
\fill[cellC] (2.5,-.27778)--(2.5,2.5)
 --(-.27778,2.5)--(-.5,.5)--(.5,-.5)--cycle;
\fill[cellD] (-2.5,.27778)--(-.5,.5)
 --(-.27778,2.5)--(-2.5,2.5)--cycle;

\draw[ink,semithick]
 (-2.5,.27778)--(-.5,.5)--(-.27778,2.5);
\draw[ink,semithick]
 (.27778,-2.5)--(.5,-.5)--(2.5,-.27778);

\draw[closing,line width=1.8pt] (-.5,.5)--(.5,-.5);
\end{scope}

\fill[ink] (-.5,.5) circle (1.5pt);
\fill[ink] (.5,-.5) circle (1.5pt);
\draw[ink!60] (0,0) circle (2);

\node at (-.9,-.9) {$F_0$};
\node at (1,-1) {$F_1$};
\node at (.9,.9) {$F_2$};
\node at (-1,1) {$F_3$};
\node at (0,-2.4) {$t<0$};
\end{scope}

\begin{scope}[xshift=5.2cm]
\begin{scope}
\clip (0,0) circle (2);

\fill[cellA] (-2.1,-2.1) rectangle (0,0);
\fill[cellB] (0,-2.1) rectangle (2.1,0);
\fill[cellC] (0,0) rectangle (2.1,2.1);
\fill[cellD] (-2.1,0) rectangle (0,2.1);

\draw[ink,semithick] (-2.1,0)--(2.1,0);
\draw[ink,semithick] (0,-2.1)--(0,2.1);
\end{scope}

\fill[ink] (0,0) circle (1.5pt);
\draw[ink!60] (0,0) circle (2);

\node at (-.9,-.9) {$F_0$};
\node at (.9,-.9) {$F_1$};
\node at (.9,.9) {$F_2$};
\node at (-.9,.9) {$F_3$};
\node at (0,-2.4) {$t=0$};
\end{scope}

\begin{scope}[xshift=10.4cm]
\begin{scope}
\clip (0,0) circle (2);

\fill[cellA] (-2.5,-2.5)--(-.27778,-2.5)
 --(-.5,-.5)--(-2.5,-.27778)--cycle;
\fill[cellB] (-.27778,-2.5)--(2.5,-2.5)
 --(2.5,.27778)--(.5,.5)--(-.5,-.5)--cycle;
\fill[cellC] (.5,.5)--(2.5,.27778)
 --(2.5,2.5)--(.27778,2.5)--cycle;
\fill[cellD] (-2.5,-.27778)--(-.5,-.5)
 --(.5,.5)--(.27778,2.5)--(-2.5,2.5)--cycle;

\draw[ink,semithick]
 (-2.5,-.27778)--(-.5,-.5)--(-.27778,-2.5);
\draw[ink,semithick]
 (.27778,2.5)--(.5,.5)--(2.5,.27778);

\draw[opening,line width=1.8pt] (-.5,-.5)--(.5,.5);
\end{scope}

\fill[ink] (-.5,-.5) circle (1.5pt);
\fill[ink] (.5,.5) circle (1.5pt);
\draw[ink!60] (0,0) circle (2);

\node at (-1,-1) {$F_0$};
\node at (.9,-.9) {$F_1$};
\node at (1,1) {$F_2$};
\node at (-.9,.9) {$F_3$};
\node at (0,-2.4) {$t>0$};
\end{scope}

\end{tikzpicture}
\caption{A T1 transition in a fixed disk of radius $1/5$.
For $t=-1/8$ the red edge separates $F_0$ and $F_2$.
At $t=0$ all four cells meet.
For $t=1/8$ the green edge separates $F_1$ and $F_3$.}
\label{fig:two}
\end{figure}

\begin{example}[A T1 transition in genus two]
\label{ex:two}

Consider the graph of Example~\ref{ex:banana} with the
reference orientations of Figure~\ref{fig:banana}.
The spanning tree consists of $e_3$ alone.
Contracting it turns $e_1,e_2$ into the two loops of
$\flower_2$. After contraction we expand the same underlying graph,
identifying the second surviving edge with the oppositely
oriented second loop.
The reference orientations of the graph edges remain
fixed. In genus two the plane $P$ is all of $\R^2$, so the section is the
Voronoi tessellation of a planar lattice.
The exchange below is therefore the classical one: the hexagonal
cells become rectangles at the flower, and the Delaunay
triangulation of the lattice changes by a flip. Before contraction the fundamental cycles are
$\gamma_1^-=e_1-e_3$ and $\gamma_2^-=e_2+e_3$.
After expansion the chosen identification gives
$\gamma_1^+=e_1-e_3$ and $\gamma_2^+=-e_2-e_3$. Thus $B_-$ is the matrix in~\eqref{eq:bananaB}, and $B_+$ is
obtained from it by changing the sign of the second column.
With the common length matrix $D_\sigma(s)=\diag(1,1,s)$, we obtain
from~\eqref{eq:branch-matrices}
\begin{equation}\label{eq:twoforms}
 Q_-(s)=
 \begin{pmatrix}
 1+s&-s\\
 -s&1+s
 \end{pmatrix},
 \qquad
 Q_+(s)=
 \begin{pmatrix}
 1+s&s\\
 s&1+s
 \end{pmatrix}.
\end{equation}
The corresponding squared norms are
$z_1^2+z_2^2+s(z_2-z_1)^2$ and $z_1^2+z_2^2+s(z_2+z_1)^2$.
In terms of signed time, the off-diagonal entries of $Q(t)$ equal
$t$ and its diagonal entries equal $1+|t|$. Here $P=\R^2$.
At $t=0$ the Voronoi tessellation is the square tiling.
The four sites nearest to $a=(1/2,1/2)^{\mathsf T}$
are $(0,0),(1,0),(1,1),(0,1)$, in cyclic order.
Denote the corresponding cells by $F_0,F_1,F_2,F_3$. The squared distances from $a$ are
\[
\begin{array}{c|cccc}
 &F_0&F_1&F_2&F_3\\ \hline
 t<0&1/2&1/2+s&1/2&1/2+s\\
 t>0&1/2+s&1/2&1/2+s&1/2
\end{array}
\]
for $s>0$.
The two minima suggest a contact between $F_0,F_2$
before contraction and between $F_1,F_3$ after expansion. To determine the entire interface, fix the disk of radius
$1/5$ about $a$ and take $0<s\le1/8$.
Here $U=I_2$, so we write
$y=a+x$, with $x=(x_1,x_2)^{\mathsf T}$. Before contraction, equality of the distances to the
sites of $F_0$ and $F_2$ gives $x_1+x_2=0$.
Along this line, the squared distances to the sites of
$F_1$ and $F_3$, minus the squared distance to the site
of $F_0$, are respectively
\[
 s-(2+4s)x_1,\qquad s+(2+4s)x_1.
\]
Thus $F_0$ and $F_2$ share the segment determined by
$|x_1|\le c_s$, where $c_s=s/(2+4s)$. At its endpoints a third cell joins them.
No additional lattice sites intervene in the disk by
the first part of the proof of Lemma~\ref{lem:cube}. Reflection $y_2\mapsto1-y_2$ exchanges the two distance
comparisons in~\eqref{eq:twoforms}.
It sends the pair $F_0,F_2$ to the pair $F_1,F_3$.
The internal contacts and their endpoints are therefore
\[
\begin{array}{c|c|c}
 &\text{Internal contact}&\text{Endpoints}\\ \hline
 t<0&\{0,2\}&a\pm c_s(1,-1)^{\mathsf T}\\
 t>0&\{1,3\}&a\pm c_s(1,1)^{\mathsf T}
\end{array}
\]
and in either case the length of the internal edge is
$\sqrt2\,s/(1+2s)$.
This length tends to zero with $s$. The endpoints have distance
$\sqrt2\,c_s\le\sqrt2/20<1/5$ from $a$.
The four gradients of the affine scores are a nonsingular
linear image of the vertices of a square.
The two endpoint triples give the two strict lower
triangles. The segment and ray argument of Lemma~\ref{lem:dual}
therefore gives four outer rays, each meeting the circle
once and transversely.
The four boundary directions $(\pm1,\pm1)$ keep their
respective unique labels, since $1/(5\sqrt2)>c_s$.
This verifies the cyclic order for the entire stated
interval. We obtain the path exchange of Theorem~\ref{thm:main}
for $(g,r)=(2,4)$, illustrated in Figure~\ref{fig:two}.
\end{example}

We determine the internal contacts associated with the
two expansions in Figure~\ref{fig:graphs}.
We also verify that the parameter values used in
Figure~\ref{fig:six} give the predicted rearrangement.

\begin{example}[A six-cell rosette in genus three]
\label{ex:three}

Consider the two genus-three graphs of
Example~\ref{ex:twoexpansions}. Their orientations and edge lengths are shown in
Figure~\ref{fig:graphs}. The cycle basis matrices are given in~\eqref{eq:threeB} and the
squared norms in~\eqref{eq:threenorm}.
The two forms $Q_-(s)$ and $Q_+(s)$ are interchanged by the
permutation of the first and third coordinates. For comparison with the general expansion
in Proposition~\ref{prop:expansion}, the ordered signed coordinates
$(-z_2,z_1,-z_3)$ give the two successive squared
differences in the first expression of~\eqref{eq:threenorm}.
On the expanding side we use $(-z_2,z_3,-z_1)$.
Both relative tree lengths are one. We take the plane $P$ of Example~\ref{ex:running}, which
is preserved by the interchange of the first and third
coordinates.
This choice allows us to obtain both sides of the
deformation from one calculation. For $y=a+Ux\in P$, write $z=y-a=Ux$.
By Example~\ref{ex:plane}, the eight sites nearest to $a$ at the
flower are the vertices of $[0,1]^3$, and the Voronoi cubes of
$000$ and $111$ meet $P$ only at $a$. The three distinct lines $z_i=0$ through $a$ in
$P$ divide the disk into six sectors.
By Proposition~\ref{prop:maximal}, their labels are
determined by the signs of the displacement coordinates.
In the cyclic order of Figure~\ref{fig:six}, we obtain
\[
\begin{array}{c|cccccc}
 \text{Cell}&F_0&F_1&F_2&F_3&F_4&F_5\\ \hline
 \text{Site}&100&110&010&011&001&101\\
 \text{Signs of }z
 &+{-}{-}&+{+}{-}&-{+}{-}&-{+}{+}&-{-}{+}&+{-}{+}
\end{array}
\] By the parametrization~\eqref{eq:sixcoords} of
Example~\ref{ex:plane}, $z_1=x_1/2-x_2$, $z_2=x_2$, $
 z_3=-x_1/2-x_2$. In particular, $x_1=z_1-z_3$ and $x_2=z_2$. For every vertex $\nu$ of the unit cube, put
$p_\nu=2U^{\mathsf T}(\nu-a)$ as in
Proposition~\ref{prop:polygon}.
Define the heights $h_\sigma(\nu)$ by
$\|a-\nu\|_{Q_\sigma(s)}^2=3/4+sh_\sigma(\nu)$. It follows from~\eqref{eq:threenorm} that
\[
 \begin{aligned}
 h_-(\nu)=(1-\nu_1-\nu_3)^2+(1-\nu_1-\nu_2)^2,\quad
 h_+(\nu)=(1-\nu_1-\nu_3)^2+(1-\nu_2-\nu_3)^2.
 \end{aligned}
\]
For example, at the site $100$ of $F_0$ both squares
vanish on the contracting side.
At the site $110$ of $F_1$ the second square is one. The complete computation gives
\begin{equation}\label{eq:hextable}
\begin{array}{c|rrrrrr|rr}
 \nu&100&110&010&011&001&101&000&111\\ \hline
 \text{Cell}&F_0&F_1&F_2&F_3&F_4&F_5&-&-\\
 (p_\nu)_1&1&1&0&-1&-1&0&0&0\\
 (p_\nu)_2&-1&1&3&1&-1&-3&1&-1\\
 h_-&0&1&1&0&1&1&2&2\\
 h_+&1&0&1&1&0&1&2&2
\end{array}
\end{equation}
The first six site columns give a convex hexagon.
The last two points are strictly inside it.
The heights describe the first change in squared distance
as the tree grows. Write $p_i=p_{\nu^{(i)}}$, where $\nu^{(i)}$ is the
label of $F_i$; since $F_i$ carries the label $b_{i+3}$, these indices
differ by three from those of Figure~\ref{fig:lifted-duality}. On the contracting side only $p_0,p_3$ have height zero.
The horizontal supporting plane therefore selects
the diameter $[p_0,p_3]$. To choose between the two diagonals of the quadrilateral
with vertices $p_0,p_1,p_2,p_3$, interpolate the heights
at $p_0,p_2,p_3$.
In dual coordinates $(\xi,\eta)$, the interpolating
function is $f(\xi,\eta)=\frac{\xi+\eta}{3}$. It vanishes at $p_0,p_3$, equals one at $p_2$ and has
value $2/3<1$ at $p_1$.
It is also strictly below the prescribed heights at
$p_4$ and $p_5$.
Hence $[p_0,p_2]$ is the diagonal of the lower subdivision
in this half of the hexagon.
The opposite diagonal is $[p_3,p_5]$. Interchanging the first and third coordinates acts on
the cell indices by the permutation $(0\ 4)(1\ 3)$,
fixing $2$ and $5$.
This gives the second triangulation without moving the
plane or changing the lattice labels in the comparison. On the contracting side, the signed coordinates
$(-z_2,z_1,-z_3)$ give the rows
$(0,-1)$,$(1/2,-1)$, $(1/2,1)$, in increasing angular order
in a common open half-plane.
On the expanding side, we use the signed coordinates
$(-z_2,z_3,-z_1)$ together with the reflected parameters
$x_1'=-x_1$ and $x_2'=x_2$.
In these parameters we obtain the same ordered rows as
on the contracting side.
Thus the hypotheses of Lemma~\ref{lem:cube} hold on
both sides.
Hence only the six sector labels can be nearest in the
disk of radius $1/5$ for $s>0$. By Lemma~\ref{lem:dual}, each triangle corresponds
to a trivalent vertex and each diagonal to an internal
contact for sufficiently small $s>0$.
Writing $ijk$ for a trivalent vertex incident to
$F_i,F_j,F_k$, we obtain the following two paths.
\[
\begin{array}{c|c|c}
 &\text{Successive vertices}&\text{Internal contacts}\\ \hline
 t<0&
 012,\ 023,\ 035,\ 345&
 \{0,2\},\ \{0,3\},\ \{3,5\}\\
 t>0&
 234,\ 124,\ 145,\ 015&
 \{2,4\},\ \{1,4\},\ \{1,5\}
\end{array}
\]
These are precisely the disjoint sets of contacts
in Example~\ref{ex:sixcontacts}.
The four interior vertices on each side approach $a$,
and the six boundary arcs retain their cyclic order.
This proves the exchange for $(g,r)=(3,6)$. The permutation used here gives a different second
triangulation from the one-step cyclic shift in
Section~\ref{sec:join}.
Both choices give disjoint sets of internal contacts. We conclude the example by checking the parameter values used in
Figure~\ref{fig:six}.
Lemma~\ref{lem:dual} applies for sufficiently small $s$, whereas the
displayed panels use $s=1/10$ and $s=1/20$.
We show that the two paths above describe the section in the disk
of radius $1/5$ for all $0<s\le1/10$. In the coordinates of~\eqref{eq:sixcoords}, subtract
each squared distance on the contracting side from the
common term $\|z\|_{Q_-(s)}^2+3/4$.
The largest resulting value gives the nearest site.
By~\eqref{eq:plane-score}, these affine functions are
\begin{equation}\label{eq:sixscores}
\begin{array}{c|cc}
 &\text{First cell}&\text{Opposite cell}\\ \hline
 F_0,F_3&x_1-x_2&-x_1+x_2\\
 F_1,F_4&(1+s)x_1+x_2-s&-(1+s)x_1-x_2-s\\
 F_2,F_5&(3+4s)x_2-s&-(3+4s)x_2-s
\end{array}
\end{equation}
For the vertex $023$, equality of the three corresponding
scores gives $x_1=x_2$ and $(3+4s)x_2=s$.
For the vertex $012$, the two equations are
$sx_1+2x_2=s$ and $x_1-(4+4s)x_2=-s$.
Putting $d_s=2+4s+4s^2$, we obtain
\begin{equation}\label{eq:sixvertices}
 (x_1,x_2)_{023}=\frac{s}{3+4s}(1,1),
 \qquad
 (x_1,x_2)_{012}=\frac{s}{d_s}(2+4s,1+s).
\end{equation}
At $023$ the tied scores are zero.
The score of $F_1$ is $-s(1+3s)/(3+4s)$ and those of
$F_4,F_5$ are strictly negative.
At $012$ the tied scores are positive and those of the
opposite three labels are negative.
These statements hold for every $s>0$. For $0<s\le1/10$, equation~\eqref{eq:sixvertices} and $d_s\ge2$
give $0<x_1\le3/25$ and $0<x_2\le11/200$ at both points, so that
$x_1^2/2+3x_2^2<1/25$.
By Example~\ref{ex:planemetric}, both points lie inside the disk of
radius $1/5$.
The plots in Figure~\ref{fig:six} use the orthonormal
coordinates $(x_1/\sqrt2,\sqrt3\,x_2)$. The six linear parts in~\eqref{eq:sixscores} have
coefficient vectors $(1,-1),(1+s,1),(0,3+4s)$ and
their negatives. For $0\leq s\leq 1/10$ these vectors are in strictly convex
cyclic order. The two strict lower triangles just checked, together with their
opposites under the symmetry $x\mapsto-x$ of~\eqref{eq:sixscores},
fill this hexagon. Thus the segment and ray argument of
Lemma~\ref{lem:dual} applies. For the boundary order, normalize the directions
$(3,-1),(3,1),(0,1)$ and their negatives to the ellipse
$x_1^2/2+3x_2^2=1/25$.
Substitution into~\eqref{eq:sixscores} gives the unique
maximizers $F_0,\ldots,F_5$ in this order, both at
$s=0$ and at $s=1/10$.
Since the scores are affine in $s$, the same holds for all
$0\le s\le1/10$.
The six ray crossings therefore give exactly the required
boundary arcs. Interchanging $y_1,y_3$ sends $x_1$ to $-x_1$ and
preserves $x_2$, giving the panels of
Figure~\ref{fig:six} with $t>0$.
\end{example}

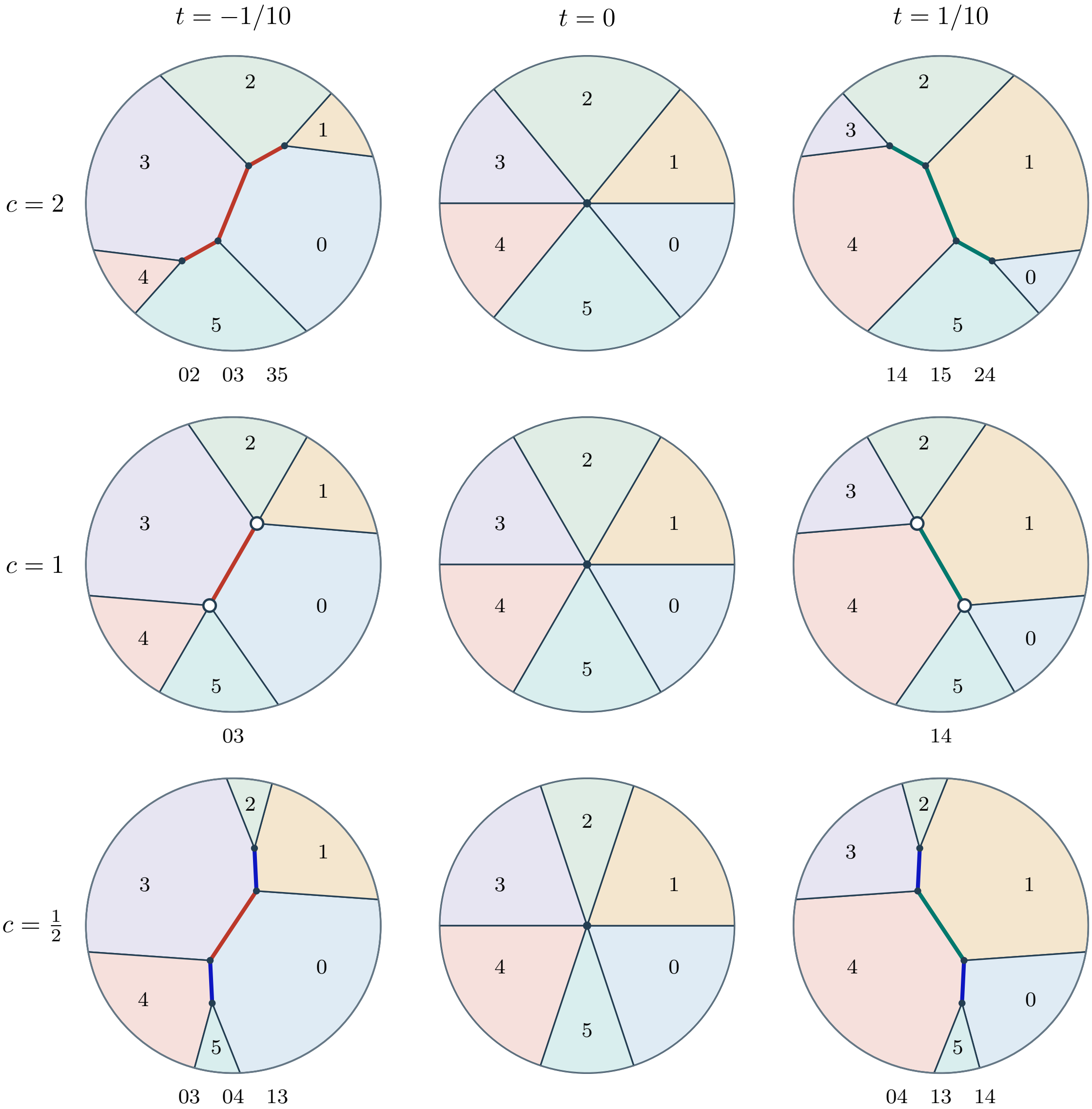
\begin{figure}[!ht]
\centering
\begin{tikzpicture}[
    font=\scriptsize,
    line cap=round,
    line join=round,
    every node/.style={inner sep=1pt},
    tile/.style={
        draw=ink,
        fill=#1,
        line width=.6pt
    },
    contact/.style={
        line width=1.55pt
    }
]

%------------------------------------------------
% Column headings
%------------------------------------------------

\node[font=\small] at (0,2.52) {$t=-1/10$};
\node[font=\small] at (4.8,2.52) {$t=0$};
\node[font=\small] at (9.6,2.52) {$t=1/10$};

%------------------------------------------------
% Row data
%
% case 0: c=2
% case 1: c=1
% case 2: c=1/2
%
% wall: angle of the coordinate wall at t=0
% angA,angB,angC: boundary crossing angles
% px,py: endpoint of the central contact
% qx,qy: remaining trivalent vertex
%
% All coordinates use the Euclidean metric on P_c.
%------------------------------------------------

\foreach
\caseid/\coef/\wallangle/\angA/\angB/\angC/
\px/\py/\qx/\qy in {
0/2/50.76848/18.47245/48.30779/119.78755/
.20797/.50943/.69551/.78084,
1/1/60/12.18002/60/107.81998/
.32141/.55670/.32141/.55670,
2/{\tfrac{1}{2}}/71.56505/10.25399/74.74488/92.63784/
.31427/.47140/.28666/1.05111
}{

\begin{scope}[yshift={-4.9*\caseid cm}]

    \node[anchor=east,font=\small]
        at (-2.25,0) {$c=\coef$};

    \pgfmathsetmacro{\lowangle}{\angC-180}
    \pgfmathsetmacro{\otherwall}{180-\wallangle}

    %============================================
    % Middle panel: unit flower
    %============================================

    \begin{scope}[xshift=4.8cm]

        \foreach \turn/\ia/\ib/\ic in {0/0/1/2,180/3/4/5}{

            \begin{scope}[rotate=\turn]

                \path[tile=face\ia]
                    (0,0)--(-\wallangle:2)
                    arc (-\wallangle:0:2)
                    --cycle;

                \path[tile=face\ib]
                    (0,0)--(0:2)
                    arc (0:\wallangle:2)
                    --cycle;

                \path[tile=face\ic]
                    (0,0)--(\wallangle:2)
                    arc (\wallangle:\otherwall:2)
                    --cycle;

                \node at (1.18,-.56) {$\ia$};
                \node at (1.18,.56)  {$\ib$};
                \node at (0,1.42)    {$\ic$};

            \end{scope}
        }

        \draw[ink!70] (0,0) circle (2);
        \fill[ink] (0,0) circle (1.6pt);

    \end{scope}

    %============================================
    % Outer panels
    %============================================

    \foreach \shiftX/\flip/\edgecolour in {0/1/closing,9.6/-1/opening}{

    \begin{scope}[
        xshift=\shiftX cm,
        xscale=\flip
    ]

        \foreach \turn/\base in {0/0,180/3}{

        \begin{scope}[rotate=\turn]

            % Cell indices after reflection
            \pgfmathtruncatemacro{\ia}{
                mod(2-2*\flip+\base,6)
            }
            \pgfmathtruncatemacro{\ib}{
                mod(2-\flip+\base,6)
            }
            \pgfmathtruncatemacro{\ic}{
                2+\base
            }

            \coordinate (P) at (\px,\py);
            \coordinate (Q) at (\qx,\qy);
            \coordinate (M) at (-\px,-\py);
            \coordinate (N) at (-\qx,-\qy);

            \ifnum\caseid=2\relax

                %--------------------------------
                % c=1/2
                %--------------------------------

                \path[tile=face\ia]
                    (\lowangle:2)
                    arc (\lowangle:\angA:2)
                    --(P)--(M)--(N)--cycle;

                \path[tile=face\ib]
                    (\angA:2)
                    arc (\angA:\angB:2)
                    --(Q)--(P)--cycle;

                \path[tile=face\ic]
                    (\angB:2)
                    arc (\angB:\angC:2)
                    --(Q)--cycle;

            \else

                %--------------------------------
                % c=2 and c=1
                %--------------------------------

                \path[tile=face\ia]
                    (\lowangle:2)
                    arc (\lowangle:\angA:2)
                    --(Q)--(P)--(M)--cycle;

                \path[tile=face\ib]
                    (\angA:2)
                    arc (\angA:\angB:2)
                    --(Q)--cycle;

                \path[tile=face\ic]
                    (\angB:2)
                    arc (\angB:\angC:2)
                    --(P)--(Q)--cycle;

            \fi

            % Cell indices
            \node at (1.20,-.56) {$\ia$};
            \node at (1.22,1.00) {$\ib$};
            \node at (.23,1.65)  {$\ic$};

        \end{scope}
        }

        %----------------------------------------
        % Internal contacts
        %----------------------------------------

        \draw[\edgecolour,contact]
            (-\px,-\py)--(\px,\py);

        \ifnum\caseid=0\relax

            % All three contacts change
            \draw[\edgecolour,contact]
                (\px,\py)--(\qx,\qy)
                (-\px,-\py)--(-\qx,-\qy);

        \fi

        \ifnum\caseid=2\relax

            % Two contacts return
            \draw[blue!65!ink,contact]
                (\px,\py)--(\qx,\qy)
                (-\px,-\py)--(-\qx,-\qy);

        \fi

        %----------------------------------------
        % Interior junctions
        %----------------------------------------

        \foreach \signvalue in {-1,1}{

            \ifnum\caseid=1\relax

                % Four-valent junctions
                \draw[ink,fill=white,line width=.9pt]
                    ({\signvalue*\px},
                     {\signvalue*\py})
                    circle (2.4pt);

            \else

                % Trivalent junctions
                \fill[ink]
                    ({\signvalue*\px},
                     {\signvalue*\py})
                    circle (1.35pt);

                \fill[ink]
                    ({\signvalue*\qx},
                     {\signvalue*\qy})
                    circle (1.35pt);

            \fi

        }

        \draw[ink!70,line width=.65pt]
            (0,0) circle (2);

    \end{scope}
    }

    %============================================
    % Lists of internal contacts
    %============================================

    \ifnum\caseid=0\relax

        \node at (0,-2.32)
            {$02\quad03\quad35$};

        \node at (9.6,-2.32)
            {$14\quad15\quad24$};

    \fi

    \ifnum\caseid=1\relax

        \node at (0,-2.32) {$03$};
        \node at (9.6,-2.32) {$14$};

    \fi

    \ifnum\caseid=2\relax

        \node at (0,-2.32)
            {$03\quad04\quad13$};

        \node at (9.6,-2.32)
            {$04\quad13\quad14$};

    \fi

\end{scope}}

\end{tikzpicture}

\caption{The same graph deformation seen in three of the section
planes $P_c$ of Remark~\ref{rem:ratio}, each in a disk of radius $1/5$.
The index $i$ denotes the cell $F_i$, and $ij$ the internal contact
between $F_i$ and $F_j$.
Red contacts disappear, green contacts are new, and blue contacts
return.
Open circles mark four-valent junctions.}
\label{fig:plane-family}

\end{figure}

\begin{remark}[The choice of plane]
\label{rem:ratio}

The same graph deformation gives different rearrangements in different planes.
For the graphs, tree lengths and markings of
Example~\ref{ex:three}, consider the planes
\[
 P_c=\{y\in\R^3:y_1+cy_2+y_3=1+c/2\},
 \qquad c>0.
\]
The plane in Example~\ref{ex:running} is $P_2$.
Every $P_c$ contains $a$ and gives a six-cell junction at the
flower, with the same cyclic order of labels.
With $x_1=z_1-z_3$ and $x_2=z_2$, we have
$z_1=(x_1-cx_2)/2$ and $z_3=(-x_1-cx_2)/2$.
The adapted rows are $(0,-1)$, $(1/2,-c/2)$ and $(1/2,c/2)$, so
Lemma~\ref{lem:cube} applies on both sides as in
Example~\ref{ex:three}. The scores in~\eqref{eq:sixscores} of $F_0,F_1,F_2$ on the
contracting side become
\[
 x_1-x_2,\qquad
 (1+s)x_1+\bigl(1+(2-c)s\bigr)x_2-s,\qquad
 (1+c+2cs)x_2-s.
\]
The scores of the opposite cells have the linear parts negated and
the same constant terms.
The scores of $F_0,F_2,F_3$ vanish at $x_1=x_2=s/(1+c+2cs)$, where
those of $F_4,F_5$ are negative and the score of $F_1$ is ${s(1-c)(1+3s)}/(1+c+2cs)$. Thus, for sufficiently small $s>0$, the three cells $F_0,F_2,F_3$
meet at this point if $c>1$, the four cells $F_0,F_1,F_2,F_3$ meet
there if $c=1$, and the point lies in the interior of $F_1$ if
$c<1$. Figure~\ref{fig:plane-family} compares $c=2$, $c=1$ and $c=1/2$.
For $c=2$, all three internal contacts are replaced, as in
Example~\ref{ex:three}.
For $c=1$, both junctions are four-valent on each side, which lies outside Definition~\ref{def:path}, and the only internal contact $\{0,3\}$ is replaced by $\{1,4\}$.
For $c=1/2$, the limiting dual polygon has vertices
$(1,-1)$, $(1,1)$, $(0,3/2)$ and their negatives, with heights
$0,1,1,0,1,1$, and the triangles with indices $013$ and $123$ and
their opposites form the regular triangulation.
By Lemma~\ref{lem:dual} and the interchange of the first and third
coordinates, $\mathcal C_-=\{\{0,3\},\{0,4\},\{1,3\}\}$, $\mathcal C_+=\{\{0,4\},\{1,3\},\{1,4\}\}$.
Thus two internal contacts disappear at the flower and reappear
after the expansion.
\end{remark}

\begin{example}[A rosette and a T1 transition in genus four]
\label{ex:shared}
The exchanges considered so far take place at a single junction.
A single deformation of a metric graph can, however, produce
rearrangements of different sizes at different junctions of the same
section, and these can share cells.
We give one such example, in which a six-cell exchange and a
T1 transition occur simultaneously and are joined by a common
interface. We modify the two genus-three graphs of Example~\ref{ex:three}
in the same way on both sides.
Subdivide the edge $e_2$ by a new vertex $w$.
The part joining $v_2$ to $w$ becomes a third tree edge $f$ of
length $s$, and the part joining $w$ to $v_1$ keeps the name $e_2$
and the length one.
Add an edge $h$ of length one parallel to $f$.
The resulting graphs have four vertices and seven edges, hence
genus four, and the spanning tree is the path formed by
$e_4,e_5,f$. As metric graphs the two sides coincide.
Figure~\ref{fig:shared-graphs} shows the deformation, with the
orientations of all edges.

\begin{figure}[!ht]
\centering

\begin{tikzpicture}[
 scale=.95,
 line cap=round,
 line join=round
]

\begin{scope}

\coordinate (a) at (-2.25,0);
\coordinate (b) at (-.85,0);
\coordinate (c) at (.85,0);
\coordinate (w) at (2.25,0);

\draw[fixededge] (c) to[bend right=62]
 node[above] {$e_1$} (a);
\draw[fixededge] (b) to[bend left=75]
 node[below] {$e_3$} (a);
\draw[fixededge] (w) to[bend left=62]
 node[below] {$e_2$} (b);
\draw[fixededge] (c) to[bend left=75]
 node[above] {$h$} (w);

\draw[contracting] (a)--node[above=1pt] {$e_4$} (b);
\draw[contracting] (b)--node[below=1pt] {$e_5$} (c);
\draw[contracting] (c)--node[below=1pt] {$f$} (w);

\node[vertex,label=left:$v_0$] at (a) {};
\node[vertex,label=above:$v_1$] at (b) {};
\node[vertex,label=above:$v_2$] at (c) {};
\node[vertex,label=right:$w$] at (w) {};

\node at (0,-2.05) {$t<0$};

\end{scope}

\begin{scope}[xshift=5.4cm]

\coordinate (o) at (0,0);

\draw[fixededge] (o)
 .. controls (-2.2,.5) and (-.5,2.2) .. (o);
\draw[fixededge] (o)
 .. controls (.5,2.2) and (2.2,.5) .. (o);
\draw[fixededge] (o)
 .. controls (2.2,-.5) and (.5,-2.2) .. (o);
\draw[fixededge] (o)
 .. controls (-.5,-2.2) and (-2.2,-.5) .. (o);

\node at (-.72,.72) {$\lambda_1$};
\node at (.72,.72) {$\lambda_4$};
\node at (.72,-.72) {$\lambda_2$};
\node at (-.72,-.72) {$\lambda_3$};

\node[vertex] at (o) {};

\node at (0,-2.05) {$t=0$};

\end{scope}

\begin{scope}[xshift=10.8cm]

\coordinate (a) at (-2.25,0);
\coordinate (b) at (-.85,0);
\coordinate (c) at (.85,0);
\coordinate (w) at (2.25,0);

\draw[fixededge] (c) to[bend right=62]
 node[above] {$e_3$} (a);
\draw[fixededge] (b) to[bend left=75]
 node[below] {$e_1$} (a);
\draw[fixededge] (w) to[bend left=62]
 node[below] {$e_2$} (b);
\draw[fixededge] (w) to[bend right=75]
 node[above] {$h$} (c);

\draw[expanding] (a)--node[above=1pt] {$e_4$} (b);
\draw[expanding] (b)--node[below=1pt] {$e_5$} (c);
\draw[expanding] (c)--node[below=1pt] {$f$} (w);

\node[vertex,label=left:$v_0$] at (a) {};
\node[vertex,label=above:$v_1$] at (b) {};
\node[vertex,label=above:$v_2$] at (c) {};
\node[vertex,label=right:$w$] at (w) {};

\node at (0,-2.05) {$t>0$};

\end{scope}

\end{tikzpicture}

\caption{The deformation of Example~\ref{ex:shared} through the
unit flower $\flower_4$.
The edges $e_1,e_2,e_3,h$ have length one and correspond to the
oriented loops $\lambda_1,\lambda_2,\lambda_3,\lambda_4$.
The three tree edges $e_4,e_5,f$ have length $|t|$.
On the right the names $e_1$ and $e_3$ are exchanged and $h$ is
identified with the oppositely oriented loop, so its arrow is
reversed.}
\label{fig:shared-graphs}
\end{figure}
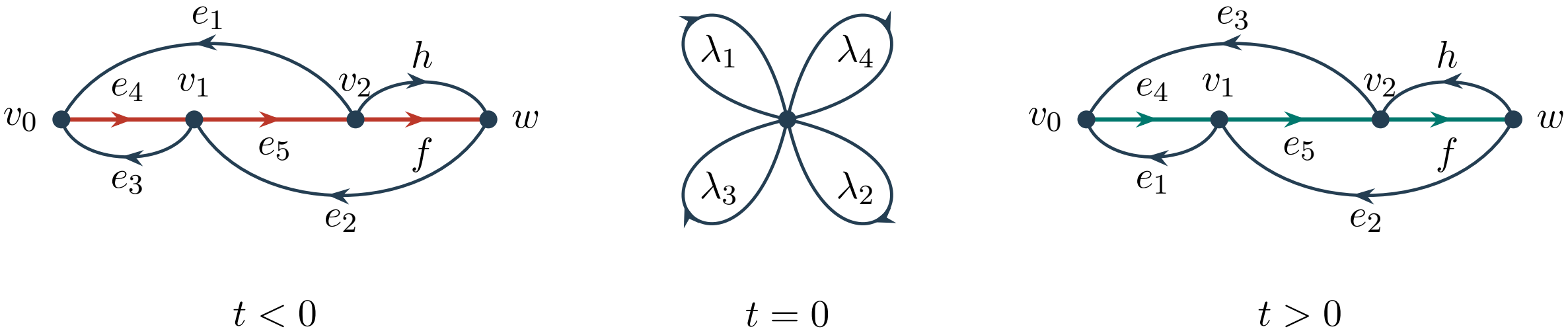
On the expanding side the names $e_1$ and $e_3$ are exchanged, as
in Example~\ref{ex:three}, and the edge $h$ is identified with the
oppositely oriented fourth loop, as in Example~\ref{ex:two}.
In the cycle coordinates $z=(z_1,z_2,z_3,z_4)$ given by
$e_1,e_2,e_3,h$, we obtain
\begin{equation}\label{eq:fournorm}
 \begin{aligned}
 \|z\|_{Q_-(s)}^2
 &=\|z\|^2+s(z_1+z_3)^2+s(z_1+z_2)^2+s(z_2-z_4)^2,\\
 \|z\|_{Q_+(s)}^2
 &=\|z\|^2+s(z_1+z_3)^2+s(z_2+z_3)^2+s(z_2+z_4)^2.
 \end{aligned}
\end{equation}
The first two tree terms are those of~\eqref{eq:threenorm}.
The third involves the coordinate $z_2$, which is shared with the
genus-three graph, and the new coordinate $z_4$. We extend the plane of~\eqref{eq:sixcoords} by the fourth
coordinate $y_4=x_1/2$.
Thus
\[
 y=a+Ux,\qquad
 a=(1/2,1/2,1/2,0)^{\mathsf T},\qquad
 U=
 \begin{pmatrix}
 1/2&-1\\
 0&1\\
 -1/2&-1\\
 1/2&0
 \end{pmatrix},
\]
and $\|Ux\|^2=\tfrac34x_1^2+3x_2^2$.
The plane $P$ is given by $y_1+2y_2+y_3=2$ and $y_1-y_3=2y_4$. At the flower, the three walls $y_1=y_2=y_3=1/2$ meet at $a$,
where $y_4=0$.
Hence $a$ is a six-cell junction.
Its cells $F_0,\ldots,F_5$ carry the labels of
Example~\ref{ex:three} followed by a zero.
At the point $b=(1,1/2,0,1/2)^{\mathsf T}$,
with parameters $x=(1,0)$, exactly the two walls $y_2=1/2$ and
$y_4=1/2$ meet.
Hence $b$ is a four-cell junction.
Its cells have the labels $1000,1001,1101,1100$ in cyclic order.
The first and the last are $F_0$ and $F_1$.
We denote the other two by $F_0'$ and $F_1'$, respectively.
On the open segment $0<x_1<1$, $x_2=0$, only the coordinate $y_2$
equals $1/2$, and the two nearest sites are $1000$ and $1100$.
Thus the two junctions are joined by the interface between $F_0$
and $F_1$, of Euclidean length $\sqrt3/2$. The heights at the two junctions are obtained as in
Example~\ref{ex:three}.
At $a$, every site $\nu\in\{0,1\}^3\times\{0\}$ satisfies $\|a-\nu\|_{Q_\sigma(s)}^2=3/4+sh_\sigma(\nu)$, and the third tree
edge contributes $(1/2-\nu_2)^2=1/4$ to every height.
The heights are therefore those of~\eqref{eq:hextable} increased by
the constant $1/4$, and the two triangulations of the hexagon are
unchanged. At $b$, the four sites satisfy
$\|b-\nu\|_{Q_\sigma(s)}^2=1/2+sh_\sigma(\nu)$ with $h_-(\nu)=\tfrac14+(\nu_2-\nu_4)^2$ and $h_+(\nu)=\tfrac14+(1-\nu_2-\nu_4)^2$.
Hence
\[
\begin{array}{c|cccc}
 \nu&1000&1001&1101&1100\\ \hline
 \text{Cell}&F_0&F_0'&F_1'&F_1\\
 h_--\tfrac14&0&1&0&1\\
 h_+-\tfrac14&1&0&1&0
\end{array}
\]
On the contracting side the two sites of smaller height are those
of $F_0$ and $F_1'$, and on the expanding side those of $F_0'$
and $F_1$. Let $D$ be the Euclidean disk of radius $7/10$ in $P$ centered at
the midpoint of $a$ and $b$.
The centers $a$ and $b$ are not of the form used in
Section~\ref{sec:flower}, so we argue directly.
At the flower, the only sites nearest to some point of $D$ are the
eight labels above, together with $0000$ and $1110$, which are
nearest at $a$ alone.
Since $Q_\sigma(s)\ge I_4$ and $D$ is compact, no other site is nearest
in $D$ for sufficiently small $s>0$, so that in $D$ the section is the
power diagram of these ten sites.
Equating the scores of these sites as in
Example~\ref{ex:three}, we find on the contracting side
\[
 x_{012}=\Bigl(\frac{s(1+2s)}{(1+s)^2},\frac{s}{2(1+s)}\Bigr),
 \qquad
 x_{023}=\frac{s}{3+6s+2s^2}\Bigl(1+s,\,1+\frac s2\Bigr),
\]
together with $x_{035}=-x_{023}$ and $x_{345}=-x_{012}$ near $a$.
Near $b$ the two vertices are
\[
 \Bigl(\frac{1+s+s^2}{(1+s)^2},\frac{s}{2(1+s)}\Bigr)
 \qquad\text{and}\qquad
 \Bigl(\frac{1+3s+s^2}{(1+s)^2},-\frac{s}{2(1+s)}\Bigr),
\]
incident to $F_0,F_1,F_1'$ and to $F_0,F_0',F_1'$, respectively.
At each of these six points the three incident sites are strictly
nearer than the other seven.
The diagram of the ten sites has two further vertices, which tend to
$x=(1,\pm1/2)$ as $s\to0$ and lie outside $D$, and the triangles dual
to these eight vertices fill the convex hull of the ten dual points
$2U^{\mathsf T}Q_-(s)(\nu-a)$. The unbounded rays issuing from these two vertices point
away from the disk and hence do not meet it. As in Example~\ref{ex:three}, the diagram therefore has no further
vertex. The configuration on the expanding side is the mirror image
under $x_2\mapsto-x_2$: with $L(z)=(-z_3,-z_2,-z_1,z_4)$ we have
$\|z\|_{Q_+(s)}=\|Lz\|_{Q_-(s)}$, and the map $y\mapsto a+L(y-a)$
preserves the lattice and the plane $P$, fixes $a$ and $b$, and exchanges
$F_0\leftrightarrow F_1$, $F_2\leftrightarrow F_5$,
$F_3\leftrightarrow F_4$ and $F_0'\leftrightarrow F_1'$. Consequently, for sufficiently small $s>0$ the $1$-skeleton in $D$
is a tree with six trivalent interior vertices on either side.
The eight cells
$F_0',F_1',F_1,F_2,F_3,F_4,F_5,F_0$
occur in this cyclic order on $\partial D$ throughout.

\colorlet{face6}{cellB!45!cellE}
\colorlet{face7}{cellC!45!cellD}

\newcommand{\cellname}[1]{\ifcase#1 F_0\or F_1\or F_2\or F_3\or F_4\or F_5\or F_0'\or F_1'\fi}

\newcommand{\eightpatch}[9]{%
\begin{scope}

\clip (0,0) circle (2.55);

\fill[face#1]
 (1.3235,-2.6803)
 --(1.6205,-2.6803)
 --(1.8381,-0.2868)
 --(1.3167,0.2868)
 --(-1.2645,0.2868)
 --(-1.4815,0.183)
 --(-1.6733,-0.183)--cycle;

\fill[face#2]
 (1.5343,2.6803)
 --(1.3466,2.6803)
 --(-1.2645,0.2868)
 --(1.3167,0.2868)--cycle;

\fill[face#3]
 (1.3466,2.6803)
 --(-2.6803,2.6803)
 --(-2.6803,1.182)
 --(-1.4815,0.183)
 --(-1.2645,0.2868)--cycle;

\fill[face#4]
 (-2.6803,1.182)
 --(-2.6803,-0.2868)
 --(-1.8903,-0.2868)
 --(-1.6733,-0.183)
 --(-1.4815,0.183)--cycle;

\fill[face#5]
 (-1.8903,-0.2868)
 --(-2.6803,-0.2868)
 --(-2.6803,-1.011)--cycle;

\fill[face#6]
 (-2.6803,-2.6803)
 --(1.3235,-2.6803)
 --(-1.6733,-0.183)
 --(-1.8903,-0.2868)
 --(-2.6803,-1.011)--cycle;

\fill[face#7]
 (1.6205,-2.6803)
 --(2.6803,-2.6803)
 --(2.6803,-0.2868)
 --(1.8381,-0.2868)--cycle;

\fill[face#8]
 (2.6803,-0.2868)
 --(2.6803,2.6803)
 --(1.5343,2.6803)
 --(1.3167,0.2868)
 --(1.8381,-0.2868)--cycle;

\draw[ink,semithick] (1.6205,-2.6803)--(1.8381,-0.2868);
\draw[ink,semithick] (-1.6733,-0.183)--(1.3235,-2.6803);
\draw[ink,semithick] (-1.2645,0.2868)--(1.3466,2.6803);
\draw[ink,semithick] (1.3167,0.2868)--(1.5343,2.6803);
\draw[ink,semithick] (-2.6803,1.182)--(-1.4815,0.183);
\draw[ink,semithick] (-2.6803,-0.2868)--(-1.8903,-0.2868);
\draw[ink,semithick] (-2.6803,-1.011)--(-1.8903,-0.2868);
\draw[ink,semithick] (2.6803,-0.2868)--(1.8381,-0.2868);

\draw[ink,line width=1.8pt] (-1.2645,0.2868)--(1.3167,0.2868);

\draw[#9,line width=1.8pt] (1.3167,0.2868)--(1.8381,-0.2868);
\draw[#9,line width=1.8pt] (-1.2645,0.2868)--(-1.4815,0.183);
\draw[#9,line width=1.8pt] (-1.4815,0.183)--(-1.6733,-0.183);
\draw[#9,line width=1.8pt] (-1.6733,-0.183)--(-1.8903,-0.2868);

\end{scope}

\foreach \x/\y in {
 1.8381/-0.2868,
 1.3167/0.2868,
 -1.2645/0.2868,
 -1.4815/0.183,
 -1.6733/-0.183,
 -1.8903/-0.2868}
 \fill[ink] (\x,\y) circle (1.4pt);

\node[font=\small] at (0.3946,-0.7349) {$\cellname{#1}$};
\node[font=\small] at (0.478,1.0573) {$\cellname{#2}$};
\node[font=\small] at (-0.8764,1.5065) {$\cellname{#3}$};
\node[font=\small] at (-2.0893,0.1853) {$\cellname{#4}$};
\node[font=\footnotesize] at (-2.25,-0.47) {$\cellname{#5}$};
\node[font=\small] at (-0.9613,-1.5108) {$\cellname{#6}$};
\node[font=\small] at (2.048,-0.8866) {$\cellname{#7}$};
\node[font=\small] at (1.8859,0.6787) {$\cellname{#8}$};

\draw[ink!60] (0,0) circle (2.55);
}

\begin{figure}[!ht]
\centering

\begin{tikzpicture}[line cap=round,line join=round]

\begin{scope}

\eightpatch{0}{1}{2}{3}{4}{5}{6}{7}{closing}
\node at (0,-2.92) {$t<0$};

\end{scope}

\begin{scope}[xshift=5.35cm]

\begin{scope}
\clip (0,0) circle (2.55);

\fill[face0]
 (1.1029,-2.6803)
 --(1.5774,-2.6803)
 --(1.5774,0)
 --(-1.5774,0)--cycle;

\fill[face1]
 (1.5774,2.6803)
 --(1.1029,2.6803)
 --(-1.5774,0)
 --(1.5774,0)--cycle;

\fill[face2]
 (1.1029,2.6803)
 --(-2.6803,2.6803)
 --(-2.6803,1.1029)
 --(-1.5774,0)--cycle;

\fill[face3]
 (-2.6803,1.1029)
 --(-2.6803,0)
 --(-1.5774,0)--cycle;

\fill[face4]
 (-1.5774,0)
 --(-2.6803,0)
 --(-2.6803,-1.1029)--cycle;

\fill[face5]
 (-2.6803,-2.6803)
 --(1.1029,-2.6803)
 --(-1.5774,0)
 --(-2.6803,-1.1029)--cycle;

\fill[face6]
 (1.5774,-2.6803)
 --(2.6803,-2.6803)
 --(2.6803,0)
 --(1.5774,0)--cycle;

\fill[face7]
 (2.6803,0)
 --(2.6803,2.6803)
 --(1.5774,2.6803)
 --(1.5774,0)--cycle;

\draw[ink,semithick] (1.5774,-2.6803)--(1.5774,0);
\draw[ink,semithick] (1.1029,-2.6803)--(-1.5774,0);
\draw[ink,semithick] (1.1029,2.6803)--(-1.5774,0);
\draw[ink,semithick] (1.5774,0)--(1.5774,2.6803);
\draw[ink,semithick] (-2.6803,1.1029)--(-1.5774,0);
\draw[ink,semithick] (-2.6803,0)--(-1.5774,0);
\draw[ink,semithick] (-1.5774,0)--(-2.6803,-1.1029);
\draw[ink,semithick] (1.5774,0)--(2.6803,0);

\draw[ink,line width=1.8pt] (1.5774,0)--(-1.5774,0);

\end{scope}

\foreach \x/\y in {1.5774/0,-1.5774/0}
 \fill[ink] (\x,\y) circle (1.5pt);

\node[font=\small] at (0.448,-0.9093) {$\cellname{0}$};
\node[font=\small] at (0.448,0.9093) {$\cellname{1}$};
\node[font=\small] at (-0.9883,1.4482) {$\cellname{2}$};
\node[font=\small] at (-2.1705,0.2739) {$\cellname{3}$};
\node[font=\small] at (-2.1705,-0.2739) {$\cellname{4}$};
\node[font=\small] at (-0.9883,-1.4482) {$\cellname{5}$};
\node[font=\small] at (1.958,-0.7556) {$\cellname{6}$};
\node[font=\small] at (1.958,0.7556) {$\cellname{7}$};

\draw[ink!60] (0,0) circle (2.55);

\node[below right=1pt] at (-1.5774,0) {$a$};
\node[below left=1pt] at (1.5774,0) {$b$};
\node at (0,-2.92) {$t=0$};

\end{scope}

\begin{scope}[xshift=10.7cm]

\begin{scope}[yscale=-1]
\eightpatch{1}{0}{5}{4}{3}{2}{7}{6}{opening}
\end{scope}

\node at (0,-2.92) {$t>0$};

\end{scope}

\end{tikzpicture}

\caption{A six-cell rosette at the junction $a$ and a T1 transition at
the junction $b$, occurring together in the fixed plane of
Example~\ref{ex:shared}.
Each panel shows the disk $D$ of radius $7/10$; the outer panels have
$|t|=1/10$.
The four red interfaces contract and the four green interfaces open.
The thick dark interface between $F_0$ and $F_1$ joins $a$ and $b$ at
$t=0$ and persists throughout.}
\label{fig:shared}

\end{figure}
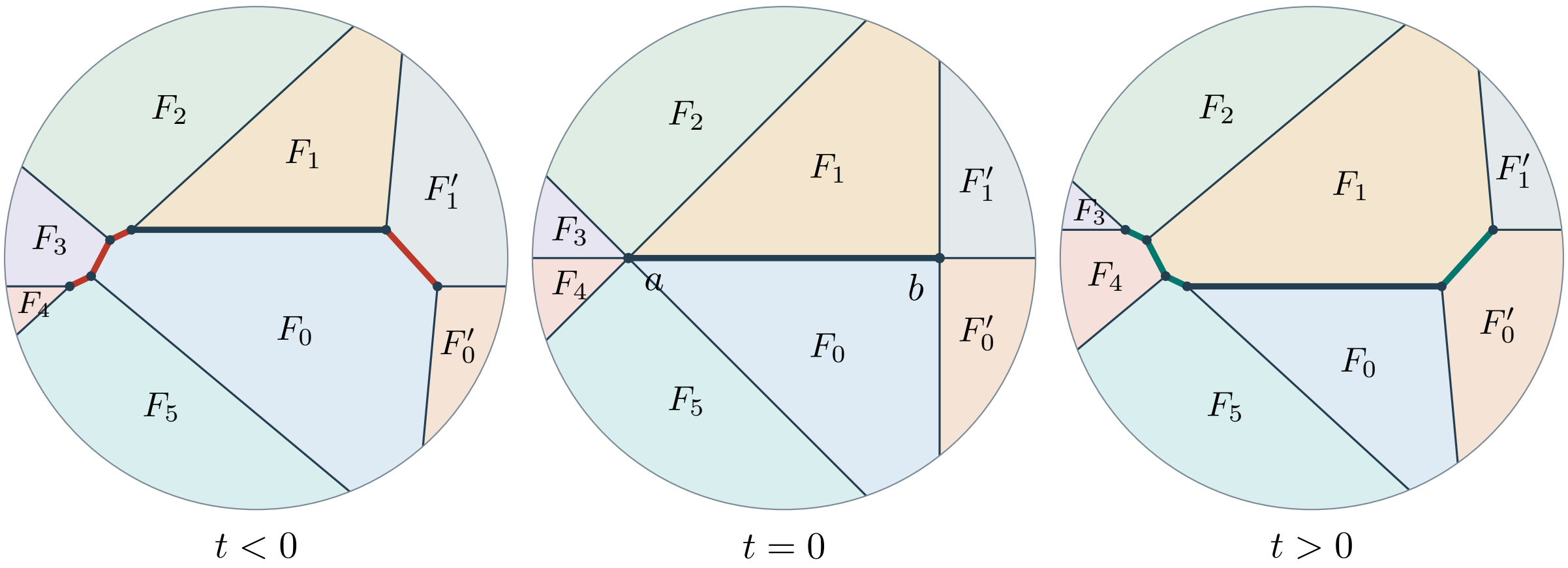

Figure~\ref{fig:shared} shows the section in $D$ on both sides, with
its internal contacts. A direct computation confirms the same configuration at $|t|=1/10$,
the value shown in the figure: for $s=1/10$ the six vertices above lie
in $D$, and no lattice site other than the eight labels is nearest at
any point of $D$. The interface between $F_0$ and $F_1$ lies on the line
$x_2=s/(2(1+s))$ for $t<0$ and on $x_2=-s/(2(1+s))$ for $t>0$,
and has Euclidean length
$\sqrt3(1-s)/(2(1+s))$. It persists through $t=0$, while the four other internal
interfaces contract to the two junctions and are replaced by
four new ones. In smaller disks centered at $a$ and at $b$, each junction
separately undergoes a path exchange in the sense of
Definition~\ref{def:path}, with $r=6$ and $r=4$.
Thus a six-cell rosette and a T1 transition occur simultaneously,
and the cells $F_0$ and $F_1$ take part in both.
Three edges of the graph contract, whereas four interfaces of the
section do.
In particular, contracting edges of the graph and contracting
interfaces of the section do not correspond to one another. The description above concerns the disk $D$ only.
The plane $P$ is parallel to the lattice vectors
$(1,0,-1,1)^{\mathsf T}$ and $(-1,1,-1,0)^{\mathsf T}$, so the
section is periodic and the rearrangement in $D$ is repeated at
the translated disks. Outside these disks the section changes as well. We return to this example in Section~\ref{sec:discussion}.

\end{example}

\section{Discussion and outlook}
\label{sec:discussion}

A question underlying this work is how the structure of a network of
interactions appears in a planar arrangement of cells.
We propose to describe the arrangement together with a network that
induces it.
The network is a metric graph.
It defines a tessellation of a space whose dimension is the number of
independent cycles of the graph, and the arrangement of cells is a
planar section of this tessellation.
The arrangement is two-dimensional, and it realizes in the plane the
complexity of a higher-dimensional object.
This is the feature of the model that we want to emphasize.
In planar Voronoi and vertex models the arrangement of cells is the
primary object~\cite{Honda1978,Fletcher2014,Bi2016,Miotto2025}.
Here the network is primary, and the arrangement follows from it once a
planar section is chosen.

The rearrangements studied in this paper show that this coupling has
consequences that can be checked in the arrangement.
When a junction of several cells forms and resolves, one observes how
many cells meet, in which cyclic order, and which pairs of cells are
in contact before and after. In the model these data are determined by the deformation of the graph
and the plane of the section, and, for deformations through a flower,
the number of cells meeting at the junction bounds the genus from below,
so that a global invariant of the graph leaves its trace in a local
rearrangement. We propose to read T1 transitions and multicellular rosettes in
epithelial
morphogenesis~\cite{Bertet,Blankenship,Harding2014} in this way,
as planar traces of changes in an underlying network.
One possibility is to interpret the metric graph as a
network of interacting components at a smaller biological
scale, with the vertices as the components and the edge lengths
parametrizing their interactions.
The present paper is a first step, which fixes the geometry in the
simplest class of deformations, those through a flower. The model reaches further than the single junction of
Theorem~\ref{thm:main}.
A cell and a junction are local in the plane, while the network acts
on the whole arrangement at once.
In Example~\ref{ex:shared} a single deformation of a graph of genus
four produces a T1 transition and a six-cell rosette in the same
planar section, and at the instant of contraction the two junctions
are the endpoints of a common interface.
The model thus contains a way in which rearrangements at different
places are coordinated, as they are in tissues~\cite{Blankenship,Pare2014,Stern2020,Stern2022}. A natural next question is to describe the collections of
rearrangements that a single deformation produces.
More generally, one might want a model in which local arrangements
of cells, each described by its own metric graph, fit together into
the arrangement of a tissue. We regard the construction as a geometric reference model: it
describes what the geometry of a network makes available to a
tissue.
Ultimately we want to study mechanics and dynamics on this
reference.
The evolution of the network can be coupled to the mechanics of the
cells as described by vertex and Voronoi models~\cite{Alt2017,GomezGalvez2018,SarkarKrajnc2024,LawsonKeister2024}, in which the graph
becomes a further layer.

Random metric graphs and their deformations give a probabilistic
version of the construction.
The resulting ensembles of planar sections allow one to study the
distributions of cell shapes, neighbor relations and rearrangements,
and to compare them with observations in tissues.
In view of the high-dimensional limits of sections of random Voronoi
tessellations~\cite{GKT}, it is natural to ask how these
distributions behave as the genus tends to infinity, and how the
arrangements of smaller networks combine when the networks are
joined.
Sections of dimension three give decompositions of space into
polyhedral cells, which meet the current development of
three-dimensional models of tissues~\cite{Alt2017,GomezGalvez2018} and of three-dimensional
imaging of cell rearrangements~\cite{Kusaka2026}.

In each of these directions the algebraic geometry of metric graphs,
their Jacobians and their moduli~\cite{BMV,CMV,ACP2015} supplies the
tools, and the biology supplies the questions.
Ultimately, we would like to understand how much of the structure and
dynamics of an underlying network can be read from the geometry and
the rearrangements of the cells.
\vspace{-4mm}
\paragraph{Use of AI tools.}
The scientific ideas behind this work are the author's. In carrying them
out, the author used Claude (Anthropic) as an aid in working out technical
parts of the proofs that rest on standard tools of discrete geometry, in
searching the literature, in producing figures and code. All statements, proofs and computations were checked by the author.

\noindent T\"urk\"u \"Ozl\"um \c{C}elik, MPI of Molecular Cell Biology and Genetics \hfill  {\tt celik@mpi-cbg.de} \\ \& Center for Systems Biology Dresden \& TU Dresden

\end{document}